%% file: fastQBNE.tex
\documentclass[11pt,leqno,twoside]{amsart}

\usepackage{iftex}
\ifPDFTeX
  \usepackage[utf8]{inputenc} 
  \usepackage[T1]{fontenc} 
  \usepackage{lmodern} 
\else
  \usepackage{fontspec} 
\fi

\usepackage[scale=0.8, a4paper]{geometry}

\usepackage{graphicx}     
\usepackage{xcolor}       
\usepackage{enumitem}     
\usepackage{verbatim}     
\usepackage{multirow}
\usepackage{float}
\usepackage{placeins}  

\usepackage{tikz}
\usepackage{pgfplots}
\usetikzlibrary{pgfplots.groupplots}
\usetikzlibrary{matrix}     
\usetikzlibrary{arrows, automata}
\pgfplotsset{compat=newest,compat/show suggested version=false}

\usepackage{amsmath, amsthm,amscd}
\usepackage{amsfonts, amssymb}
\usepackage{cases}         
\usepackage{bm, bbm}               
\usepackage{hyperref}
\numberwithin{equation}{section}

\theoremstyle{plain}
	
	\newtheorem*{theorem*}{Theorem}

	\newtheorem*{proposition*}{Proposition}

	\renewcommand{\paragraph}[1]{\medskip \noindent \textbf{#1}.}

\theoremstyle{remark}
	\newtheorem{remark}{\textbf{Remark}}[]

\theoremstyle{definition}

\newcommand{\eg}{\emph{e.g. }}

\newcommand{\ZZ}{\mathbb{Z}}

\newcommand{\dv}{d_{\mathbf{v}}}      
\newcommand{\fourier}[1]{\bigl(#1\bigr)^{\wedge}}   

\newcommand{\R}{{\amsmathbb R}}

\newcommand{\Sp}{{\amsmathbb S}}

\newcommand{\D}{{\partial}}

\DeclareSymbolFontAlphabet{\amsmathbb}{AMSb}

\usepackage{scalerel,stackengine}
\stackMath
\newcommand\reallywidehat[1]{%
\savestack{\tmpbox}{\stretchto{%
  \scaleto{%
    \scalerel*[\widthof{\ensuremath{#1}}]{\kern-.6pt\bigwedge\kern-.6pt}%
    {\rule[-\textheight/2]{1ex}{\textheight}}
  }{\textheight}%
}{0.5ex}}%
\stackon[1pt]{#1}{\tmpbox}%
}
\title[Fast algorithms for the Boltzmann--Nordheim equation]{On Deterministic Numerical Methods for the Quantum Boltzmann--Nordheim Equation. \\ II. Fast Algorithms}
\author{Alexandre Mouton}
\address{CNRS, Univ. Lille, UMR 8524 – Laboratoire Paul Painlevé F-59000 Lille, France}
\email{alexandre.mouton@univ-lille.fr}

\author{Thomas Rey*}
\address{Université Côte d’Azur, CNRS, LJAD, Parc Valrose, F-06108 Nice, France}
\email{thomas.rey@univ-cotedazur.fr}
\thanks{T.R. (corresponding author) received funding from the European Union's Horizon Europe research and innovation program under the Marie Sklodowska-Curie Doctoral Network Datahyking (Grant No. 101072546), and is supported by the French government, through the UCA$_{JEDI}$ Investments in the Future project managed by the National Research Agency (ANR) with the reference number ANR-15-IDEX-01}

\begin{document}

\begin{abstract}
Spectral methods provide spectrally accurate approximations of collisional kinetic equations of Boltzmann type, but their cost can become prohibitive in three velocity dimensions. This is particularly true for the quantum Boltzmann--Nordheim equation, which describes the evolution of a gas of bosons or fermions and whose collision operator contains trilinear terms. 
Building on the spectral--Galerkin discretization introduced by Filbet, Hu, and Jin, we propose a fast algorithm in which the collision integral is discretized with a quadrature rule whose nodes do not depend on the velocity variable. 
All the terms of the collision operator, including the trilinear ones, then reduce to finite sums of discrete convolutions, computed with fast Fourier transforms at a cost of $\mathcal{O}\left(P N^{d}\log N\right)$ operations, where $N$ is the number of modes per direction, $d$ the velocity dimension, and $P$ the number of quadrature nodes.
 Numerical experiments in two and three velocity dimensions show that the method retains spectral accuracy on quantum equilibria and is about three orders of magnitude faster than the classical spectral method. They also show that it captures the relaxation towards equilibrium close to Bose--Einstein condensation and Fermi--Dirac saturation, until the solution is no longer resolved by the velocity grid.


\end{abstract}
\maketitle

\section{Introduction}

The Boltzmann--Nordheim equation (BNE), also known as the quantum Boltzmann or Uehling--Uhlenbeck equation, describes the evolution of the phase-space distribution $f = f(t,\mathbf{x},\mathbf{v})$ of a dilute gas of quantum particles, bosons or fermions. The equation was first written by Nordheim \cite{Nordheim1928}, who modified the collision term of the Boltzmann equation to account for the quantum statistics of the particles, and applied it to the electron theory of conductivity in metals. Uehling and Uhlenbeck \cite{UehlingUhlenbeck:1933} later considered the same kinetic equation for dilute gases of bosons or fermions: they extended the Lorentz--Enskog theory of nonuniform gases to quantum statistics, and obtained the corresponding hydrodynamic equations and formal expressions of the viscosity and heat conductivity coefficients, for both statistics and any degree of degeneracy. Compared with the classical Boltzmann equation, the collision operator accounts for the enhancement of collisions in a bosonic gas and for their inhibition in a fermionic gas, as a consequence of the Pauli exclusion principle.

The numerical approximation of this equation is challenging. The phase space is six-dimensional in the physical setting, and the collision operator is a nonlocal integral over velocities and collision angles, which is cubic instead of quadratic in $f$. Moreover, the solutions may become singular: in the spatially homogeneous bosonic case, a condensate can form in finite time \cite{EscobedoVelazquez2015,Lu2014}; see also \cite{BriantEinav2013,li2017global} for the Cauchy problem. In the fermionic case, the solutions remain bounded by $1/\alpha$ (see \eg \cite{dolbeault1994kinetic}), and Liu and Lu proved their strong convergence to equilibrium for general initial data \cite{LiuLu2023}; an explicit algebraic rate of convergence was then obtained by Borsoni and Lods for hard potentials with angular cutoff \cite{BorsoniLods2024}.

Deterministic spectral methods for Boltzmann-type collision operators were introduced in \cite{PP96,PareschiRusso2000}, and fast versions based on the Carleman representation of the collision operator were developed in \cite{MoPa:2006,FiMoPa:2006}; we refer to \cite{FM11,hu2020new} for their analysis. In the quantum setting, spectral and fast spectral methods were proposed in \cite{PareschiMarkowich:2005,HuYi11,FilbetHuJin:2012,HuYing:2015}, and Wu \cite{Wu2019} developed a fast spectral method for quantum gas mixtures with general differential cross-sections, which he used to compute transport coefficients. More recently, Hu, Lin, and Cai \cite{HuLinCai2026} introduced a structure-preserving effective linear approximation of the quantum collision operator for Bose and Fermi gases in the normal phase: it conserves mass, momentum, and energy, satisfies a linearized H-theorem, and can be evaluated in $\mathcal{O}(N^{4}\log N)$ operations in three dimensions for variable hard sphere kernels. They also used it as an approximate collision Jacobian in a Newton solver for steady flows. In the first part of this work \cite{formerpaper}, we used the spectral--Galerkin method of \cite{FilbetHuJin:2012}, combined with the velocity rescaling of \cite{Filbet:2004,FilbetRey:2012}, to study the long-time behavior of the solutions, including Bose--Einstein condensation and Fermi--Dirac saturation. The main limitation of that approach is the cost of the trilinear part of the collision operator, which grows like $N^{2\dv}\log N$, where $N$ is the number of Fourier modes per velocity direction and $\dv$ the velocity dimension. This prevented the use of fine grids in three dimensions, where they are most needed.

In this paper, we remove this bottleneck. Following the approach introduced by Gamba, Haack, Hauck, and Hu \cite{GambaHaackHauckHu2017} for the classical Boltzmann operator, we discretize the collision integral in relative-velocity variables with a quadrature rule whose nodes do not depend on the velocity variable. 
All the terms of the Boltzmann--Nordheim operator, including the trilinear ones, then reduce to finite sums of discrete convolutions, which are computed with fast Fourier transforms (FFTs) in $\mathcal{O}(P N^{\dv}\log N)$ operations, where $P$ is the number of quadrature nodes. We assess this fast algorithm on three aspects: its spectral accuracy on quantum equilibria, its computational cost, and its long-time behavior close to the degenerate regimes.

The paper is organized as follows. In the rest of this section, we recall the model and the structure of its collision operator. Section~\ref{fast_algo_Gamba} presents the fast algorithm, Section~\ref{sec:numerics} the numerical results, and Section~\ref{sec:conclusion} concludes the paper and discusses some perspectives.

\subsection{The Boltzmann--Nordheim equation}

We consider the dimensionless problem
\begin{equation} \label{Boltzmann_start}
\left \{ \begin{aligned}
& \D_{t}f + \tau \, \mathbf{v} \cdot \nabla_{\mathbf{x}}f = c\,\mathcal{Q}_\alpha(f) \, , \\
& f(0,\mathbf x, \mathbf v) =  f^{0}(\mathbf x, \mathbf v),
\end{aligned} \right.
\end{equation}
where $\mathbf{x} \in \Omega_{\mathbf{x}} \subset \R^{d_{\mathbf{x}}}$ and $\mathbf{v} \in \R^{\dv}$, with $d_{\mathbf{x}} \leq \dv \leq 3$, are the position and velocity variables, $t \geq 0$ is the time, $\tau \in \{0,1\}$ switches the transport term on or off, and $c \geq 0$ is a collision frequency, usually the inverse of the Knudsen number. In this paper, we only consider the spatially homogeneous case $\tau = 0$. The collision operator acts on the velocity variable only and reads
\begin{equation}
\label{eq:BNE_OP}
\mathcal{Q}_\alpha(f)(\mathbf{v}) = \int_{\R^{\dv}} \int_{\Sp^{\dv-1}} B\left(|\mathbf{v}-\mathbf{v}_{*}|,\theta\right) \Big[ f'f'_{*}\,(1-\alpha f-\alpha f_{*}) - f f_{*}\,(1-\alpha f'-\alpha f'_{*})\Big] \, d\bm{\sigma}\,d\mathbf{v}_{*} \, ,
\end{equation}
with the usual shorthand $f = f(\mathbf{v})$, $f_{*} = f(\mathbf{v}_{*})$, $f' = f(\mathbf{v}')$, $f'_{*} = f(\mathbf{v}'_{*})$, where the post-collisional velocities $\mathbf{v}'$, $\mathbf{v}'_{*}$ and the deviation angle $\theta \in [0,\pi]$ are given by
\begin{equation} \label{changevar_sigma}
\mathbf{v}' = \frac{\mathbf{v}+\mathbf{v}_{*}}{2} + \frac{|\mathbf{v}-\mathbf{v}_{*}|}{2} \, \bm{\sigma} \, , \qquad
\mathbf{v}_{*}' = \frac{\mathbf{v}+\mathbf{v}_{*}}{2} - \frac{|\mathbf{v}-\mathbf{v}_{*}|}{2} \, \bm{\sigma} \, , \qquad
\cos\theta = \frac{\mathbf{v}-\mathbf{v}_{*}}{|\mathbf{v}-\mathbf{v}_{*}|}\cdot \bm{\sigma} \, .
\end{equation}
The collision kernel is of variable hard sphere type,
\begin{equation*}
B(r,\theta) = C_{\Phi}\,r^{\gamma} \, b(\cos\theta) \, , \qquad C_{\Phi} > 0, \quad \gamma \in [0,1],
\end{equation*}
where $b : [-1,1] \to \R_{+}$ is bounded (Grad's cutoff assumption). The case $\gamma = 0$, $\dv = 2$ corresponds to the toy model of Maxwellian pseudo-molecules, and the case $\gamma = 1$, $\dv = 3$ to the physically relevant hard sphere model. Finally, the quantum parameter $\alpha$ is given by
\begin{equation*}
\alpha = +\hbar^{\dv} \ \text{ for Fermi--Dirac particles}, \qquad \alpha = -\hbar^{\dv} \ \text{ for Bose--Einstein particles},
\end{equation*}
and $\alpha = 0$ gives back the classical Boltzmann operator. We refer to \cite{formerpaper} for the properties of this operator (conservation laws, entropy, equilibria) and for the classification of the long-time behavior of the solutions.

\subsection{Structure of the collision operator}
\label{sec:structure}

Following \cite{formerpaper}, we denote the velocity variable by $\bm{\xi}$ and decompose the operator \eqref{eq:BNE_OP} into the bilinear and trilinear operators
\begin{equation}
\label{eq:subBNE_OP}
\begin{aligned}
\mathcal{Q}^+_{c}(F,G)(\bm{\xi}) &= \int_{\R^{\dv}}\int_{\Sp^{\dv-1}} B\, F'\,G'_{*} \, d\bm{\sigma}\,d\bm{\xi}_{*} \, , \\
\mathcal{Q}^-_{c}(F,G)(\bm{\xi}) &= F(\bm{\xi}) \int_{\R^{\dv}}\int_{\Sp^{\dv-1}} B\, G_{*} \, d\bm{\sigma}\,d\bm{\xi}_{*} \, , \\
\mathcal{Q}_{1,q}(F,G,H)(\bm{\xi}) &= \int_{\R^{\dv}}\int_{\Sp^{\dv-1}} B\, F'\,G'_{*}\, H_{*} \, d\bm{\sigma}\,d\bm{\xi}_{*} \, , \\
\mathcal{Q}_{2,q}(F,G,H)(\bm{\xi}) &= F(\bm{\xi}) \int_{\R^{\dv}}\int_{\Sp^{\dv-1}} B\, G'\,H'_{*} \, d\bm{\sigma}\,d\bm{\xi}_{*} \, , \\
\mathcal{Q}_{3,q}(F,G,H)(\bm{\xi}) &= F(\bm{\xi}) \int_{\R^{\dv}}\int_{\Sp^{\dv-1}} B\, G_{*}\, H' \, d\bm{\sigma}\,d\bm{\xi}_{*} \, , \\
\mathcal{Q}_{4,q}(F,G,H)(\bm{\xi}) &= F(\bm{\xi}) \int_{\R^{\dv}}\int_{\Sp^{\dv-1}} B\, G_{*}\, H'_{*} \, d\bm{\sigma}\,d\bm{\xi}_{*} \, ,
\end{aligned}
\end{equation}
where $B = B(|\bm{\xi}-\bm{\xi}_{*}|,\theta)$ and the same shorthand as above is used ($F' = F(\bm{\xi}')$, $G'_{*} = G(\bm{\xi}'_{*})$, $H_{*} = H(\bm{\xi}_{*})$, and so on). Expanding the products in \eqref{eq:BNE_OP} gives
\begin{equation*}
\mathcal{Q}_{\alpha}(F) = \mathcal{Q}^+_{c}(F,F)-\mathcal{Q}^-_{c}(F,F) - \alpha\left[\mathcal{Q}_{1,q}(F,F,F)+\mathcal{Q}_{2,q}(F,F,F) - \mathcal{Q}_{3,q}(F,F,F)-\mathcal{Q}_{4,q}(F,F,F)\right] .
\end{equation*}
The bilinear terms $\mathcal{Q}^{\pm}_{c}$ form the classical Boltzmann operator, and the four trilinear terms carry the quantum effects. In $\mathcal{Q}_{2,q}$, $\mathcal{Q}_{3,q}$ and $\mathcal{Q}_{4,q}$, one of the three functions is evaluated at $\bm{\xi}$ and factors out of the integral, so that these terms have the same structure as the bilinear ones. This is not the case for $\mathcal{Q}_{1,q}$, whose integrand involves the three functions at three different velocities. With the Fourier--Galerkin discretization of \cite{FilbetHuJin:2012,formerpaper}, based on the Carleman representation of the operator, the Fourier coefficients $\fourier{\,\cdot\,}_{\mathbf{n}}$ of the truncated operator read
\begin{equation*}
\fourier{\mathcal{Q}_{1,q}^{R}(F,G,H)}_{\mathbf{n}} = \sum_{\substack{\mathbf{k},\mathbf{l},\mathbf{m} \in I_{N} \\ \mathbf{k}+\mathbf{l}+\mathbf{m} = \mathbf{n}}} \beta^{R}(\mathbf{k}+\mathbf{m},\mathbf{l}+\mathbf{m}) \, \widehat{F}_{\mathbf{k}} \, \widehat{G}_{\mathbf{l}}\,\widehat{H}_{\mathbf{m}} \, , \qquad
I_{N} = \Bigl\{ -\frac{N}{2},\ldots,\frac{N}{2}-1 \Bigr\}^{\dv},
\end{equation*}
where the kernel modes $\beta^{R}$ are defined in \cite[Lemma~2.2]{formerpaper}. Since $\beta^{R}$ couples the three summation indices, this term requires $\mathcal{O}(P N^{2\dv}\log N)$ operations even after the separated expansion of the kernel modes used in \cite{formerpaper}, against $\mathcal{O}(P N^{\dv}\log N)$ for the other terms. It is the computational bottleneck of the method of \cite{formerpaper}.

\section{A fast algorithm based on discrete convolutions}
\label{fast_algo_Gamba}

The idea of the fast algorithm, which follows \cite{GambaHaackHauckHu2017}, is to discretize the collision integral with a quadrature rule whose nodes do not depend on the velocity $\bm{\xi}$. Each term of the collision operator then becomes a finite sum of discrete convolutions, which can be evaluated with FFTs.

\subsection{Truncation of the relative velocity}

For $\tilde{\bm{\xi}} \in \R^{\dv}$ and $\bm{\sigma} \in \Sp^{\dv-1}$, we set
\begin{equation} \label{eq:shifts}
\tilde{\bm{\xi}}' = \frac{\tilde{\bm{\xi}} + |\tilde{\bm{\xi}}|\,\bm{\sigma}}{2} \, , \qquad
\tilde{\bm{\xi}}'_{*} = \frac{\tilde{\bm{\xi}} - |\tilde{\bm{\xi}}|\,\bm{\sigma}}{2} \, , \qquad \text{so that} \quad \tilde{\bm{\xi}}' + \tilde{\bm{\xi}}'_{*} = \tilde{\bm{\xi}} \, .
\end{equation}
With the change of variables $\tilde{\bm{\xi}} = \bm{\xi}_{*} - \bm{\xi}$ in \eqref{eq:subBNE_OP}, the velocities involved in a collision become $\bm{\xi}_{*} = \bm{\xi} + \tilde{\bm{\xi}}$, $\bm{\xi}' = \bm{\xi} + \tilde{\bm{\xi}}'$ and $\bm{\xi}'_{*} = \bm{\xi} + \tilde{\bm{\xi}}'_{*}$, while $|\bm{\xi}-\bm{\xi}_{*}| = |\tilde{\bm{\xi}}|$ and $\cos\theta = -\tilde{\bm{\xi}}\cdot\bm{\sigma}/|\tilde{\bm{\xi}}|$. We denote by $w(\tilde{\bm{\xi}},\bm{\sigma}) = B(|\tilde{\bm{\xi}}|,\theta)$ the collision kernel in these variables.
Let $R > 0$ be such that $B(0,R) \subset [-\pi,\pi]^{\dv}$. Restricting the relative velocity $\tilde{\bm{\xi}}$ to $B(0,R)$, we define the truncated operators
\begin{equation} \label{eq:truncated}
\begin{aligned}
\mathcal{Q}_{1,c}^{R}(F,G)(\bm{\xi}) &= \iint w\, F(\bm{\xi}+\tilde{\bm{\xi}}')\, G(\bm{\xi}+\tilde{\bm{\xi}}'_{*}) \, , \\
\mathcal{Q}_{2,c}^{R}(F,G)(\bm{\xi}) &= F(\bm{\xi}) \iint w\, G(\bm{\xi}+\tilde{\bm{\xi}}) \, , \\
\mathcal{Q}_{1,q}^{R}(F,G,H)(\bm{\xi}) &= \iint w\, F(\bm{\xi}+\tilde{\bm{\xi}}')\, G(\bm{\xi}+\tilde{\bm{\xi}}'_{*})\, H(\bm{\xi}+\tilde{\bm{\xi}}) \, , \\
\mathcal{Q}_{2,q}^{R}(F,G,H)(\bm{\xi}) &= F(\bm{\xi}) \iint w\, G(\bm{\xi}+\tilde{\bm{\xi}}')\, H(\bm{\xi}+\tilde{\bm{\xi}}'_{*}) \, , \\
\mathcal{Q}_{3,q}^{R}(F,G,H)(\bm{\xi}) &= F(\bm{\xi}) \iint w\, G(\bm{\xi}+\tilde{\bm{\xi}})\, H(\bm{\xi}+\tilde{\bm{\xi}}') \, , \\
\mathcal{Q}_{4,q}^{R}(F,G,H)(\bm{\xi}) &= F(\bm{\xi}) \iint w\, G(\bm{\xi}+\tilde{\bm{\xi}})\, H(\bm{\xi}+\tilde{\bm{\xi}}'_{*}) \, ,
\end{aligned}
\end{equation}
where $\iint$ stands for the integral over $(\tilde{\bm{\xi}},\bm{\sigma}) \in B(0,R)\times\Sp^{\dv-1}$ with respect to $d\bm{\sigma}\,d\tilde{\bm{\xi}}$, and $w = w(\tilde{\bm{\xi}},\bm{\sigma})$. The operators $\mathcal{Q}_{1,c}^{R}$ and $\mathcal{Q}_{2,c}^{R}$ are the truncated versions of $\mathcal{Q}^{+}_{c}$ and $\mathcal{Q}^{-}_{c}$. For $\varphi \in \R$, the truncated collision operator is then
\begin{multline} \label{eq:Qphi}
\mathcal{Q}^{R}_{\varphi}(G) = \mathcal{Q}_{1,c}^{R}(G,G) - \mathcal{Q}_{2,c}^{R}(G,G) \\
- \varphi\left[\mathcal{Q}_{1,q}^{R}(G,G,G) + \mathcal{Q}_{2,q}^{R}(G,G,G) - \mathcal{Q}_{3,q}^{R}(G,G,G) - \mathcal{Q}_{4,q}^{R}(G,G,G)\right] ,
\end{multline}
where $\varphi = \alpha$ for the original equation, and $\varphi = \alpha\mu(\pi\omega/L)^{\dv}$ for the rescaled equation of \cite{formerpaper}. 

\begin{remark}
The operator $\mathcal{Q}^{R}_{\alpha}$ is the Boltzmann--Nordheim operator associated with the truncated kernel $B\,\mathbf{1}_{|\bm{\xi}-\bm{\xi}_{*}| \leq R}$. Since the relative speed $|\bm{\xi}-\bm{\xi}_{*}|$ is invariant under collisions, this truncation preserves the collision invariants of the operator. Moreover, the integrand of \eqref{eq:BNE_OP} vanishes identically for quantum Maxwellians, which therefore remain equilibria of the truncated operator.
\end{remark}

\subsection{Separated quadrature and discrete convolutions}

Let $F$, $G$, $H$ be $2\pi$-periodic functions, with Fourier series $F(\bm{\xi}) = \sum_{\mathbf{k}\in\ZZ^{\dv}} \widehat{F}_{\mathbf{k}}\, e^{i\mathbf{k}\cdot\bm{\xi}}$; for longer expressions, we write $\fourier{F}_{\mathbf{k}} = \widehat{F}_{\mathbf{k}}$. Inserting these series in \eqref{eq:truncated}, each truncated operator becomes a trigonometric series. For instance,
\begin{equation*}
\fourier{\mathcal{Q}_{1,q}^{R}(F,G,H)}_{\mathbf{n}} = \sum_{\mathbf{k}+\mathbf{l}+\mathbf{m}=\mathbf{n}} \beta_{1,q}(\mathbf{k},\mathbf{l},\mathbf{m})\, \widehat{F}_{\mathbf{k}}\,\widehat{G}_{\mathbf{l}}\,\widehat{H}_{\mathbf{m}} \, , \qquad
\beta_{1,q}(\mathbf{k},\mathbf{l},\mathbf{m}) = \iint w \, e^{i\mathbf{k}\cdot\tilde{\bm{\xi}}'}\, e^{i\mathbf{l}\cdot\tilde{\bm{\xi}}'_{*}}\, e^{i\mathbf{m}\cdot\tilde{\bm{\xi}}} \, .
\end{equation*}
The kernel modes of the other five operators are obtained in the same way: each translated argument $\bm{\xi}+\tilde{\bm{\xi}}'$, $\bm{\xi}+\tilde{\bm{\xi}}'_{*}$ or $\bm{\xi}+\tilde{\bm{\xi}}$ of a function in \eqref{eq:truncated} contributes the factor $e^{i\mathbf{k}\cdot\tilde{\bm{\xi}}'}$, $e^{i\mathbf{k}\cdot\tilde{\bm{\xi}}'_{*}}$ or $e^{i\mathbf{k}\cdot\tilde{\bm{\xi}}}$, where $\mathbf{k}$ is the corresponding Fourier index, while the factor $F(\bm{\xi})$ contributes $1$. As in Section~\ref{sec:structure}, the kernel mode $\beta_{1,q}$ couples the three indices, so that a direct evaluation of the sum requires $\mathcal{O}(N^{3\dv})$ operations.

Now assume that the integral over $B(0,R)\times\Sp^{\dv-1}$ is approximated, for a given integer $P$, by a quadrature rule
\begin{equation} \label{quadrature_pb}
\iint w(\tilde{\bm{\xi}},\bm{\sigma})\, \psi(\tilde{\bm{\xi}},\bm{\sigma}) \, d\bm{\sigma}\,d\tilde{\bm{\xi}} \approx \sum_{p=0}^{P-1} \mathcal{W}_{p}^{R}\, \psi(\tilde{\bm{\xi}}_{p},\bm{\sigma}_{p}) \, ,
\end{equation}
whose nodes $(\tilde{\bm{\xi}}_{p},\bm{\sigma}_{p})$ and weights $\mathcal{W}_{p}^{R}$ (which include the kernel $w$) do not depend on the Fourier indices. Denoting by $\tilde{\bm{\xi}}'_{p}$ and $\tilde{\bm{\xi}}'_{*,p}$ the vectors \eqref{eq:shifts} associated with $(\tilde{\bm{\xi}}_{p},\bm{\sigma}_{p})$, and setting
\begin{equation*}
\mathcal{A}^{R}_{p}(\mathbf{k}) = e^{i\mathbf{k}\cdot\tilde{\bm{\xi}}'_{p}} \, , \qquad
\mathcal{B}^{R}_{p}(\mathbf{k}) = e^{i\mathbf{k}\cdot\tilde{\bm{\xi}}'_{*,p}} \, , \qquad
\mathcal{C}^{R}_{p}(\mathbf{k}) = e^{i\mathbf{k}\cdot\tilde{\bm{\xi}}_{p}} \, ,
\end{equation*}
the kernel modes become separated, for instance $\beta_{1,q}(\mathbf{k},\mathbf{l},\mathbf{m}) \approx \sum_{p} \mathcal{W}^{R}_{p}\,\mathcal{A}^{R}_{p}(\mathbf{k})\,\mathcal{B}^{R}_{p}(\mathbf{l})\,\mathcal{C}^{R}_{p}(\mathbf{m})$. Each sum over $\mathbf{k}+\mathbf{l}+\mathbf{m} = \mathbf{n}$ is then a discrete convolution, and we obtain
\begin{equation} \label{eq:fast_terms}
\begin{aligned}
\fourier{\mathcal{Q}_{1,c}^{R}(F,G)} &\approx \sum_{p=0}^{P-1} \mathcal{W}_{p}^{R}\, (\mathcal{A}^{R}_{p}\widehat{F}) \star (\mathcal{B}^{R}_{p}\widehat{G}) \, , \\
\fourier{\mathcal{Q}_{2,c}^{R}(F,G)} &\approx \sum_{p=0}^{P-1} \mathcal{W}_{p}^{R}\, \widehat{F} \star (\mathcal{C}^{R}_{p}\widehat{G}) \, , \\
\fourier{\mathcal{Q}_{1,q}^{R}(F,G,H)} &\approx \sum_{p=0}^{P-1} \mathcal{W}_{p}^{R}\, (\mathcal{A}^{R}_{p}\widehat{F}) \star (\mathcal{B}^{R}_{p}\widehat{G}) \star (\mathcal{C}^{R}_{p}\widehat{H}) \, , \\
\fourier{\mathcal{Q}_{2,q}^{R}(F,G,H)} &\approx \sum_{p=0}^{P-1} \mathcal{W}_{p}^{R}\, \widehat{F} \star (\mathcal{A}^{R}_{p}\widehat{G}) \star (\mathcal{B}^{R}_{p}\widehat{H}) \, , \\
\fourier{\mathcal{Q}_{3,q}^{R}(F,G,H)} &\approx \sum_{p=0}^{P-1} \mathcal{W}_{p}^{R}\, \widehat{F} \star (\mathcal{C}^{R}_{p}\widehat{G}) \star (\mathcal{A}^{R}_{p}\widehat{H}) \, , \\
\fourier{\mathcal{Q}_{4,q}^{R}(F,G,H)} &\approx \sum_{p=0}^{P-1} \mathcal{W}_{p}^{R}\, \widehat{F} \star (\mathcal{C}^{R}_{p}\widehat{G}) \star (\mathcal{B}^{R}_{p}\widehat{H}) \, ,
\end{aligned}
\end{equation}
where $(\mathcal{A}^{R}_{p}\widehat{F})_{\mathbf{k}} = \mathcal{A}^{R}_{p}(\mathbf{k})\,\widehat{F}_{\mathbf{k}}$ and $(u\star v)_{\mathbf{n}} = \sum_{\mathbf{k}+\mathbf{l}=\mathbf{n}} u_{\mathbf{k}}\,v_{\mathbf{l}}$. For instance, for $\mathcal{Q}_{1,q}^{R}$,
\begin{equation*}
\sum_{\mathbf{k}+\mathbf{l}+\mathbf{m}=\mathbf{n}} \mathcal{A}^{R}_{p}(\mathbf{k})\widehat{F}_{\mathbf{k}}\, \mathcal{B}^{R}_{p}(\mathbf{l})\widehat{G}_{\mathbf{l}}\, \mathcal{C}^{R}_{p}(\mathbf{m})\widehat{H}_{\mathbf{m}} = \bigl[(\mathcal{A}^{R}_{p}\widehat{F}) \star (\mathcal{B}^{R}_{p}\widehat{G}) \star (\mathcal{C}^{R}_{p}\widehat{H})\bigr]_{\mathbf{n}} \, .
\end{equation*}
Gathering the six terms, the Fourier coefficients of the collision operator \eqref{eq:Qphi} are approximated by
\begin{equation} \label{eq:fast_Q}
\fourier{\mathcal{Q}^{R}_{\varphi}(G)} \approx \sum_{p=0}^{P-1} \mathcal{W}_{p}^{R} \Bigl[ (\mathcal{A}^{R}_{p}\widehat{G}) \star (\mathcal{B}^{R}_{p}\widehat{G}) \star \bigl(\bm{\delta} - \varphi\, \mathcal{C}^{R}_{p}\widehat{G} - \varphi\, \widehat{G}\bigr) - \widehat{G} \star (\mathcal{C}^{R}_{p}\widehat{G}) \star \bigl(\bm{\delta} - \varphi\, \mathcal{A}^{R}_{p}\widehat{G} - \varphi\, \mathcal{B}^{R}_{p}\widehat{G}\bigr) \Bigr] ,
\end{equation}
where $\bm{\delta}$ is the unit of the convolution, namely $\bm{\delta}_{\mathbf{n}} = 1$ if $\mathbf{n} = \mathbf{0}$ and $0$ otherwise.

Formula \eqref{eq:fast_Q} has a simple interpretation in physical space. The sequence $\mathcal{A}^{R}_{p}\widehat{G}$ contains the Fourier coefficients of the translated function $\bm{\xi} \mapsto G(\bm{\xi}+\tilde{\bm{\xi}}'_{p})$, and the convolution of Fourier coefficients corresponds to the product of functions. Up to the truncation of the Fourier series, \eqref{eq:fast_Q} is thus the quadrature rule \eqref{quadrature_pb} applied to the integrand of $\mathcal{Q}^{R}_{\varphi}$:
\begin{multline*}
\mathcal{Q}^{R}_{\varphi}(G)(\bm{\xi}) \approx \sum_{p=0}^{P-1} \mathcal{W}_{p}^{R} \Bigl[ G(\bm{\xi}+\tilde{\bm{\xi}}'_{p})\,G(\bm{\xi}+\tilde{\bm{\xi}}'_{*,p})\,\bigl(1-\varphi\,G(\bm{\xi}+\tilde{\bm{\xi}}_{p})-\varphi\,G(\bm{\xi})\bigr) \\
- G(\bm{\xi})\,G(\bm{\xi}+\tilde{\bm{\xi}}_{p})\,\bigl(1-\varphi\,G(\bm{\xi}+\tilde{\bm{\xi}}'_{p})-\varphi\,G(\bm{\xi}+\tilde{\bm{\xi}}'_{*,p})\bigr) \Bigr] ,
\end{multline*}
in which the translates of $G$ are computed spectrally. In practice, the Fourier series are truncated to the modes $\mathbf{k} \in I_{N}$, and each quadrature node requires a fixed number of FFTs of size $N^{\dv}$. The cost of the evaluation of the whole collision operator is therefore $\mathcal{O}(P N^{\dv}\log N)$, for the trilinear terms as well as for the bilinear ones.

\subsection{Choice of the quadrature}

It remains to build the quadrature rule \eqref{quadrature_pb}. In polar coordinates $\tilde{\bm{\xi}} = \rho\,\mathbf{e}$, with $\rho \in [0,R]$ and $\mathbf{e} \in \Sp^{\dv-1}$,
\begin{equation*}
\iint w\,\psi \, d\bm{\sigma}\,d\tilde{\bm{\xi}} = \int_{0}^{R} \int_{\Sp^{\dv-1}} \int_{\Sp^{\dv-1}} w(\rho\,\mathbf{e},\bm{\sigma})\, \psi(\rho\,\mathbf{e},\bm{\sigma}) \, \rho^{\dv-1}\, d\bm{\sigma}\,d\mathbf{e}\,d\rho \, .
\end{equation*}
We denote by $x^{(M)}_{j}$ and $\omega^{(M)}_{j}$, $0 \leq j < M$, the nodes and weights of the Gauss--Legendre rule with $M$ points on $[-1,1]$ (see \eg \cite{shen2011spectral}). The radial integral is approximated with the rule with $P_{1}$ points, with nodes $\rho_{p_{1}} = R(x^{(P_{1})}_{p_{1}}+1)/2$. The two angular integrals are discretized as follows, and in both cases the nodes are numbered as $p = p_{1} + P_{1}(p_{2} + P_{2}\,p_{3})$, with $P = P_{1}P_{2}P_{3}$.

\paragraph{2D case} We write $\mathbf{e} = \mathbf{e}_{\vartheta}$ and $\bm{\sigma} = \mathbf{e}_{\theta}$, with $\mathbf{e}_{\theta} = (\cos\theta,\sin\theta)$, and approximate the integrals over $\vartheta, \theta \in [0,2\pi]$ with Gauss--Legendre rules with $P_{2}$ and $P_{3}$ points, mapped from $[-1,1]$ to $[0,2\pi]$, with nodes $\vartheta_{p_{2}} = \pi(x^{(P_{2})}_{p_{2}}+1)$ and $\theta_{p_{3}} = \pi(x^{(P_{3})}_{p_{3}}+1)$. This gives
\begin{equation*}
\tilde{\bm{\xi}}_{p} = \rho_{p_{1}}\,\mathbf{e}_{\vartheta_{p_{2}}} \, , \qquad
\bm{\sigma}_{p} = \mathbf{e}_{\theta_{p_{3}}} \, , \qquad
\mathcal{W}^{R}_{p} = \frac{\pi^{2} R}{2}\, \omega^{(P_{1})}_{p_{1}}\,\omega^{(P_{2})}_{p_{2}}\,\omega^{(P_{3})}_{p_{3}}\, \rho_{p_{1}}\, w(\tilde{\bm{\xi}}_{p},\bm{\sigma}_{p}) \, .
\end{equation*}

\paragraph{3D case} The integrals over $\Sp^{2}$ are approximated with Lebedev's quadrature rules \cite{LebedevLaikov1999}, as in \cite{GambaHaackHauckHu2017}. Their nodes are invariant under the octahedral rotation group, and they integrate exactly all the spherical harmonics up to a given degree; we use the tabulated nodes and weights of \cite{LebedevLaikov1999}. Writing these rules as $\int_{\Sp^{2}} \psi(\mathbf{e})\,d\mathbf{e} \approx 4\pi \sum_{j} \omega^{\mathrm{Leb}}_{j}\, \psi(\mathbf{e}^{\mathrm{Leb}}_{j})$, with weights summing to one, and indexing their nodes by $p_{2}$ for $\mathbf{e}$ and by $p_{3}$ for $\bm{\sigma}$, we obtain
\begin{equation*}
\tilde{\bm{\xi}}_{p} = \rho_{p_{1}}\,\mathbf{e}^{\mathrm{Leb}}_{p_{2}} \, , \qquad
\bm{\sigma}_{p} = \mathbf{e}^{\mathrm{Leb}}_{p_{3}} \, , \qquad
\mathcal{W}^{R}_{p} = 8\pi^{2} R\, \omega^{(P_{1})}_{p_{1}}\,\omega^{\mathrm{Leb}}_{p_{2}}\,\omega^{\mathrm{Leb}}_{p_{3}}\, \rho_{p_{1}}^{2}\, w(\tilde{\bm{\xi}}_{p},\bm{\sigma}_{p}) \, .
\end{equation*}

\input{./numerical_results/numerics_section.tex}
\FloatBarrier

  \section{Conclusion and perspectives}
\label{sec:conclusion}

We have presented a fast deterministic algorithm for the spatially homogeneous Boltzmann--Nordheim collision operator. The collision integral is written in relative-velocity variables and discretized with a quadrature rule whose nodes do not depend on the velocity variable. All six terms of the operator, including the trilinear quantum ones, then become finite sums of discrete convolutions, computed with FFTs in $\mathcal{O}(PN^{\dv}\log N)$ operations. This removes the main bottleneck of the spectral--Galerkin method used in the first part of this work \cite{formerpaper}, namely the trilinear term $\mathcal{Q}_{1,q}$, whose cost was $\mathcal{O}(PN^{2\dv}\log N)$.

The numerical experiments lead to three conclusions. First, the fast algorithm retains the spectral accuracy of the method on quantum equilibria, in two and three velocity dimensions and for both bosons and fermions, even with small quadratures. Second, a single evaluation of the collision operator is about three orders of magnitude faster than with the classical method, which brings $128^{3}$ velocity grids within reach. Third, close to the degeneracy thresholds, the method reproduces the concentration of bosonic distributions and the formation of the Fermi--Dirac plateau.

These experiments also show the limits of a spectral method on a uniform grid. Close to Bose--Einstein condensation, the limit state becomes too peaked to be resolved, and the residual increases as soon as the peak is under-resolved. Close to Fermi--Dirac saturation, the limit state is nearly discontinuous and Gibbs oscillations appear. Moreover, the accuracy depends on the size of the computational domain, which has to be chosen together with the velocity rescaling.

Several extensions are natural. Combining the fast algorithm with the moment-preserving or equilibrium-preserving corrections of \cite{FilbetPareschiRey:2015,PareschiRey2020,pareschi2021moment} should improve the long-time behavior of the numerical solutions. Resolving the formation of a condensate, and investigating numerically the blow-up behavior studied in \cite{EscobedoVelazquez2015}, would require velocity grids adapted to singular profiles. Finally, the reduced cost of the collision operator opens the way to simulations of the spatially inhomogeneous equation ($\tau = 1$), which will be the subject of future work.

\section*{Declaration of generative AI use}
During the preparation of this manuscript, the authors used Claude Opus 5.5 (Anthropic) to assist
with the writing: language editing and proofreading, restructuring and shortening the
presentation from the authors' material. The
numerical method, the code, the simulations, and all numerical results and figures are
the authors' own. The authors reviewed, edited, and verified all the content, and take
full responsibility for the manuscript.

\section*{Data availability}
All data supporting the findings of this study are included in this article and its Supplementary Material, which contains the complete set of accuracy tables and additional snapshots of the relaxation simulations. These data were generated with version~1.1 of the KINEBEC code~\cite{KINEBEC}, which includes the fast algorithm of Section~\ref{fast_algo_Gamba} and is available under the GNU GPL v3 license at \url{https://hal.science/hal-03464411}. The raw simulation outputs are available from the corresponding author on reasonable request.

  \bibliographystyle{acm}
  \bibliography{biblio}
\end{document}


\maketitle

This supplement collects the complete numerical data summarized in Section~3 of the main text.

\section{Spectral accuracy of the fast algorithm}

The tables below report the residual $\|\mathcal{Q}_{\alpha}^{R}(f_{h}^{\infty})\|_{\ell^{\infty}}$ of the fast algorithm, initialized with the quantum Maxwellian $f_{h}^{\infty}$, for all the domain sizes $L$, standard deviations $\sigma$ and quadrature parameters $(P_{1},P_{2},P_{3})$ that we tested, with and without velocity rescaling, and for the two mean velocities $\mathbf{u}^{0} = \mathbf{u}_{b}$ and $\mathbf{u}^{0} = \mathbf{0}$ defined in the main text. A dash indicates that the computation failed (NaN values).

\subsection{2D Fermi--Dirac particles}
\input{./numerical_results/spectral_accuracy/fermions_2d_forceconvol.tex}
\clearpage
\subsection{2D Bose--Einstein particles}
\input{./numerical_results/spectral_accuracy/bosons_2d_forceconvol.tex}
\clearpage
\subsection{3D Fermi--Dirac particles}
\input{./numerical_results/spectral_accuracy/fermions_3d_forceconvol.tex}
\clearpage
\subsection{3D Bose--Einstein particles}
\input{./numerical_results/spectral_accuracy/bosons_3d_forceconvol.tex}
\clearpage

\section{Relaxation towards equilibrium: complete time series}

\subsection{3D Bose--Einstein particles, $\hbar = 0.99\,\hbar^{*}$}
\input{./numerical_results/relaxation/bosons_3d/classical_maxwellian/hbarmax0.99_L6.0_norescale_residual_RK2_convol64-6-6_N128/bosons_3d_forceconvol.tex}
\clearpage
\subsection{3D Fermi--Dirac particles, $\hbar = 0.99\,\hbar^{*}$}
\input{./numerical_results/relaxation/fermions_3d/classical_maxwellian/hbarmax0.99_L8.0_norescale_residual_RK2_convol64-6-6_N128/fermions_3d_forceconvol.tex}

%% file: numerical_results/numerics_section.tex
\section{Numerical results}
\label{sec:numerics}

All simulations in this section were performed with the KINEBEC code \cite{KINEBEC}, in which the fast algorithm of Section~\ref{fast_algo_Gamba} has been implemented alongside the classical spectral method of \cite{FilbetHuJin:2012,formerpaper}. We assess the fast algorithm in three respects: its spectral accuracy on steady states (Section~\ref{sec:num_spectral}), its computational cost compared with the classical method (Section~\ref{sec:num_cost}), and its long-time behavior close to the degenerate regimes (Section~\ref{sec:num_relaxation}). The Supplementary Material contains the complete set of accuracy tables and additional snapshots of the relaxation simulations.

\subsection{Spectral accuracy}
\label{sec:num_spectral}

We follow the protocol of \cite[Section~4.2]{formerpaper}: the solver is initialized with a discretized quantum Maxwellian $f_{h}^{\infty}$, which is a steady state of the continuous equation, and we monitor the residual $\|\mathcal{Q}_{\alpha}^{R}(f_{h}^{\infty})\|_{\ell^{\infty}}$ as the velocity grid is refined; for a spectrally accurate method, it should decay faster than any power of the grid step. As in \cite{formerpaper}, we take $\hbar = 3$ to emphasize quantum effects, $\rho^{0} = 1$ (except in the 3D bosonic case, where $\rho^{0} = 0.2$ keeps the test away from condensation), $\sigma \in \{0.5, 1\}$, and either $\mathbf{u}^{0} = \mathbf{0}$ or the off-centered mean velocity
\begin{equation*}
\mathbf{u}_{b} = \frac{8}{3\sqrt{2}+2}\,(1,1)^{T} \ \text{ in 2D}, \qquad
\mathbf{u}_{b} = \frac{4}{3+\sqrt{2}}\,\bigl(1,1,\sqrt{2}\bigr)^{T} \ \text{ in 3D}.
\end{equation*}
The truncation radius is $R = S$, where $S$ is the radius of the ball to which the distribution is restricted in \cite{formerpaper}, and $\pi = (3+\sqrt{2})\,S/2$, so that the truncation of the distribution is determined by the half-width $L$ of the computational domain. This domain is $[-L,L]^{\dv}$ for the unrescaled method and $\mathbf{u}_{h}^{0} + [-L/\omega_{h}^{0}, L/\omega_{h}^{0}]^{\dv}$ when the velocity rescaling of \cite{Filbet:2004,FilbetRey:2012,formerpaper} is activated. Compared with \cite{formerpaper}, the new numerical parameters are the quadrature sizes $(P_{1},P_{2},P_{3})$ of Section~\ref{fast_algo_Gamba}. 

Tables~\ref{tab:spectral_2d} and~\ref{tab:spectral_3d} report the residual for $\sigma = 1$ on the domain $L = 8$, which is well suited to these moments, for the coarsest and finest quadratures that we tested. They lead to three observations.
\begin{itemize}
\item The residual converges spectrally to machine precision in all four cases, on a $128^{2}$ (fermions) or $256^{2}$ (bosons) grid in 2D and on a $128^{3}$ grid in 3D. The separated quadrature on which the fast algorithm relies therefore does not degrade the spectral accuracy of the method.
\item The size of the quadrature has only a secondary influence: refining it improves the residual by at most about one order of magnitude on intermediate grids (for instance from $3.1\times10^{-8}$ to $1.1\times10^{-9}$ for 2D bosons on the $128^{2}$ grid), and has no effect once machine precision is reached. Even the smallest quadratures are thus sufficient for these smooth equilibria.
\item As for the classical method \cite{formerpaper}, the velocity rescaling reduces the residual by two to four orders of magnitude on these tests (for instance $4.1\times10^{-10}$ instead of $1.0\times10^{-6}$ for 3D fermions on the $64^{3}$ grid). Since the rescaled grid is centered at $\mathbf{u}_{h}^{0}$, the rescaled residuals obtained with $\mathbf{u}^{0} = \mathbf{0}$ and $\mathbf{u}^{0} = \mathbf{u}_{b}$ coincide to several digits once the distribution is resolved; we therefore only report the latter.
\end{itemize}

\begin{table}[t]
\centering\small
\setlength{\tabcolsep}{4pt}
\begin{tabular}{c|ccc|ccc}
\hline
 & \multicolumn{3}{c|}{Fermi--Dirac, $\rho^0=1$} & \multicolumn{3}{c}{Bose--Einstein, $\rho^0=1$} \\
 & \multicolumn{2}{c}{rescaled} & unrescaled & \multicolumn{2}{c}{rescaled} & unrescaled \\
Grid & $(16,8,8)$ & $(64,32,32)$ & $(64,32,32)$ & $(16,8,8)$ & $(64,32,32)$ & $(64,32,32)$ \\
\hline
$16^{2}$ & 7.0e-04 & 3.3e-04 & 4.3e-02 & 5.8e-01 & 7.2e-01 & 2.0e+01 \\
$32^{2}$ & 3.0e-06 & 1.1e-06 & 3.2e-04 & 1.4e-02 & 1.8e-02 & 6.2e-01 \\
$64^{2}$ & 3.0e-10 & 8.0e-11 & 4.5e-08 & 5.5e-05 & 5.3e-05 & 1.4e-02 \\
$128^{2}$ & 9.7e-17 & 9.7e-17 & 1.6e-14 & 3.1e-08 & 1.1e-09 & 6.1e-07 \\
$256^{2}$ & 1.1e-16 & 1.3e-16 & 1.9e-14 & 3.1e-15 & 2.9e-15 & 6.0e-13 \\
\hline
\end{tabular}
\caption{\textbf{Spectral accuracy, 2D.} Residual $\|\mathcal{Q}_{\alpha}^{R}(f_{h}^{\infty})\|_{\ell^{\infty}}$ of the fast algorithm for the quantum Maxwellian with $\hbar = 3$, $\sigma = 1$ and $\mathbf{u}^{0} = \mathbf{u}_{b}$, on $[-8,8]^{2}$ ($z = 3.18872$ for fermions, $z = 0.761264$ for bosons). Column headers give the quadrature parameters $(P_{1},P_{2},P_{3})$.}\label{tab:spectral_2d}
\end{table}

\begin{table}[t]
\centering\small
\setlength{\tabcolsep}{4pt}
\begin{tabular}{c|ccc|ccc}
\hline
 & \multicolumn{3}{c|}{Fermi--Dirac, $\rho^0=1$} & \multicolumn{3}{c}{Bose--Einstein, $\rho^0=0.2$} \\
 & \multicolumn{2}{c}{rescaled} & unrescaled & \multicolumn{2}{c}{rescaled} & unrescaled \\
Grid & $(16,1,1)$ & $(64,4,4)$ & $(64,4,4)$ & $(16,1,1)$ & $(64,4,4)$ & $(64,4,4)$ \\
\hline
$8^{3}$ & 8.4e-02 & 3.1e-02 & 2.6e+01 & 1.4e+00 & 4.5e-01 & 5.9e-01 \\
$16^{3}$ & 4.0e-03 & 1.0e-03 & 1.8e+00 & 3.7e-03 & 9.3e-04 & 9.2e-01 \\
$32^{3}$ & 2.9e-05 & 4.9e-06 & 6.8e-03 & 1.5e-05 & 8.6e-07 & 1.4e-03 \\
$64^{3}$ & 8.7e-10 & 4.1e-10 & 1.0e-06 & 1.8e-10 & 2.5e-11 & 6.2e-08 \\
$128^{3}$ & 2.5e-16 & 2.1e-16 & 2.4e-13 & 5.3e-17 & 2.7e-17 & 4.6e-14 \\
\hline
\end{tabular}
\caption{\textbf{Spectral accuracy, 3D.} Residual $\|\mathcal{Q}_{\alpha}^{R}(f_{h}^{\infty})\|_{\ell^{\infty}}$ of the fast algorithm for the quantum Maxwellian with $\hbar = 3$, $\sigma = 1$ and $\mathbf{u}^{0} = \mathbf{u}_{b}$, on $[-8,8]^{3}$ ($z = 3.09922$ for fermions, $z = 0.303545$ for bosons). Column headers give the quadrature parameters $(P_{1},P_{2},P_{3})$.}\label{tab:spectral_3d}
\end{table}

The sharper equilibria obtained with $\sigma = 0.5$ are more sensitive to the choice of the domain, as shown in Table~\ref{tab:spectral_L}. No single value of $L$ is optimal for all cases: the fermionic residuals are smallest for $L = 4$ or $6$, whereas the 2D bosonic residuals deteriorate by about three orders of magnitude or more between $L = 4$ and $L = 6$. This reflects the usual compromise between truncating the tails of the distribution (small $L$) and under-resolving its core (large $L$), and the same sensitivity was observed for the classical method \cite[Table~3]{formerpaper}. Note also that the rescaled method is not uniformly better on these sharper tests: for 3D fermions with $L = 2$, the unrescaled residual is three orders of magnitude smaller. Since the rescaling modifies the effective domain through $\omega_{h}^{0}$, the value of $L$ has to be chosen jointly with the use of rescaling.

\begin{table}[t]
\centering\small
\begin{tabular}{l|c|c|c|c}
\hline
 & & rescaled & \multicolumn{2}{c}{unrescaled} \\
Case (grid) & $L$ & $\mathbf{u}^{0}=\mathbf{u}_{b}$ & $\mathbf{u}^{0}=\mathbf{u}_{b}$ & $\mathbf{u}^{0}=\mathbf{0}$ \\
\hline
\multirow{3}{*}{2D Fermi--Dirac ($256^{2}$)} & 2 & 3.6e-14 & 3.0e-08 & 5.0e-14 \\
 & 4 & 8.6e-17 & 2.0e-11 & 1.2e-11 \\
 & 6 & 9.0e-17 & 7.3e-15 & 8.1e-15 \\
\hline
\multirow{3}{*}{2D Bose--Einstein ($256^{2}$)} & 2 & 8.8e-09 & 2.4e-08 & 1.6e-04 \\
 & 4 & 6.9e-08 & 7.0e-09 & 5.0e-08 \\
 & 6 & 4.0e-05 & 3.6e-04 & 1.8e-05 \\
\hline
\multirow{3}{*}{3D Fermi--Dirac ($128^{3}$)} & 2 & 3.1e-06 & 2.8e-09 & 5.1e-08 \\
 & 4 & 2.6e-14 & 7.4e-11 & 1.2e-10 \\
 & 6 & 6.1e-11 & 4.8e-10 & 1.9e-11 \\
\hline
\multirow{3}{*}{3D Bose--Einstein ($128^{3}$)} & 2 & 8.0e-10 & 3.8e-09 & 2.7e-06 \\
 & 4 & 1.1e-11 & 4.6e-10 & 2.7e-10 \\
 & 6 & 2.3e-08 & 8.2e-07 & 2.9e-08 \\
\hline
\end{tabular}
\caption{\textbf{Influence of the domain size.} Residual $\|\mathcal{Q}_{\alpha}^{R}(f_{h}^{\infty})\|_{\ell^{\infty}}$ on the finest grid for the sharper quantum Maxwellians ($\hbar = 3$, $\sigma = 0.5$), with $(P_{1},P_{2},P_{3}) = (64,32,32)$ in 2D and $(64,4,4)$ in 3D.}\label{tab:spectral_L}
\end{table}

\subsection{Computational cost}
\label{sec:num_cost}

\begin{figure}[t]
\centering
\includegraphics[width=0.7\textwidth]{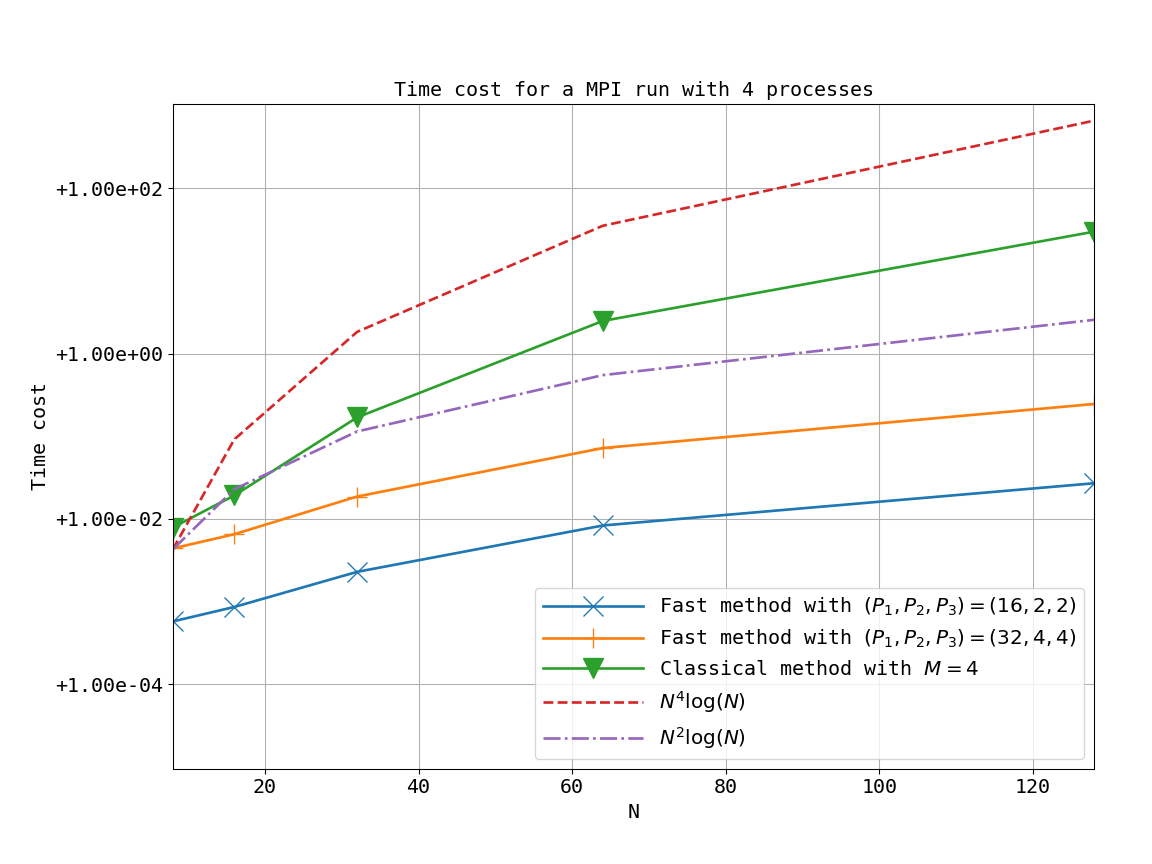}\\
\includegraphics[width=0.7\textwidth]{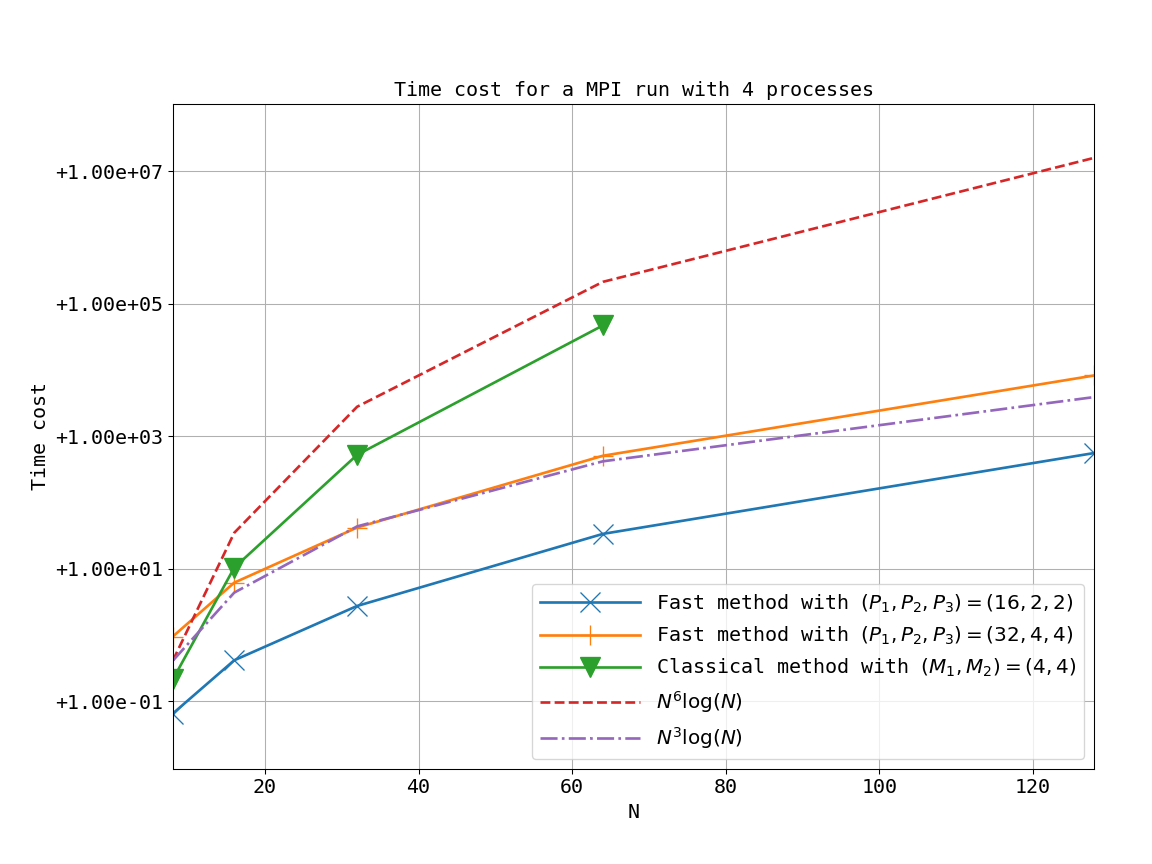}
\caption{\textbf{Computational cost.} CPU time of one evaluation of the collision operator as a function of $N$, for the fast and classical methods, compared with the theoretical complexities $\mathcal{O}(N^{2}\log N)$ and $\mathcal{O}(N^{4}\log N)$ in 2D (top), and $\mathcal{O}(N^{3}\log N)$ and $\mathcal{O}(N^{6}\log N)$ in 3D (bottom).}\label{fig:timecost}
\end{figure}

We now compare the fast algorithm with the classical method of \cite{FilbetHuJin:2012,formerpaper}, in which the trilinear term $\mathcal{Q}_{1,q}^{R}$ alone requires $\mathcal{O}(P N^{2\dv}\log N)$ operations (see Section~\ref{sec:structure}), whereas the fast algorithm computes all the terms in $\mathcal{O}(P N^{\dv}\log N)$ operations. To quantify the gain, we measure the CPU time of a single evaluation of the collision operator for the Fermi--Dirac quantum Maxwellian with $\hbar = 0.1$, $\rho = e = 1$ and $\mathbf{u} = \mathbf{0}$, on the domain $[-6,6]^{\dv}$. All runs use the MPI version of the code with 4 processes on an Intel Core i5-10500 CPU. The results are gathered in Table~\ref{tab:timecost} and Figure~\ref{fig:timecost}.

The gain is substantial. On the $128^{2}$ grid, the fast method with $(P_{1},P_{2},P_{3}) = (16,2,2)$ evaluates the operator in $0.027$\,s, against $29.8$\,s for the classical method, a speed-up of about $1100$. In 3D, the speed-up reaches about $1400$ on the $64^{3}$ grid ($33.6$\,s against about $13$ hours), and the classical method could not be run on the $128^{3}$ grid in a reasonable time, whereas the fast method requires less than ten minutes. In 2D, where $P = P_{1}P_{2}P_{3}$ is the number of quadrature nodes, multiplying $P$ by $8$ increases the cost by a factor of about $9$, in agreement with the linear dependence on $P$. This gain comes at no cost in accuracy: on the finest grids, the residuals of the fast method are smaller than those of the classical method. Finally, the measured costs grow at rates comparable to the theoretical complexities as $N$ increases (Figure~\ref{fig:timecost}).

\begin{table}[t]
\centering\small
\setlength{\tabcolsep}{4pt}
\begin{tabular}{c|cc|cc|cc}
\hline
 & \multicolumn{2}{c|}{Fast, $(16,2,2)$} & \multicolumn{2}{c|}{Fast, $(32,4,4)$} & \multicolumn{2}{c}{Classical} \\
Grid & Time (s) & Residual & Time (s) & Residual & Time (s) & Residual \\
\hline
\multicolumn{7}{c}{$\dv = 2$ (classical method with $M = 4$)} \\
\hline
$8^{2}$ & 5.770e-04 & 2.865e-03 & 4.406e-03 & 2.708e+00 & 7.881e-03 & 3.923e+00 \\
$16^{2}$ & 8.630e-04 & 8.299e-05 & 6.539e-03 & 6.491e-04 & 1.926e-02 & 4.641e-04 \\
$32^{2}$ & 2.295e-03 & 2.558e-11 & 1.868e-02 & 5.562e-10 & 1.690e-01 & 5.972e-09 \\
$64^{2}$ & 8.345e-03 & 3.319e-14 & 7.204e-02 & 1.200e-10 & 2.482e+00 & 5.713e-09 \\
$128^{2}$ & 2.707e-02 & 3.555e-14 & 2.458e-01 & 8.233e-11 & 2.982e+01 & 5.199e-09 \\
\hline
\multicolumn{7}{c}{$\dv = 3$ (classical method with $(M_{1},M_{2}) = (4,4)$)} \\
\hline
$8^{3}$ & 6.517e-02 & 1.161e+02 & 9.489e-01 & 1.254e+02 & 2.131e-01 & 1.158e+02 \\
$16^{3}$ & 4.155e-01 & 1.238e-01 & 6.169e+00 & 1.442e-02 & 1.039e+01 & 3.369e-03 \\
$32^{3}$ & 2.745e+00 & 9.566e-09 & 4.191e+01 & 1.086e-09 & 5.246e+02 & 2.050e-08 \\
$64^{3}$ & 3.361e+01 & 1.760e-09 & 5.080e+02 & 1.349e-09 & 4.714e+04 & 2.421e-08 \\
$128^{3}$ & 5.595e+02 & 2.124e-09 & 8.285e+03 & 4.292e-10 & -- & -- \\
\hline
\end{tabular}
\caption{\textbf{Computational cost.} CPU time of one evaluation of the collision operator and residual $\|\mathcal{Q}_{\alpha}^{R}(f_{h})\|_{\ell^{\infty}}$, for the fast method with quadrature parameters $(P_{1},P_{2},P_{3})$ and for the classical method (Fermi--Dirac case, $\hbar = 0.1$, MPI run with 4 processes).}\label{tab:timecost}
\end{table}

\subsection{Relaxation towards equilibrium}
\label{sec:num_relaxation}

We finally investigate the ability of the fast algorithm to capture the long-time behavior of the solution in the regimes that are most demanding for a spectral method, namely close to Bose--Einstein condensation ($\alpha < 0$) and to Fermi--Dirac saturation ($\alpha > 0$). We recall from \cite{formerpaper} that, for given initial moments $\rho^{0}$ and $e^{0}$ in 3D, these degenerate regimes are reached when $\hbar \geq \hbar^{*}$, with
\begin{equation*}
\hbar^{*} = \frac{1}{(\rho^{0})^{1/3}}\left(\frac{4\pi e^{0}}{3}\right)^{1/2}\frac{\zeta(3/2)^{5/6}}{\zeta(5/2)^{1/2}} \ \ \text{(bosons)}, \qquad
\hbar^{*} = \left(\frac{K_{3}}{\rho^{0}}\right)^{1/3}\left(\frac{4\pi e^{0}}{3}\right)^{1/2} \ \ \text{(fermions)},
\end{equation*}
where $K_{3} = \frac{5}{3}\sqrt{10/\pi}$ and $\zeta$ denotes the Riemann zeta function. All the simulations below share the following setting:
\begin{itemize}
\item the initial datum is the classical Maxwellian $f^{0}(\mathbf{v}) = \rho^{0}(2\pi\sigma^{0})^{-3/2}\exp\bigl(-|\mathbf{v}-\mathbf{u}^{0}|^{2}/(2\sigma^{0})\bigr)$ with $(\rho^{0},\mathbf{u}^{0},\sigma^{0}) = (1,\mathbf{0},1)$, so that $e^{0} = 3/2$, and $\hbar^{*} \approx 4.8176$ for bosons and $\hbar^{*} \approx 3.6045$ for fermions;
\item $\hbar = 0.99\,\hbar^{*}$, just below the degeneracy threshold;
\item the velocity grid has $128^{3}$ points, the quadrature parameters are $(P_{1},P_{2},P_{3}) = (64,6,6)$, and the time integration uses a second-order Runge--Kutta scheme with $\Delta t = 10^{-3}$, without velocity rescaling. 
\end{itemize}
Note that the initial datum is truncated to the ball $B(0,SL/\pi)$ by the anti-aliasing procedure of \cite{formerpaper}. On the domains used below, this ball has radius $2.72$ ($L = 6$) or $3.62$ ($L = 8$), and contains $94.0\%$ or $99.6\%$ of the mass of $f^{0}$, which explains the discrete masses $\rho_{h} \approx 0.94$ and $\rho_{h}^{0} \approx 0.996$ reported below.

\begin{figure}[t]
\centering
\includegraphics[width=0.24\textwidth]{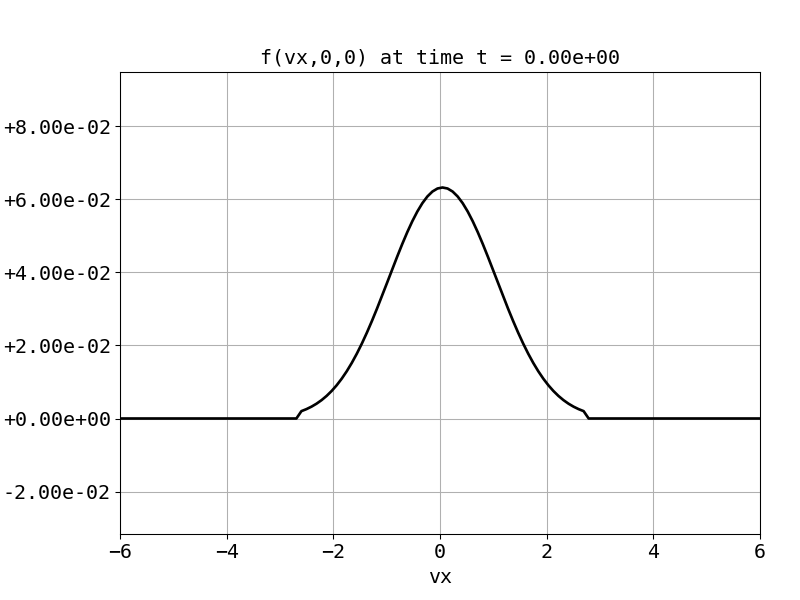}\hfill
\includegraphics[width=0.24\textwidth]{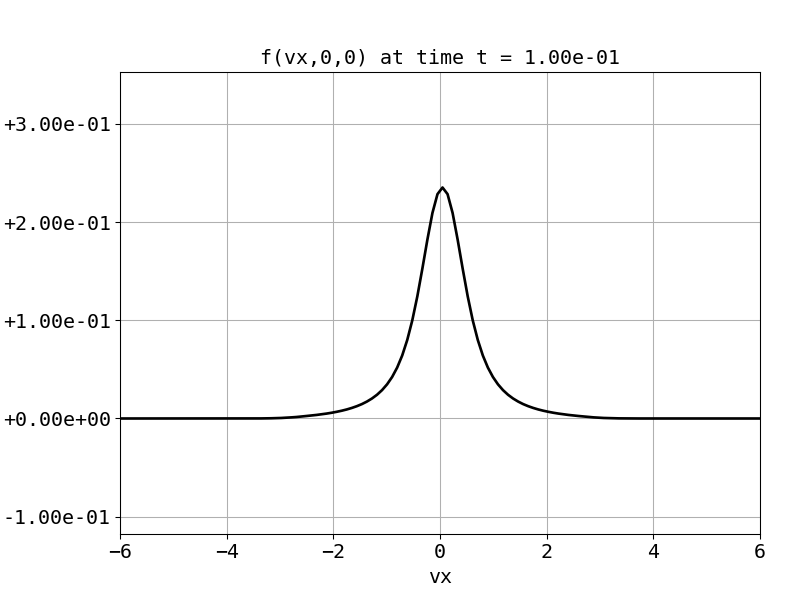}\hfill
\includegraphics[width=0.24\textwidth]{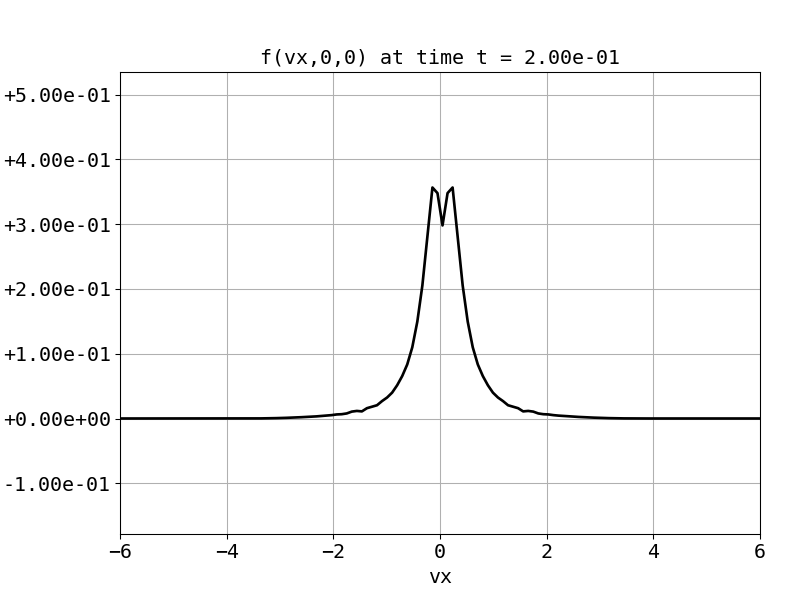}\hfill
\includegraphics[width=0.24\textwidth]{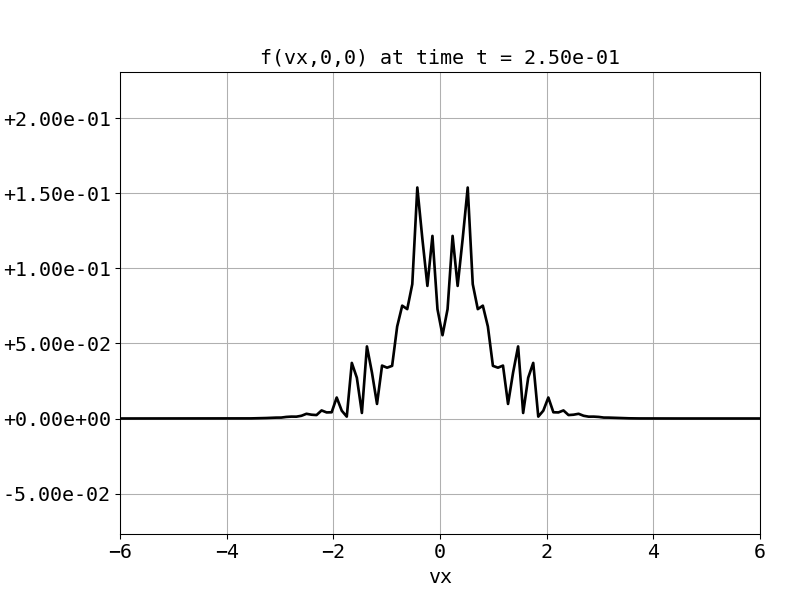}\\[1ex]
\includegraphics[width=0.7\textwidth]{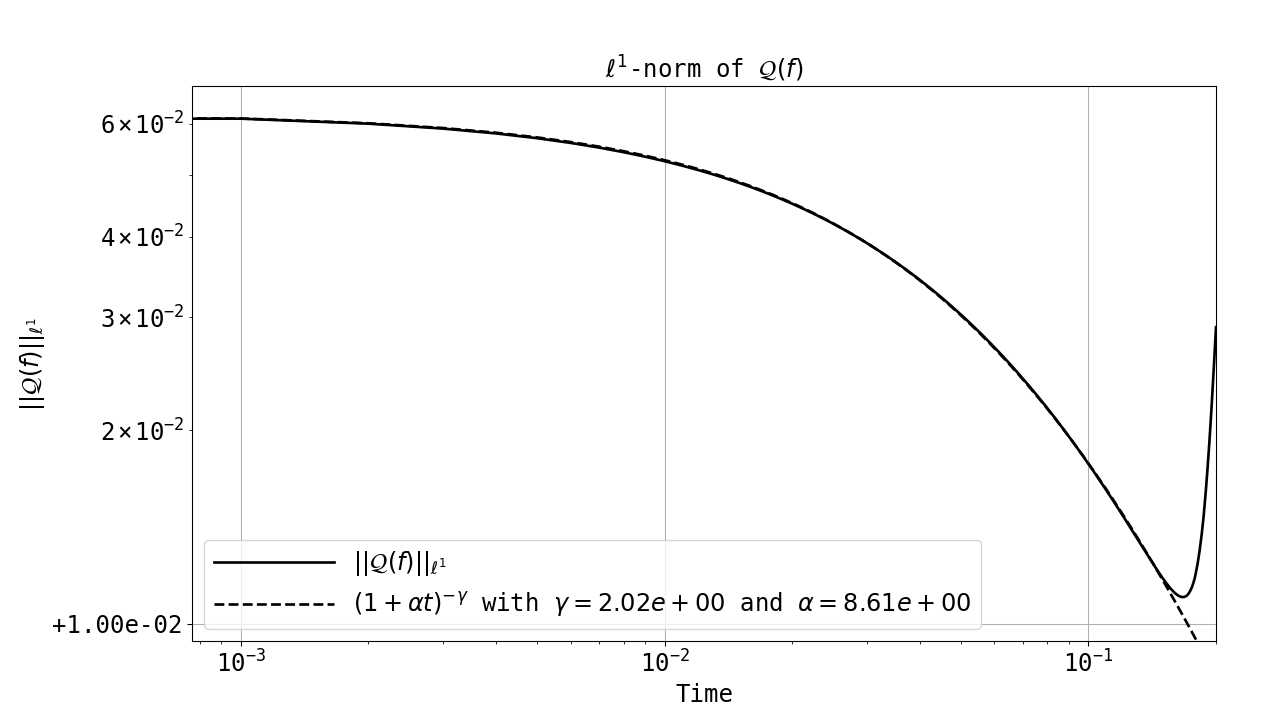}\\
\includegraphics[width=0.7\textwidth]{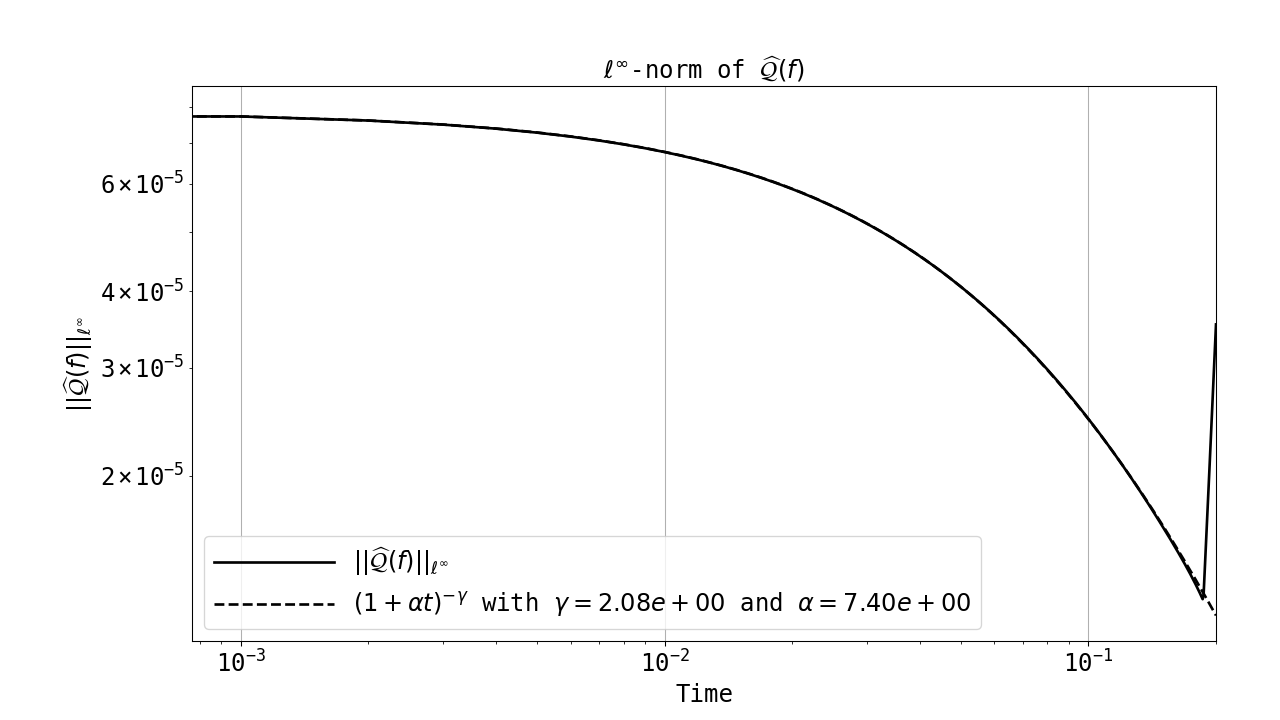}
\caption{\textbf{3D Bose--Einstein case, $\hbar = 0.99\,\hbar^{*}$.} Top row: profiles $v_{x}\mapsto f_{h}(t,v_{x},0,0)$ at $t = 0$, $0.1$, $0.2$ and $0.25$. Middle and bottom: residual norms $\|\mathcal{Q}_{\alpha}^{R}(f_{h})\|_{\ell^{1}}$ (middle) and $\|\fourier{\mathcal{Q}_{\alpha}^{R}(f_{h})}\|_{\ell^{\infty}}$ (bottom), each with a least-squares fit of $t\mapsto(1+\alpha t)^{-\gamma}$ on $[0,0.15]$. In the legends, $\alpha$ and $\gamma$ are fitting parameters, unrelated to the quantum parameter and to the kernel exponent.}\label{fig:bosons_3d_relaxation}
\end{figure}

\paragraph{Bose--Einstein particles} The computation is performed on $[-6,6]^{3}$; see Figure~\ref{fig:bosons_3d_relaxation}. As expected, the distribution concentrates around $\mathbf{u}^{0} = \mathbf{0}$: its central value increases from $6.3\times10^{-2}$ at $t = 0$ to about $0.35$ at $t = 0.2$. Since $\hbar$ lies just below $\hbar^{*}$, the limit state is a regular but very peaked quantum Maxwellian, with fugacity close to $1$. From $t \approx 0.2$ on, the grid step is no longer sufficient to resolve the peak, and spurious oscillations appear at $t = 0.25$. The discrete mass $\rho_{h} \approx 0.94$, mean velocity ($|\mathbf{u}_{h}| \approx 10^{-10}$) and temperature $T_{h} \approx 1.67$ are nevertheless preserved on the time interval $[0,2.5]$. 

Before the onset of under-resolution, the residual norms decrease and are well fitted on $[0,0.15]$ by an algebraic law $t\mapsto(1+\alpha t)^{-\gamma}$, with $\gamma \approx 2.0$ for $\|\mathcal{Q}_{\alpha}^{R}(f_{h})\|_{\ell^{1}}$ and $\gamma \approx 2.1$ for $\|\fourier{\mathcal{Q}_{\alpha}^{R}(f_{h})}\|_{\ell^{\infty}}$ (fits obtained with the SciPy function \texttt{curve\_fit}). Both norms then increase sharply, as the solution is no longer resolved. Capturing the full relaxation towards this nearly singular state would require much finer velocity grids, which is beyond the scope of this work. The current simulations (see also Figure~S7 in the Supplementary Material) nevertheless suggest an algebraic decay of the residual with exponent close to $2$ on this time interval, a behavior that has yet to be established theoretically.

\begin{figure}[t]
\centering
\includegraphics[width=0.24\textwidth]{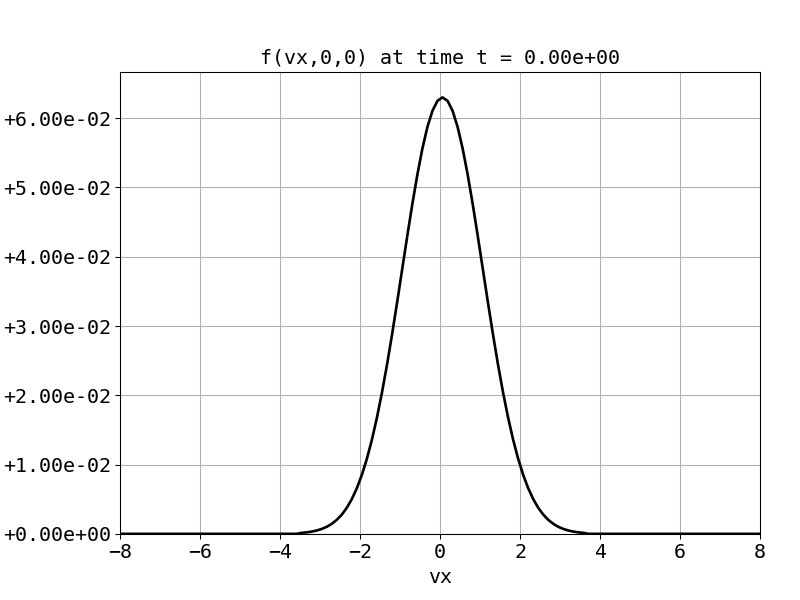}\hfill
\includegraphics[width=0.24\textwidth]{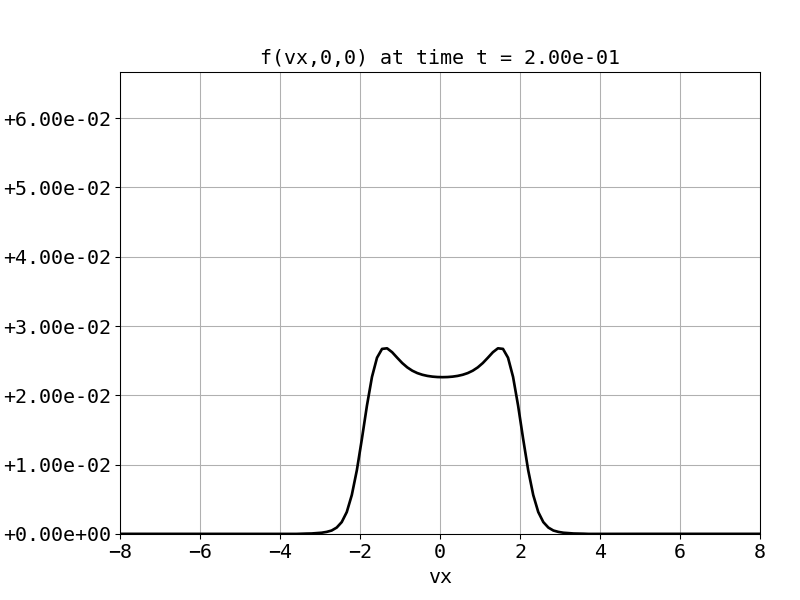}\hfill
\includegraphics[width=0.24\textwidth]{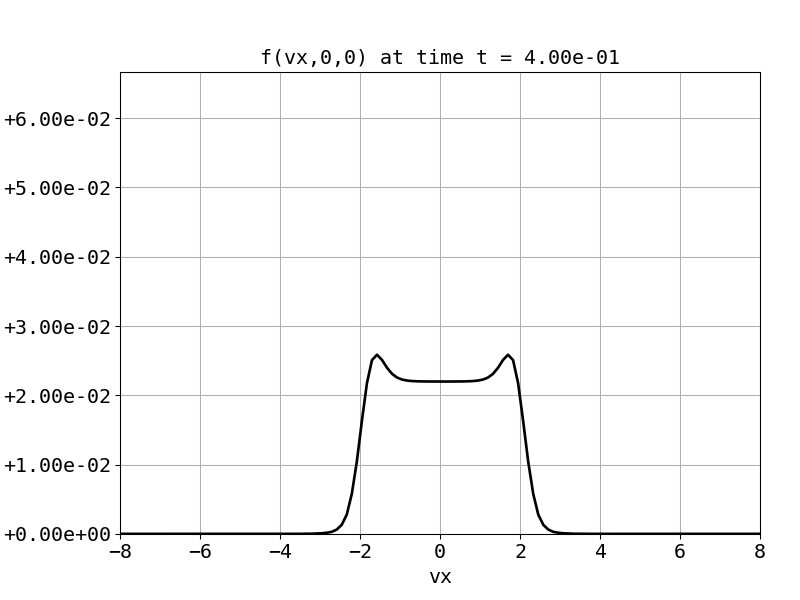}\hfill
\includegraphics[width=0.24\textwidth]{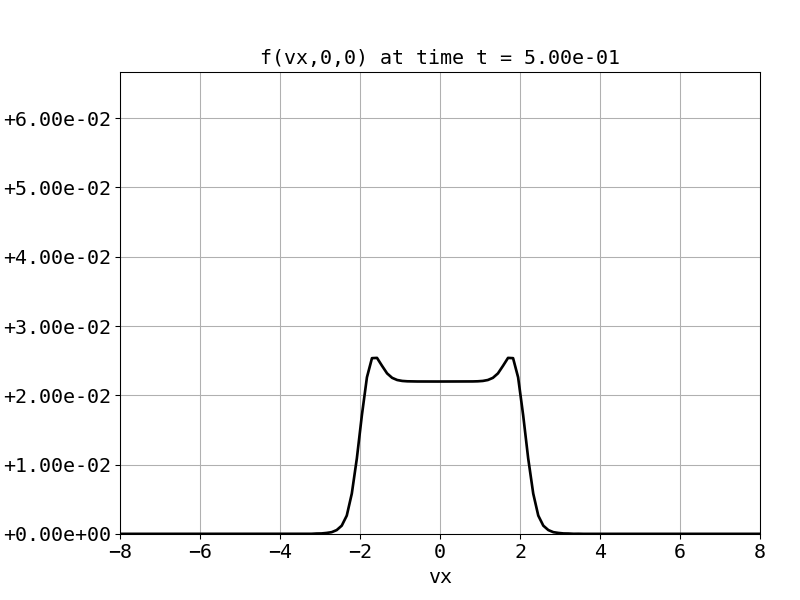}\\[1ex]
\includegraphics[width=0.475\textwidth]{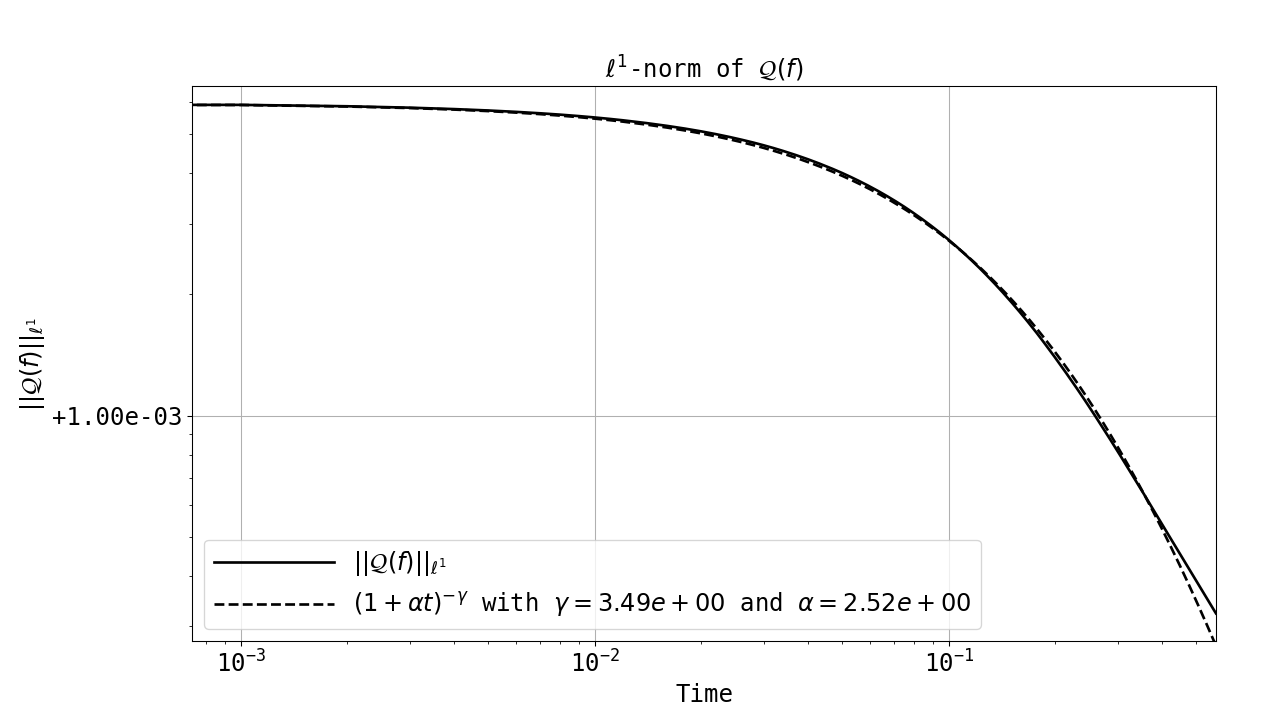}\hfill
\includegraphics[width=0.475\textwidth]{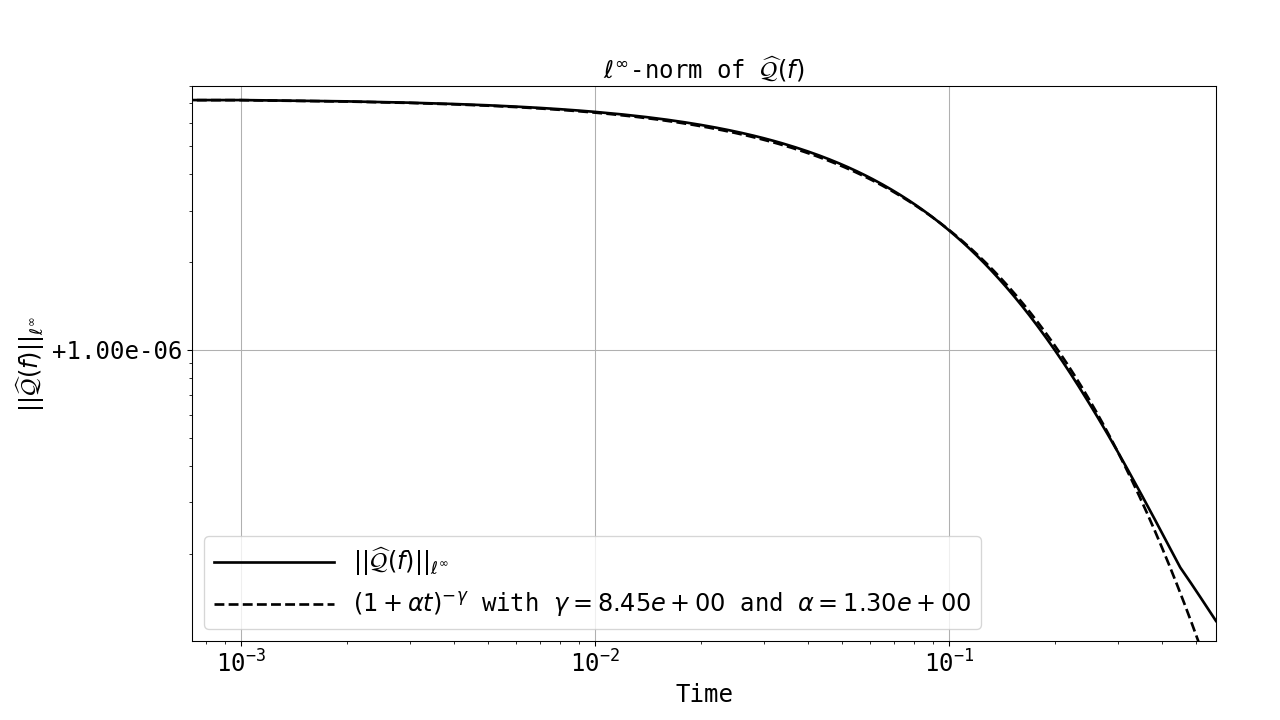}\\
\includegraphics[width=0.7\textwidth]{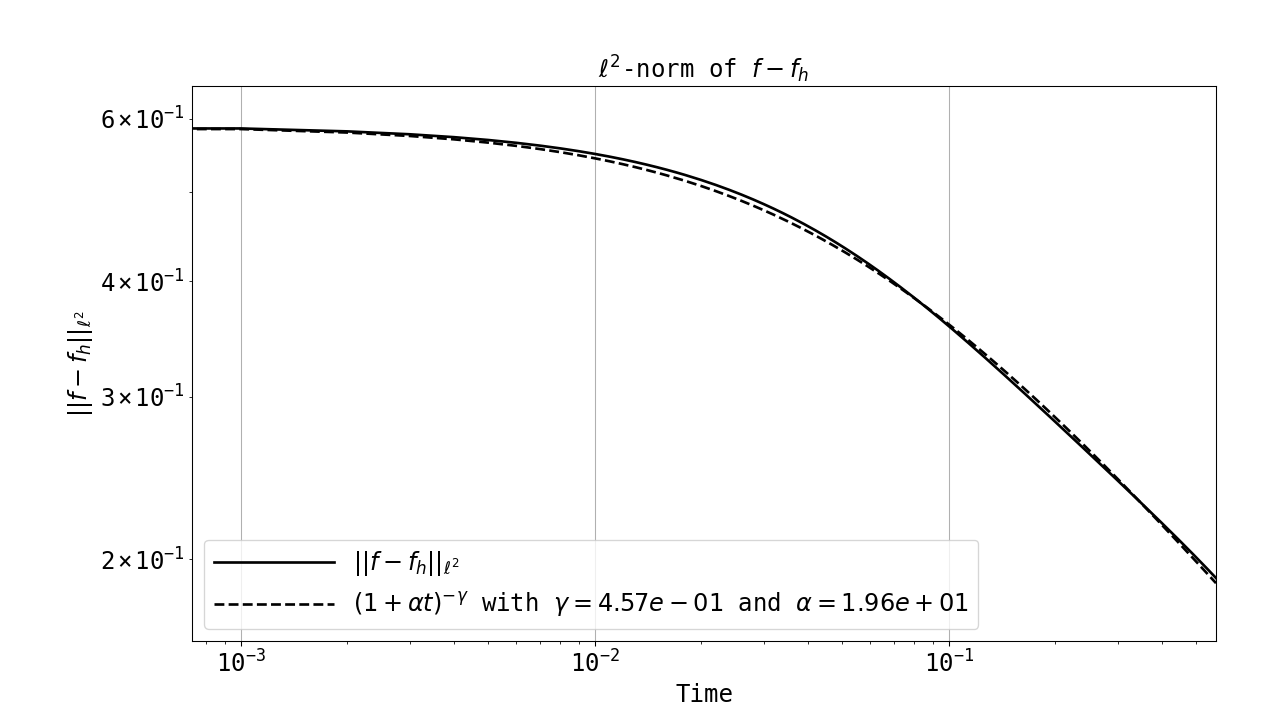}
\caption{\textbf{3D Fermi--Dirac case, $\hbar = 0.99\,\hbar^{*}$.} Top row: profiles $v_{x}\mapsto f_{h}(t,v_{x},0,0)$ at $t = 0$, $0.2$, $0.4$ and $0.5$. Middle row: residual norms $\|\mathcal{Q}_{\alpha}^{R}(f_{h})\|_{\ell^{1}}$ (left) and $\|\fourier{\mathcal{Q}_{\alpha}^{R}(f_{h})}\|_{\ell^{\infty}}$ (right). Bottom row: relaxation error $\|f_{h}-f_{h}^{\infty}\|_{\ell^{2}}$. Each of the last three panels shows a least-squares fit of $t\mapsto(1+\alpha t)^{-\gamma}$ on $[0,0.57]$ (fitting parameters, as in Figure~\ref{fig:bosons_3d_relaxation}).}\label{fig:fermions_3d_relaxation}
\end{figure}

\begin{figure}[t]
\centering
\includegraphics[height=3.6cm]{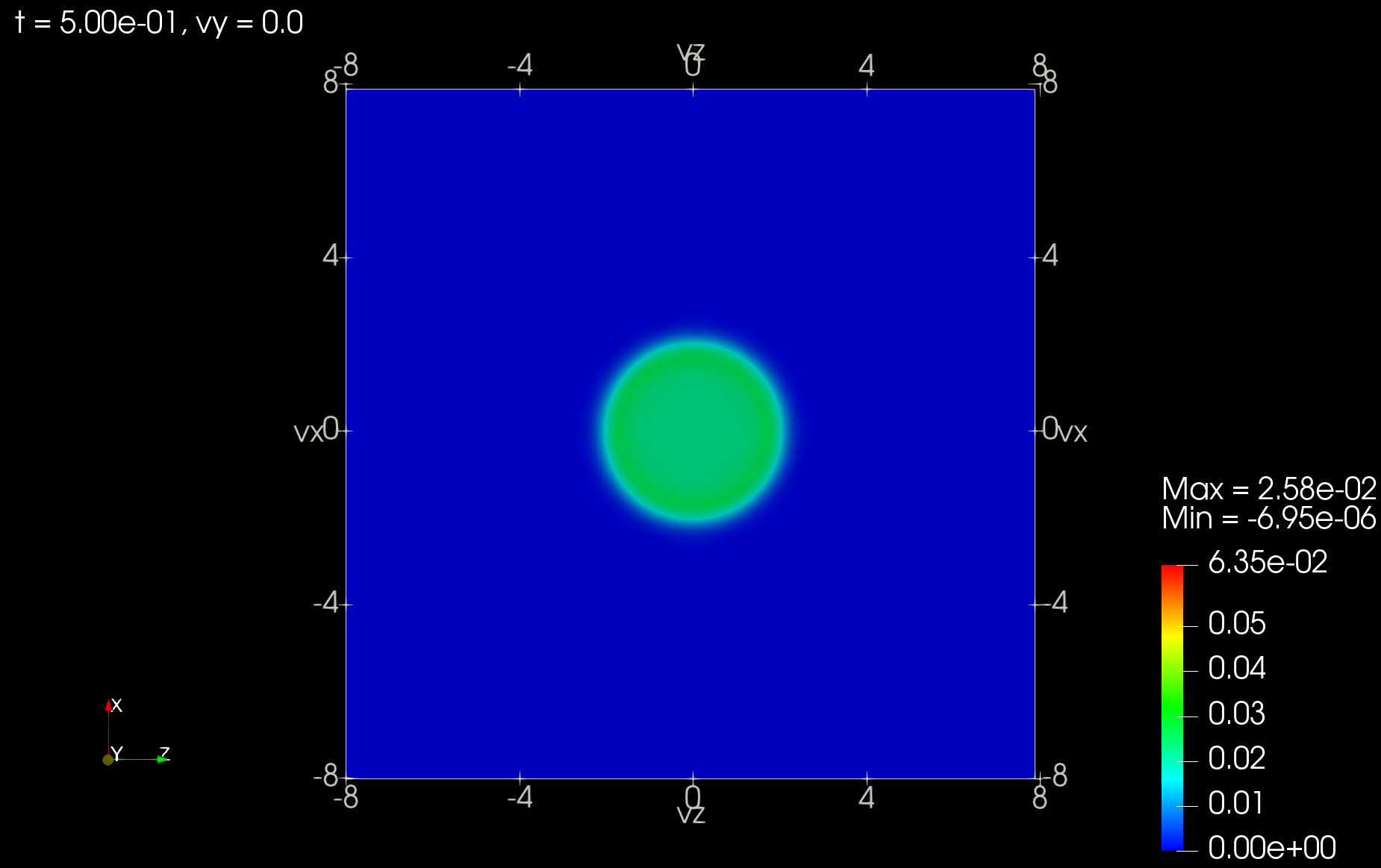}\hfill
\includegraphics[height=3.6cm]{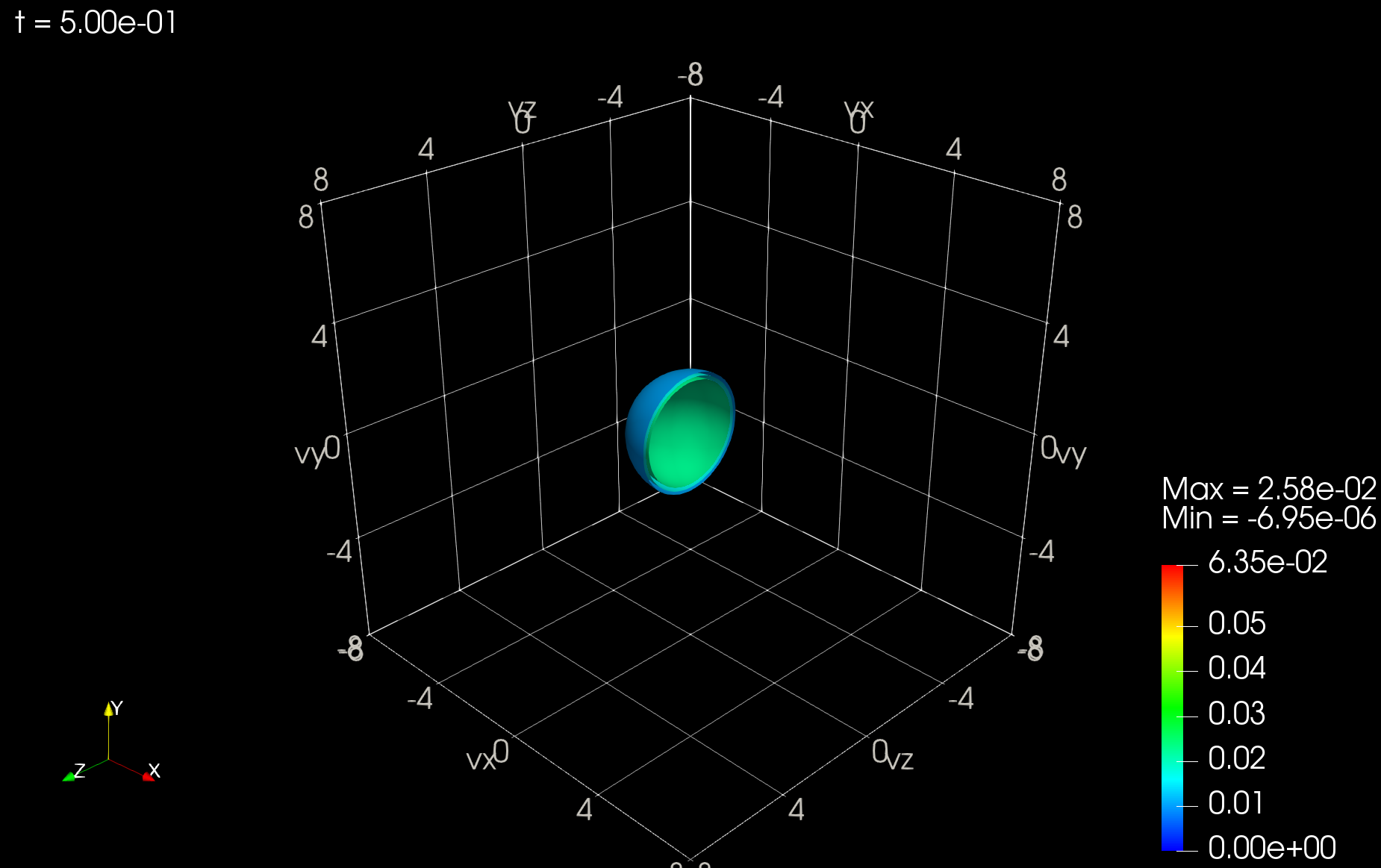}\hfill
\includegraphics[height=3.6cm]{./numerical_results/relaxation/fermions_3d/classical_maxwellian/hbarmax0.99_L8.0_norescale_residual_RK2_convol64-6-6_N128/diags_slice_vy0vz0_0500.png}
\caption{\textbf{3D Fermi--Dirac case, $\hbar = 0.99\,\hbar^{*}$, at $t = 0.5$.} Slice $(v_{x},v_{z})\mapsto f_{h}(t,v_{x},0,v_{z})$ (left), isosurfaces of $f_{h}(t,\cdot)$ (center), and profile $v_{x}\mapsto f_{h}(t,v_{x},0,0)$ (right).}\label{fig:fermions_3d_t05}
\end{figure}

\paragraph{Fermi--Dirac particles} The computation is performed on $[-8,8]^{3}$; see Figure~\ref{fig:fermions_3d_relaxation}. Here $\rho_{h}^{0} \approx 0.996$ and $e_{h}^{0} \approx 1.473$, so that the limit state is close to the saturated distribution $\chi$ of \cite{formerpaper}, namely the indicator function of the ball of radius $A^{\infty} \approx 2.216$ with height $\chi(\mathbf{0}) \approx 2.19\times10^{-2}$. The computed distribution indeed develops a flat plateau at this level by $t \approx 0.4$; Figure~\ref{fig:fermions_3d_t05} shows that at $t = 0.5$ the distribution is close to the indicator function of a ball in the whole velocity space, and not only along the $v_{x}$-axis. Since this limit state is nearly discontinuous, the Fourier--Galerkin discretization produces Gibbs oscillations at the edge of the plateau; they remain localized over the time interval shown. 

On $[0,0.57]$, the residual norms are well fitted by $t\mapsto(1+\alpha t)^{-\gamma}$, with $\gamma \approx 3.5$ for $\|\mathcal{Q}_{\alpha}^{R}(f_{h})\|_{\ell^{1}}$ and $\gamma \approx 8.5$ for $\|\fourier{\mathcal{Q}_{\alpha}^{R}(f_{h})}\|_{\ell^{\infty}}$. Because the limit state is bounded, we can also monitor the relaxation error $\|f_{h}-f_{h}^{\infty}\|_{\ell^{2}}$, which is fitted with $\gamma \approx 0.46$ on the same interval (by Parseval's identity, the same fit holds in Fourier variables). These exponents are empirical descriptors over a short time window, during which the monitored quantities decrease by less than one order of magnitude, and they should not be compared with the asymptotic rates of convergence established in \cite{LiuLu2023,BorsoniLods2024}; whether the algebraic behavior observed here persists for longer times remains to be investigated with finer grids.

%% file: numerical_results/spectral_accuracy/fermions_2d_forceconvol.tex
\begin{table}[H]
\begin{tabular}{|c|c|c|c|c|c|}
\hline
\multirow{2}{*}{$L$} & \multirow{2}{*}{Grid} & \multicolumn{2}{c|}{$\mathbf{u}^{0} = \mathbf{u}_{b}$} & \multicolumn{2}{c|}{$\mathbf{u}^{0} = \mathbf{0}$} \\
\cline{3-6}
& & with rescaling & without rescaling & with rescaling & without rescaling \\
\hline
\multirow{5}{*}{\begin{tabular}{c}$L = 2.0$ \\ $P_{1} = 16$ \\ $P_{2} = 8$ \\ $P_{3} = 8$ \end{tabular}} & $16^{2}$ & 3.75183e-03 & 8.99949e-04 & 3.75183e-03 & 2.25938e-02 \\
& $32^{2}$ & 5.33893e-04 & 1.42118e-06 & 5.33893e-04 & 7.74284e-04 \\
& $64^{2}$ & 1.79625e-05 & 4.31259e-08 & 1.79625e-05 & 2.78400e-06 \\
& $128^{2}$ & 8.98647e-08 & 3.21206e-08 & 8.98647e-08 & 2.16792e-10 \\
& $256^{2}$ & 3.65015e-13 & 3.70965e-08 & 3.65015e-13 & 1.08396e-13 \\
\hline
\multirow{5}{*}{\begin{tabular}{c}$L = 2.0$ \\ $P_{1} = 32$ \\ $P_{2} = 16$ \\ $P_{3} = 16$ \end{tabular}} & $16^{2}$ & 4.90091e-03 & 4.27881e-04 & 4.90091e-03 & 1.85193e-02 \\
& $32^{2}$ & 4.19799e-04 & 1.15970e-06 & 4.19799e-04 & 8.40938e-04 \\
& $64^{2}$ & 1.35382e-05 & 3.30237e-08 & 1.35382e-05 & 2.61879e-06 \\
& $128^{2}$ & 2.65998e-08 & 2.54519e-08 & 2.65998e-08 & 4.69622e-11 \\
& $256^{2}$ & 1.74675e-13 & 3.08266e-08 & 1.74678e-13 & 5.46681e-14 \\
\hline
\multirow{5}{*}{\begin{tabular}{c}$L = 2.0$ \\ $P_{1} = 64$ \\ $P_{2} = 32$ \\ $P_{3} = 32$ \end{tabular}} & $16^{2}$ & 3.22040e-03 & 3.05050e-04 & 3.22040e-03 & 1.37814e-02 \\
& $32^{2}$ & 3.58843e-04 & 5.02056e-07 & 3.58843e-04 & 4.31249e-04 \\
& $64^{2}$ & 8.32165e-06 & 3.23113e-08 & 8.32165e-06 & 1.50169e-06 \\
& $128^{2}$ & 1.02789e-08 & 2.57757e-08 & 1.02789e-08 & 3.19022e-11 \\
& $256^{2}$ & 3.63337e-14 & 3.03169e-08 & 3.63333e-14 & 5.04993e-14 \\
\hline
\end{tabular}
\caption{\textbf{Spectral accuracy.} Values of the numerical residual $\|\mathcal{Q}_{\alpha}^{R}(f_{h}^{\infty})\|_{\ell^{\infty}}$ for the 2D Fermi-Dirac non-degenerative case with $\hbar = 3.0$, $\rho^{0} = 1.0$ and $\sigma = 0.5$ ($z = 1.65454e+01$), on velocity domain $[-2.0,2.0]^{2}$.} \label{force_spectral_accuracy_fermions_2d_sigma05_hbar3_L2}
\end{table}

\begin{table}[H]
\begin{tabular}{|c|c|c|c|c|c|}
\hline
\multirow{2}{*}{$L$} & \multirow{2}{*}{Grid} & \multicolumn{2}{c|}{$\mathbf{u}^{0} = \mathbf{u}_{b}$} & \multicolumn{2}{c|}{$\mathbf{u}^{0} = \mathbf{0}$} \\
\cline{3-6}
& & with rescaling & without rescaling & with rescaling & without rescaling \\
\hline
\multirow{5}{*}{\begin{tabular}{c}$L = 4.0$ \\ $P_{1} = 16$ \\ $P_{2} = 8$ \\ $P_{3} = 8$ \end{tabular}} & $16^{2}$ & 7.63024e-04 & 3.74845e-02 & 7.63024e-04 & 4.39804e-02 \\
& $32^{2}$ & 1.29175e-05 & 3.50419e-04 & 1.29175e-05 & 4.11298e-04 \\
& $64^{2}$ & 1.05844e-08 & 5.93120e-08 & 1.05776e-08 & 3.51592e-07 \\
& $128^{2}$ & 1.97979e-14 & 2.39641e-11 & 1.97995e-14 & 1.90269e-11 \\
& $256^{2}$ & 8.60482e-17 & 2.94413e-11 & 8.49233e-17 & 2.39116e-11 \\
\hline
\multirow{5}{*}{\begin{tabular}{c}$L = 4.0$ \\ $P_{1} = 32$ \\ $P_{2} = 16$ \\ $P_{3} = 16$ \end{tabular}} & $16^{2}$ & 6.45635e-04 & 2.95319e-02 & 6.45635e-04 & 1.95686e-02 \\
& $32^{2}$ & 1.45131e-05 & 2.91277e-04 & 1.45131e-05 & 3.67541e-04 \\
& $64^{2}$ & 6.45930e-09 & 4.34107e-08 & 6.45478e-09 & 2.25098e-07 \\
& $128^{2}$ & 2.22740e-15 & 1.58577e-11 & 2.22513e-15 & 1.00524e-11 \\
& $256^{2}$ & 9.08099e-17 & 2.03062e-11 & 8.53753e-17 & 1.26903e-11 \\
\hline
\multirow{5}{*}{\begin{tabular}{c}$L = 4.0$ \\ $P_{1} = 64$ \\ $P_{2} = 32$ \\ $P_{3} = 32$ \end{tabular}} & $16^{2}$ & 5.93612e-04 & 1.81844e-02 & 5.93612e-04 & 1.61275e-02 \\
& $32^{2}$ & 8.09091e-06 & 1.16525e-04 & 8.09091e-06 & 2.59351e-04 \\
& $64^{2}$ & 2.80113e-09 & 1.83064e-08 & 2.79987e-09 & 1.33126e-07 \\
& $128^{2}$ & 1.50117e-15 & 1.56287e-11 & 1.52336e-15 & 9.55711e-12 \\
& $256^{2}$ & 8.62818e-17 & 1.97377e-11 & 8.40950e-17 & 1.19762e-11 \\
\hline
\end{tabular}
\caption{\textbf{Spectral accuracy.} Values of the numerical residual $\|\mathcal{Q}_{\alpha}^{R}(f_{h}^{\infty})\|_{\ell^{\infty}}$ for the 2D Fermi-Dirac non-degenerative case with $\hbar = 3.0$, $\rho^{0} = 1.0$ and $\sigma = 0.5$ ($z = 1.65454e+01$), on velocity domain $[-4.0,4.0]^{2}$.} \label{force_spectral_accuracy_fermions_2d_sigma05_hbar3_L4}
\end{table}

\begin{table}[H]
\begin{tabular}{|c|c|c|c|c|c|}
\hline
\multirow{2}{*}{$L$} & \multirow{2}{*}{Grid} & \multicolumn{2}{c|}{$\mathbf{u}^{0} = \mathbf{u}_{b}$} & \multicolumn{2}{c|}{$\mathbf{u}^{0} = \mathbf{0}$} \\
\cline{3-6}
& & with rescaling & without rescaling & with rescaling & without rescaling \\
\hline
\multirow{5}{*}{\begin{tabular}{c}$L = 6.0$ \\ $P_{1} = 16$ \\ $P_{2} = 8$ \\ $P_{3} = 8$ \end{tabular}} & $16^{2}$ & 7.59599e-03 & 2.07119e-01 & 7.59599e-03 & 1.09305e-01 \\
& $32^{2}$ & 2.85575e-04 & 8.59042e-03 & 2.85575e-04 & 1.64202e-03 \\
& $64^{2}$ & 1.18586e-06 & 1.38916e-05 & 1.18586e-06 & 1.06752e-06 \\
& $128^{2}$ & 8.75477e-11 & 1.56918e-10 & 8.75477e-11 & 2.10078e-12 \\
& $256^{2}$ & 9.97672e-17 & 7.73161e-15 & 9.87539e-17 & 1.03032e-14 \\
\hline
\multirow{5}{*}{\begin{tabular}{c}$L = 6.0$ \\ $P_{1} = 32$ \\ $P_{2} = 16$ \\ $P_{3} = 16$ \end{tabular}} & $16^{2}$ & 6.84004e-03 & 1.83040e-01 & 6.84004e-03 & 8.09669e-02 \\
& $32^{2}$ & 1.63464e-04 & 6.99939e-03 & 1.63464e-04 & 1.36735e-03 \\
& $64^{2}$ & 6.27452e-07 & 7.88708e-06 & 6.27452e-07 & 9.62403e-07 \\
& $128^{2}$ & 1.57307e-11 & 2.35605e-11 & 1.57307e-11 & 4.37037e-13 \\
& $256^{2}$ & 9.04271e-17 & 6.76169e-15 & 1.01263e-16 & 9.37488e-15 \\
\hline
\multirow{5}{*}{\begin{tabular}{c}$L = 6.0$ \\ $P_{1} = 64$ \\ $P_{2} = 32$ \\ $P_{3} = 32$ \end{tabular}} & $16^{2}$ & 6.48711e-03 & 1.35794e-01 & 6.48711e-03 & 6.17859e-02 \\
& $32^{2}$ & 1.40257e-04 & 2.99780e-03 & 1.40257e-04 & 9.86277e-04 \\
& $64^{2}$ & 2.88968e-07 & 4.50875e-06 & 2.88968e-07 & 4.19171e-07 \\
& $128^{2}$ & 8.60807e-12 & 2.00225e-11 & 8.60801e-12 & 2.76951e-13 \\
& $256^{2}$ & 9.00034e-17 & 7.34741e-15 & 9.51694e-17 & 8.07505e-15 \\
\hline
\end{tabular}
\caption{\textbf{Spectral accuracy.} Values of the numerical residual $\|\mathcal{Q}_{\alpha}^{R}(f_{h}^{\infty})\|_{\ell^{\infty}}$ for the 2D Fermi-Dirac non-degenerative case with $\hbar = 3.0$, $\rho^{0} = 1.0$ and $\sigma = 0.5$ ($z = 1.65454e+01$), on velocity domain $[-6.0,6.0]^{2}$.} \label{force_spectral_accuracy_fermions_2d_sigma05_hbar3_L6}
\end{table}

\begin{table}[H]
\begin{tabular}{|c|c|c|c|c|c|}
\hline
\multirow{2}{*}{$L$} & \multirow{2}{*}{Grid} & \multicolumn{2}{c|}{$\mathbf{u}^{0} = \mathbf{u}_{b}$} & \multicolumn{2}{c|}{$\mathbf{u}^{0} = \mathbf{0}$} \\
\cline{3-6}
& & with rescaling & without rescaling & with rescaling & without rescaling \\
\hline
\multirow{5}{*}{\begin{tabular}{c}$L = 4.0$ \\ $P_{1} = 16$ \\ $P_{2} = 8$ \\ $P_{3} = 8$ \end{tabular}} & $16^{2}$ & 1.08680e-03 & 2.94826e-03 & 1.08680e-03 & 6.69761e-03 \\
& $32^{2}$ & 1.48354e-05 & 6.11531e-06 & 1.48354e-05 & 1.67326e-05 \\
& $64^{2}$ & 6.50281e-09 & 4.05504e-08 & 6.50281e-09 & 1.90469e-08 \\
& $128^{2}$ & 1.25504e-14 & 3.04387e-08 & 1.25449e-14 & 1.38608e-08 \\
& $256^{2}$ & 7.28500e-17 & 3.50541e-08 & 6.93493e-17 & 1.61197e-08 \\
\hline
\multirow{5}{*}{\begin{tabular}{c}$L = 4.0$ \\ $P_{1} = 32$ \\ $P_{2} = 16$ \\ $P_{3} = 16$ \end{tabular}} & $16^{2}$ & 3.60346e-04 & 1.61961e-03 & 3.60346e-04 & 4.02288e-03 \\
& $32^{2}$ & 9.51280e-06 & 4.68719e-06 & 9.51280e-06 & 1.40504e-05 \\
& $64^{2}$ & 4.48096e-09 & 3.03159e-08 & 4.48096e-09 & 1.14532e-08 \\
& $128^{2}$ & 1.45702e-15 & 2.35260e-08 & 1.45260e-15 & 8.14439e-09 \\
& $256^{2}$ & 7.39453e-17 & 2.84342e-08 & 7.14257e-17 & 9.47822e-09 \\
\hline
\multirow{5}{*}{\begin{tabular}{c}$L = 4.0$ \\ $P_{1} = 64$ \\ $P_{2} = 32$ \\ $P_{3} = 32$ \end{tabular}} & $16^{2}$ & 3.15179e-04 & 1.39724e-03 & 3.15179e-04 & 2.39136e-03 \\
& $32^{2}$ & 5.07253e-06 & 2.33579e-06 & 5.07253e-06 & 5.13754e-06 \\
& $64^{2}$ & 2.04055e-09 & 2.96743e-08 & 2.04055e-09 & 1.10663e-08 \\
& $128^{2}$ & 1.03550e-15 & 2.37833e-08 & 1.02283e-15 & 7.94438e-09 \\
& $256^{2}$ & 7.25206e-17 & 2.79142e-08 & 7.03285e-17 & 9.24466e-09 \\
\hline
\end{tabular}
\caption{\textbf{Spectral accuracy.} Values of the numerical residual $\|\mathcal{Q}_{\alpha}^{R}(f_{h}^{\infty})\|_{\ell^{\infty}}$ for the 2D Fermi-Dirac non-degenerative case with $\hbar = 3.0$, $\rho^{0} = 1.0$ and $\sigma = 1.0$ ($z = 3.18872e+00$), on velocity domain $[-4.0,4.0]^{2}$.} \label{force_spectral_accuracy_fermions_2d_sigma1_hbar3_L4}
\end{table}

\begin{table}[H]
\begin{tabular}{|c|c|c|c|c|c|}
\hline
\multirow{2}{*}{$L$} & \multirow{2}{*}{Grid} & \multicolumn{2}{c|}{$\mathbf{u}^{0} = \mathbf{u}_{b}$} & \multicolumn{2}{c|}{$\mathbf{u}^{0} = \mathbf{0}$} \\
\cline{3-6}
& & with rescaling & without rescaling & with rescaling & without rescaling \\
\hline
\multirow{5}{*}{\begin{tabular}{c}$L = 6.0$ \\ $P_{1} = 16$ \\ $P_{2} = 8$ \\ $P_{3} = 8$ \end{tabular}} & $16^{2}$ & 2.28366e-04 & 4.70205e-02 & 2.28366e-04 & 9.66901e-03 \\
& $32^{2}$ & 8.98166e-07 & 2.53653e-04 & 8.98166e-07 & 4.35400e-05 \\
& $64^{2}$ & 1.85603e-11 & 4.89010e-09 & 1.85603e-11 & 2.33957e-10 \\
& $128^{2}$ & 6.30437e-15 & 1.32427e-10 & 6.30429e-15 & 1.45559e-10 \\
& $256^{2}$ & 7.97479e-15 & 1.55787e-10 & 7.97438e-15 & 1.60111e-10 \\
\hline
\multirow{5}{*}{\begin{tabular}{c}$L = 6.0$ \\ $P_{1} = 32$ \\ $P_{2} = 16$ \\ $P_{3} = 16$ \end{tabular}} & $16^{2}$ & 1.35495e-04 & 2.58222e-02 & 1.35495e-04 & 6.56827e-03 \\
& $32^{2}$ & 6.43663e-07 & 2.26624e-04 & 6.43663e-07 & 3.69199e-05 \\
& $64^{2}$ & 1.36814e-11 & 3.62662e-09 & 1.36814e-11 & 1.92968e-10 \\
& $128^{2}$ & 3.39711e-15 & 9.07484e-11 & 3.39712e-15 & 8.18501e-11 \\
& $256^{2}$ & 4.26436e-15 & 1.11517e-10 & 4.26448e-15 & 8.97143e-11 \\
\hline
\multirow{5}{*}{\begin{tabular}{c}$L = 6.0$ \\ $P_{1} = 64$ \\ $P_{2} = 32$ \\ $P_{3} = 32$ \end{tabular}} & $16^{2}$ & 1.06144e-04 & 1.75331e-02 & 1.06144e-04 & 4.73608e-03 \\
& $32^{2}$ & 3.98819e-07 & 4.64413e-05 & 3.98819e-07 & 1.15355e-05 \\
& $64^{2}$ & 7.42533e-12 & 2.70619e-09 & 7.42533e-12 & 9.84478e-11 \\
& $128^{2}$ & 3.20398e-15 & 9.01245e-11 & 3.20391e-15 & 7.86753e-11 \\
& $256^{2}$ & 4.02336e-15 & 1.08836e-10 & 4.02344e-15 & 8.62149e-11 \\
\hline
\end{tabular}
\caption{\textbf{Spectral accuracy.} Values of the numerical residual $\|\mathcal{Q}_{\alpha}^{R}(f_{h}^{\infty})\|_{\ell^{\infty}}$ for the 2D Fermi-Dirac non-degenerative case with $\hbar = 3.0$, $\rho^{0} = 1.0$ and $\sigma = 1.0$ ($z = 3.18872e+00$), on velocity domain $[-6.0,6.0]^{2}$.} \label{force_spectral_accuracy_fermions_2d_sigma1_hbar3_L6}
\end{table}

\begin{table}[H]
\begin{tabular}{|c|c|c|c|c|c|}
\hline
\multirow{2}{*}{$L$} & \multirow{2}{*}{Grid} & \multicolumn{2}{c|}{$\mathbf{u}^{0} = \mathbf{u}_{b}$} & \multicolumn{2}{c|}{$\mathbf{u}^{0} = \mathbf{0}$} \\
\cline{3-6}
& & with rescaling & without rescaling & with rescaling & without rescaling \\
\hline
\multirow{5}{*}{\begin{tabular}{c}$L = 8.0$ \\ $P_{1} = 16$ \\ $P_{2} = 8$ \\ $P_{3} = 8$ \end{tabular}} & $16^{2}$ & 6.95294e-04 & 8.66014e-02 & 6.95294e-04 & 6.83125e-02 \\
& $32^{2}$ & 2.96328e-06 & 8.25200e-04 & 2.96328e-06 & 3.02941e-04 \\
& $64^{2}$ & 3.03885e-10 & 2.12410e-07 & 3.03885e-10 & 2.41033e-08 \\
& $128^{2}$ & 9.71075e-17 & 5.67542e-14 & 1.58000e-16 & 8.19069e-15 \\
& $256^{2}$ & 1.11270e-16 & 3.07994e-14 & 1.33531e-16 & 1.10649e-14 \\
\hline
\multirow{5}{*}{\begin{tabular}{c}$L = 8.0$ \\ $P_{1} = 32$ \\ $P_{2} = 16$ \\ $P_{3} = 16$ \end{tabular}} & $16^{2}$ & 3.24649e-04 & 5.59371e-02 & 3.24649e-04 & 2.98173e-02 \\
& $32^{2}$ & 2.87559e-06 & 6.39212e-04 & 2.87559e-06 & 2.57068e-04 \\
& $64^{2}$ & 1.87825e-10 & 1.14253e-07 & 1.87825e-10 & 1.37689e-08 \\
& $128^{2}$ & 9.55412e-17 & 1.63900e-14 & 9.63675e-17 & 7.89546e-15 \\
& $256^{2}$ & 1.30884e-16 & 2.96623e-14 & 1.06638e-16 & 1.09645e-14 \\
\hline
\multirow{5}{*}{\begin{tabular}{c}$L = 8.0$ \\ $P_{1} = 64$ \\ $P_{2} = 32$ \\ $P_{3} = 32$ \end{tabular}} & $16^{2}$ & 3.29650e-04 & 4.29650e-02 & 3.29650e-04 & 3.16096e-02 \\
& $32^{2}$ & 1.06070e-06 & 3.16550e-04 & 1.06070e-06 & 1.04302e-04 \\
& $64^{2}$ & 7.95680e-11 & 4.54121e-08 & 7.95681e-11 & 6.00662e-09 \\
& $128^{2}$ & 9.71083e-17 & 1.58279e-14 & 9.77066e-17 & 1.36057e-14 \\
& $256^{2}$ & 1.28353e-16 & 1.91585e-14 & 1.31606e-16 & 1.08064e-14 \\
\hline
\end{tabular}
\caption{\textbf{Spectral accuracy.} Values of the numerical residual $\|\mathcal{Q}_{\alpha}^{R}(f_{h}^{\infty})\|_{\ell^{\infty}}$ for the 2D Fermi-Dirac non-degenerative case with $\hbar = 3.0$, $\rho^{0} = 1.0$ and $\sigma = 1.0$ ($z = 3.18872e+00$), on velocity domain $[-8.0,8.0]^{2}$.} \label{force_spectral_accuracy_fermions_2d_sigma1_hbar3_L8}
\end{table}

%% file: numerical_results/spectral_accuracy/bosons_2d_forceconvol.tex
\begin{table}[H]
\begin{tabular}{|c|c|c|c|c|c|}
\hline
\multirow{2}{*}{$L$} & \multirow{2}{*}{Grid} & \multicolumn{2}{c|}{$\mathbf{u}^{0} = \mathbf{u}_{b}$} & \multicolumn{2}{c|}{$\mathbf{u}^{0} = \mathbf{0}$} \\
\cline{3-6}
& & with rescaling & without rescaling & with rescaling & without rescaling \\
\hline
\multirow{5}{*}{\begin{tabular}{c}$L = 2.0$ \\ $P_{1} = 16$ \\ $P_{2} = 8$ \\ $P_{3} = 8$ \end{tabular}} & $16^{2}$ & 5.68797e+01 & 7.20378e-04 & 5.68801e+01 & 1.02547e+04 \\
& $32^{2}$ & 7.11075e+00 & 1.87673e-07 & 7.11075e+00 & 1.71092e+03 \\
& $64^{2}$ & 2.58852e-01 & 3.09768e-08 & 2.58852e-01 & 6.06558e+01 \\
& $128^{2}$ & 9.82344e-03 & 2.40184e-08 & 9.82344e-03 & 2.20625e+00 \\
& $256^{2}$ & 1.75355e-07 & 2.73857e-08 & 1.75355e-07 & 3.47459e-04 \\
\hline
\multirow{5}{*}{\begin{tabular}{c}$L = 2.0$ \\ $P_{1} = 32$ \\ $P_{2} = 16$ \\ $P_{3} = 16$ \end{tabular}} & $16^{2}$ & 7.11565e+01 & 4.43210e-04 & 7.11570e+01 & 1.28225e+04 \\
& $32^{2}$ & 8.61895e+00 & 1.90871e-07 & 8.61895e+00 & 2.08153e+03 \\
& $64^{2}$ & 2.95520e-01 & 2.50037e-08 & 2.95520e-01 & 6.96196e+01 \\
& $128^{2}$ & 6.93645e-04 & 1.99683e-08 & 6.93645e-04 & 1.53748e-01 \\
& $256^{2}$ & 1.12789e-07 & 2.39674e-08 & 1.12789e-07 & 2.51065e-04 \\
\hline
\multirow{5}{*}{\begin{tabular}{c}$L = 2.0$ \\ $P_{1} = 64$ \\ $P_{2} = 32$ \\ $P_{3} = 32$ \end{tabular}} & $16^{2}$ & 7.69805e+01 & 4.62284e-04 & 7.69810e+01 & 1.38954e+04 \\
& $32^{2}$ & 9.17926e+00 & 4.89007e-08 & 9.17926e+00 & 2.21599e+03 \\
& $64^{2}$ & 3.18195e-01 & 2.45783e-08 & 3.18195e-01 & 7.48641e+01 \\
& $128^{2}$ & 6.87706e-04 & 2.03524e-08 & 6.87706e-04 & 1.52677e-01 \\
& $256^{2}$ & 8.82109e-09 & 2.36160e-08 & 8.82114e-09 & 1.60177e-04 \\
\hline
\end{tabular}
\caption{\textbf{Spectral accuracy.} Values of the numerical residual $\|\mathcal{Q}_{\alpha}^{R}(f_{h}^{\infty})\|_{\ell^{\infty}}$ for the 2D Bose-Einstein non-degenerative case with $\hbar = 3.0$, $\rho^{0} = 1.0$ and $\sigma = 0.5$ ($z = 9.43005e-01$), on velocity domain $[-2.0,2.0]^{2}$.} \label{force_spectral_accuracy_bosons_2d_sigma05_hbar3_L2}
\end{table}

\begin{table}[H]
\begin{tabular}{|c|c|c|c|c|c|}
\hline
\multirow{2}{*}{$L$} & \multirow{2}{*}{Grid} & \multicolumn{2}{c|}{$\mathbf{u}^{0} = \mathbf{u}_{b}$} & \multicolumn{2}{c|}{$\mathbf{u}^{0} = \mathbf{0}$} \\
\cline{3-6}
& & with rescaling & without rescaling & with rescaling & without rescaling \\
\hline
\multirow{5}{*}{\begin{tabular}{c}$L = 4.0$ \\ $P_{1} = 16$ \\ $P_{2} = 8$ \\ $P_{3} = 8$ \end{tabular}} & $16^{2}$ & 2.96806e+03 & 4.13595e+02 & 2.96806e+03 & 7.79600e+03 \\
& $32^{2}$ & 6.99052e+00 & 9.44789e+01 & 6.99052e+00 & 2.79803e+02 \\
& $64^{2}$ & 2.80791e-01 & 1.30421e+00 & 2.80791e-01 & 6.70565e+00 \\
& $128^{2}$ & 1.56723e-02 & 1.49348e-02 & 1.56723e-02 & 1.61701e-01 \\
& $256^{2}$ & 1.22712e-06 & 1.27816e-07 & 1.22712e-06 & 1.09935e-06 \\
\hline
\multirow{5}{*}{\begin{tabular}{c}$L = 4.0$ \\ $P_{1} = 32$ \\ $P_{2} = 16$ \\ $P_{3} = 16$ \end{tabular}} & $16^{2}$ & 3.88393e+03 & 4.93942e+02 & 3.88393e+03 & 9.82152e+03 \\
& $32^{2}$ & 8.62558e+00 & 1.07580e+02 & 8.62558e+00 & 3.35399e+02 \\
& $64^{2}$ & 3.08360e-01 & 1.41262e+00 & 3.08360e-01 & 7.88369e+00 \\
& $128^{2}$ & 1.33223e-03 & 8.68863e-04 & 1.33223e-03 & 1.00295e-02 \\
& $256^{2}$ & 7.45946e-07 & 9.19568e-08 & 7.45946e-07 & 7.25981e-07 \\
\hline
\multirow{5}{*}{\begin{tabular}{c}$L = 4.0$ \\ $P_{1} = 64$ \\ $P_{2} = 32$ \\ $P_{3} = 32$ \end{tabular}} & $16^{2}$ & 4.09740e+03 & 5.41848e+02 & 4.09740e+03 & 1.05766e+04 \\
& $32^{2}$ & 9.17736e+00 & 1.15328e+02 & 9.17736e+00 & 3.56954e+02 \\
& $64^{2}$ & 3.36225e-01 & 1.51454e+00 & 3.36225e-01 & 8.42387e+00 \\
& $128^{2}$ & 1.32450e-03 & 8.55133e-04 & 1.32450e-03 & 9.92449e-03 \\
& $256^{2}$ & 6.92616e-08 & 7.04674e-09 & 6.92616e-08 & 5.02248e-08 \\
\hline
\end{tabular}
\caption{\textbf{Spectral accuracy.} Values of the numerical residual $\|\mathcal{Q}_{\alpha}^{R}(f_{h}^{\infty})\|_{\ell^{\infty}}$ for the 2D Bose-Einstein non-degenerative case with $\hbar = 3.0$, $\rho^{0} = 1.0$ and $\sigma = 0.5$ ($z = 9.43005e-01$), on velocity domain $[-4.0,4.0]^{2}$.} \label{force_spectral_accuracy_bosons_2d_sigma05_hbar3_L4}
\end{table}

\begin{table}[H]
\begin{tabular}{|c|c|c|c|c|c|}
\hline
\multirow{2}{*}{$L$} & \multirow{2}{*}{Grid} & \multicolumn{2}{c|}{$\mathbf{u}^{0} = \mathbf{u}_{b}$} & \multicolumn{2}{c|}{$\mathbf{u}^{0} = \mathbf{0}$} \\
\cline{3-6}
& & with rescaling & without rescaling & with rescaling & without rescaling \\
\hline
\multirow{5}{*}{\begin{tabular}{c}$L = 6.0$ \\ $P_{1} = 16$ \\ $P_{2} = 8$ \\ $P_{3} = 8$ \end{tabular}} & $16^{2}$ & 2.81425e+08 & 1.12455e+02 & 2.81425e+08 & 7.50832e+05 \\
& $32^{2}$ & 7.71858e+01 & 1.41680e+02 & 7.71858e+01 & 8.63826e+02 \\
& $64^{2}$ & 2.05542e+00 & 3.34081e+01 & 2.05542e+00 & 3.69595e+01 \\
& $128^{2}$ & 2.73946e-01 & 1.28902e+01 & 2.73946e-01 & 2.40672e+00 \\
& $256^{2}$ & 4.22268e-04 & 5.07929e-03 & 4.22268e-04 & 2.99599e-04 \\
\hline
\multirow{5}{*}{\begin{tabular}{c}$L = 6.0$ \\ $P_{1} = 32$ \\ $P_{2} = 16$ \\ $P_{3} = 16$ \end{tabular}} & $16^{2}$ & 3.74395e+08 & 1.39853e+02 & 3.74395e+08 & 9.86969e+05 \\
& $32^{2}$ & 1.07096e+02 & 1.45209e+02 & 1.07096e+02 & 1.07742e+03 \\
& $64^{2}$ & 2.22540e+00 & 3.30650e+01 & 2.22540e+00 & 4.02888e+01 \\
& $128^{2}$ & 4.36250e-02 & 1.44664e+00 & 4.36250e-02 & 2.20625e-01 \\
& $256^{2}$ & 2.24626e-04 & 2.07002e-03 & 2.24626e-04 & 1.80875e-04 \\
\hline
\multirow{5}{*}{\begin{tabular}{c}$L = 6.0$ \\ $P_{1} = 64$ \\ $P_{2} = 32$ \\ $P_{3} = 32$ \end{tabular}} & $16^{2}$ & 3.91910e+08 & 1.52767e+02 & 3.91910e+08 & 1.03897e+06 \\
& $32^{2}$ & 1.11564e+02 & 1.56667e+02 & 1.11564e+02 & 1.14467e+03 \\
& $64^{2}$ & 2.46186e+00 & 3.42080e+01 & 2.46186e+00 & 4.40797e+01 \\
& $128^{2}$ & 4.55789e-02 & 1.46566e+00 & 4.55789e-02 & 2.20263e-01 \\
& $256^{2}$ & 3.95861e-05 & 3.57183e-04 & 3.95861e-05 & 1.79089e-05 \\
\hline
\end{tabular}
\caption{\textbf{Spectral accuracy.} Values of the numerical residual $\|\mathcal{Q}_{\alpha}^{R}(f_{h}^{\infty})\|_{\ell^{\infty}}$ for the 2D Bose-Einstein non-degenerative case with $\hbar = 3.0$, $\rho^{0} = 1.0$ and $\sigma = 0.5$ ($z = 9.43005e-01$), on velocity domain $[-6.0,6.0]^{2}$.} \label{force_spectral_accuracy_bosons_2d_sigma05_hbar3_L6}
\end{table}

\begin{table}[H]
\begin{tabular}{|c|c|c|c|c|c|}
\hline
\multirow{2}{*}{$L$} & \multirow{2}{*}{Grid} & \multicolumn{2}{c|}{$\mathbf{u}^{0} = \mathbf{u}_{b}$} & \multicolumn{2}{c|}{$\mathbf{u}^{0} = \mathbf{0}$} \\
\cline{3-6}
& & with rescaling & without rescaling & with rescaling & without rescaling \\
\hline
\multirow{5}{*}{\begin{tabular}{c}$L = 4.0$ \\ $P_{1} = 16$ \\ $P_{2} = 8$ \\ $P_{3} = 8$ \end{tabular}} & $16^{2}$ & 2.52366e-01 & 1.54742e+00 & 2.52366e-01 & 1.34010e+01 \\
& $32^{2}$ & 5.19912e-03 & 2.57741e-02 & 5.19912e-03 & 1.62385e-01 \\
& $64^{2}$ & 1.23860e-05 & 2.57972e-05 & 1.23860e-05 & 1.46646e-04 \\
& $128^{2}$ & 1.38763e-09 & 1.43779e-06 & 1.38763e-09 & 1.55740e-06 \\
& $256^{2}$ & 7.56797e-11 & 1.41945e-06 & 7.56797e-11 & 1.63946e-06 \\
\hline
\multirow{5}{*}{\begin{tabular}{c}$L = 4.0$ \\ $P_{1} = 32$ \\ $P_{2} = 16$ \\ $P_{3} = 16$ \end{tabular}} & $16^{2}$ & 2.78478e-01 & 1.95055e+00 & 2.78478e-01 & 1.44872e+01 \\
& $32^{2}$ & 7.52121e-03 & 2.91528e-02 & 7.52121e-03 & 2.04524e-01 \\
& $64^{2}$ & 8.78666e-06 & 2.21546e-05 & 8.78666e-06 & 9.99991e-05 \\
& $128^{2}$ & 1.22780e-10 & 1.05767e-06 & 1.22780e-10 & 1.26250e-06 \\
& $256^{2}$ & 7.46891e-11 & 1.24757e-06 & 7.46887e-11 & 1.33792e-06 \\
\hline
\multirow{5}{*}{\begin{tabular}{c}$L = 4.0$ \\ $P_{1} = 64$ \\ $P_{2} = 32$ \\ $P_{3} = 32$ \end{tabular}} & $16^{2}$ & 3.13157e-01 & 1.99729e+00 & 3.13157e-01 & 1.62900e+01 \\
& $32^{2}$ & 7.44180e-03 & 2.52424e-02 & 7.44180e-03 & 1.96627e-01 \\
& $64^{2}$ & 9.03993e-06 & 6.47991e-06 & 9.03993e-06 & 8.60901e-05 \\
& $128^{2}$ & 4.48009e-11 & 1.07598e-06 & 4.48009e-11 & 1.26490e-06 \\
& $256^{2}$ & 5.14291e-11 & 1.22973e-06 & 5.14291e-11 & 1.33437e-06 \\
\hline
\end{tabular}
\caption{\textbf{Spectral accuracy.} Values of the numerical residual $\|\mathcal{Q}_{\alpha}^{R}(f_{h}^{\infty})\|_{\ell^{\infty}}$ for the 2D Bose-Einstein non-degenerative case with $\hbar = 3.0$, $\rho^{0} = 1.0$ and $\sigma = 1.0$ ($z = 7.61264e-01$), on velocity domain $[-4.0,4.0]^{2}$.} \label{force_spectral_accuracy_bosons_2d_sigma1_hbar3_L4}
\end{table}

\begin{table}[H]
\begin{tabular}{|c|c|c|c|c|c|}
\hline
\multirow{2}{*}{$L$} & \multirow{2}{*}{Grid} & \multicolumn{2}{c|}{$\mathbf{u}^{0} = \mathbf{u}_{b}$} & \multicolumn{2}{c|}{$\mathbf{u}^{0} = \mathbf{0}$} \\
\cline{3-6}
& & with rescaling & without rescaling & with rescaling & without rescaling \\
\hline
\multirow{5}{*}{\begin{tabular}{c}$L = 6.0$ \\ $P_{1} = 16$ \\ $P_{2} = 8$ \\ $P_{3} = 8$ \end{tabular}} & $16^{2}$ & 2.11341e-01 & 3.40294e+00 & 2.11341e-01 & 1.86993e+01 \\
& $32^{2}$ & 3.57340e-03 & 1.24176e+00 & 3.57340e-03 & 2.87404e-01 \\
& $64^{2}$ & 7.42068e-06 & 4.41743e-03 & 7.42068e-06 & 5.00470e-04 \\
& $128^{2}$ & 5.44971e-10 & 1.72079e-06 & 5.44972e-10 & 2.48019e-08 \\
& $256^{2}$ & 4.35762e-13 & 7.58477e-09 & 4.36061e-13 & 1.36828e-10 \\
\hline
\multirow{5}{*}{\begin{tabular}{c}$L = 6.0$ \\ $P_{1} = 32$ \\ $P_{2} = 16$ \\ $P_{3} = 16$ \end{tabular}} & $16^{2}$ & 2.30374e-01 & 2.71319e+00 & 2.30374e-01 & 2.03322e+01 \\
& $32^{2}$ & 5.03572e-03 & 1.57285e+00 & 5.03572e-03 & 3.94008e-01 \\
& $64^{2}$ & 5.25579e-06 & 3.51278e-03 & 5.25579e-06 & 3.52109e-04 \\
& $128^{2}$ & 5.01656e-11 & 1.92141e-07 & 5.01657e-11 & 2.36028e-09 \\
& $256^{2}$ & 6.71806e-13 & 1.70482e-08 & 6.71696e-13 & 2.08217e-10 \\
\hline
\multirow{5}{*}{\begin{tabular}{c}$L = 6.0$ \\ $P_{1} = 64$ \\ $P_{2} = 32$ \\ $P_{3} = 32$ \end{tabular}} & $16^{2}$ & 2.59989e-01 & 2.84973e+00 & 2.59989e-01 & 2.29452e+01 \\
& $32^{2}$ & 4.96777e-03 & 1.59820e+00 & 4.96777e-03 & 3.86549e-01 \\
& $64^{2}$ & 5.32719e-06 & 3.71954e-03 & 5.32719e-06 & 3.44104e-04 \\
& $128^{2}$ & 1.74587e-11 & 8.02241e-08 & 1.74572e-11 & 8.06976e-10 \\
& $256^{2}$ & 1.70938e-13 & 5.76764e-09 & 1.70938e-13 & 7.38965e-11 \\
\hline
\end{tabular}
\caption{\textbf{Spectral accuracy.} Values of the numerical residual $\|\mathcal{Q}_{\alpha}^{R}(f_{h}^{\infty})\|_{\ell^{\infty}}$ for the 2D Bose-Einstein non-degenerative case with $\hbar = 3.0$, $\rho^{0} = 1.0$ and $\sigma = 1.0$ ($z = 7.61264e-01$), on velocity domain $[-6.0,6.0]^{2}$.} \label{force_spectral_accuracy_bosons_2d_sigma1_hbar3_L6}
\end{table}

\begin{table}[H]
\begin{tabular}{|c|c|c|c|c|c|}
\hline
\multirow{2}{*}{$L$} & \multirow{2}{*}{Grid} & \multicolumn{2}{c|}{$\mathbf{u}^{0} = \mathbf{u}_{b}$} & \multicolumn{2}{c|}{$\mathbf{u}^{0} = \mathbf{0}$} \\
\cline{3-6}
& & with rescaling & without rescaling & with rescaling & without rescaling \\
\hline
\multirow{5}{*}{\begin{tabular}{c}$L = 8.0$ \\ $P_{1} = 16$ \\ $P_{2} = 8$ \\ $P_{3} = 8$ \end{tabular}} & $16^{2}$ & 5.75580e-01 & 1.78931e+01 & 5.75580e-01 & 5.37338e+01 \\
& $32^{2}$ & 1.44588e-02 & 9.98546e-01 & 1.44588e-02 & 1.38412e+00 \\
& $64^{2}$ & 5.45960e-05 & 1.51975e-02 & 5.45960e-05 & 5.16131e-03 \\
& $128^{2}$ & 3.12934e-08 & 1.78494e-05 & 3.12934e-08 & 2.87543e-06 \\
& $256^{2}$ & 3.10902e-15 & 1.29590e-12 & 2.26698e-15 & 2.72223e-13 \\
\hline
\multirow{5}{*}{\begin{tabular}{c}$L = 8.0$ \\ $P_{1} = 32$ \\ $P_{2} = 16$ \\ $P_{3} = 16$ \end{tabular}} & $16^{2}$ & 6.41515e-01 & 1.66044e+01 & 6.41515e-01 & 5.98418e+01 \\
& $32^{2}$ & 1.76201e-02 & 6.42590e-01 & 1.76201e-02 & 1.68884e+00 \\
& $64^{2}$ & 4.98866e-05 & 1.31503e-02 & 4.98866e-05 & 4.71318e-03 \\
& $128^{2}$ & 2.25489e-09 & 1.34604e-06 & 2.25489e-09 & 2.07943e-07 \\
& $256^{2}$ & 2.83314e-15 & 3.77914e-12 & 2.64235e-15 & 3.12167e-13 \\
\hline
\multirow{5}{*}{\begin{tabular}{c}$L = 8.0$ \\ $P_{1} = 64$ \\ $P_{2} = 32$ \\ $P_{3} = 32$ \end{tabular}} & $16^{2}$ & 7.22839e-01 & 1.96120e+01 & 7.22839e-01 & 6.74332e+01 \\
& $32^{2}$ & 1.79913e-02 & 6.23945e-01 & 1.79913e-02 & 1.72372e+00 \\
& $64^{2}$ & 5.26249e-05 & 1.37833e-02 & 5.26249e-05 & 4.97372e-03 \\
& $128^{2}$ & 1.05942e-09 & 6.14689e-07 & 1.05942e-09 & 9.72550e-08 \\
& $256^{2}$ & 2.88617e-15 & 6.03218e-13 & 2.79062e-15 & 3.45293e-13 \\
\hline
\end{tabular}
\caption{\textbf{Spectral accuracy.} Values of the numerical residual $\|\mathcal{Q}_{\alpha}^{R}(f_{h}^{\infty})\|_{\ell^{\infty}}$ for the 2D Bose-Einstein non-degenerative case with $\hbar = 3.0$, $\rho^{0} = 1.0$ and $\sigma = 1.0$ ($z = 7.61264e-01$), on velocity domain $[-8.0,8.0]^{2}$.} \label{force_spectral_accuracy_bosons_2d_sigma1_hbar3_L8}
\end{table}

%% file: numerical_results/spectral_accuracy/fermions_3d_forceconvol.tex
\begin{table}[H]
\begin{tabular}{|c|c|c|c|c|c|}
\hline
\multirow{2}{*}{$L$} & \multirow{2}{*}{Grid} & \multicolumn{2}{c|}{$\mathbf{u}^{0} = \mathbf{u}_{b}$} & \multicolumn{2}{c|}{$\mathbf{u}^{0} = \mathbf{0}$} \\
\cline{3-6}
& & with rescaling & without rescaling & with rescaling & without rescaling \\
\hline
\multirow{5}{*}{\begin{tabular}{c}$L = 2.0$ \\ $P_{1} = 16$ \\ $P_{2} = 1$ \\ $P_{3} = 1$ \end{tabular}} & $8^{3}$ & 8.17712e-01 & 3.94057e-01 & 8.17712e-01 & - \\
& $16^{3}$ & 5.65605e-02 & 5.68249e-03 & 5.65605e-02 & 1.29195e-01 \\
& $32^{3}$ & 9.59337e-03 & 2.79622e-05 & 9.59337e-03 & 7.98357e-03 \\
& $64^{3}$ & 6.20113e-04 & 1.63905e-08 & 6.20113e-04 & 1.21752e-04 \\
& $128^{3}$ & 1.36548e-04 & 1.32772e-08 & 1.36547e-04 & 4.32661e-07 \\
\hline
\multirow{5}{*}{\begin{tabular}{c}$L = 2.0$ \\ $P_{1} = 32$ \\ $P_{2} = 2$ \\ $P_{3} = 2$ \end{tabular}} & $8^{3}$ & 2.87701e-01 & 1.70708e-01 & 2.87701e-01 & - \\
& $16^{3}$ & 1.26012e-02 & 5.40716e-03 & 1.26012e-02 & 5.28998e-02 \\
& $32^{3}$ & 4.31051e-03 & 1.54451e-05 & 4.31051e-03 & 8.79820e-03 \\
& $64^{3}$ & 3.17849e-04 & 8.51217e-09 & 3.17849e-04 & 2.26135e-04 \\
& $128^{3}$ & 7.40034e-06 & 6.91382e-09 & 7.40029e-06 & 7.27513e-08 \\
\hline
\multirow{5}{*}{\begin{tabular}{c}$L = 2.0$ \\ $P_{1} = 64$ \\ $P_{2} = 4$ \\ $P_{3} = 4$ \end{tabular}} & $8^{3}$ & 2.17556e-01 & 2.07687e-01 & 2.17556e-01 & - \\
& $16^{3}$ & 2.59672e-02 & 1.21296e-03 & 2.59672e-02 & 3.24168e-02 \\
& $32^{3}$ & 1.90443e-03 & 7.87106e-06 & 1.90443e-03 & 6.39945e-03 \\
& $64^{3}$ & 2.37755e-04 & 3.46000e-09 & 2.37755e-04 & 7.54010e-05 \\
& $128^{3}$ & 3.06545e-06 & 2.84686e-09 & 3.06544e-06 & 5.08626e-08 \\
\hline
\end{tabular}
\caption{\textbf{Spectral accuracy.} Values of the numerical residual $\|\mathcal{Q}_{\alpha}^{R}(f_{h}^{\infty})\|_{\ell^{\infty}}$ for the 3D Fermi-Dirac non-degenerative case with $\hbar = 3.0$, $\rho^{0} = 1.0$ and $\sigma = 0.5$ ($z = 2.43228e+01$), on velocity domain $[-2.0,2.0]^{3}$.} \label{force_spectral_accuracy_fermions_3d_sigma05_hbar3_L2}
\end{table}

\begin{table}[H]
\begin{tabular}{|c|c|c|c|c|c|}
\hline
\multirow{2}{*}{$L$} & \multirow{2}{*}{Grid} & \multicolumn{2}{c|}{$\mathbf{u}^{0} = \mathbf{u}_{b}$} & \multicolumn{2}{c|}{$\mathbf{u}^{0} = \mathbf{0}$} \\
\cline{3-6}
& & with rescaling & without rescaling & with rescaling & without rescaling \\
\hline
\multirow{5}{*}{\begin{tabular}{c}$L = 4.0$ \\ $P_{1} = 16$ \\ $P_{2} = 1$ \\ $P_{3} = 1$ \end{tabular}} & $8^{3}$ & 3.40589e-02 & 1.58781e+01 & 3.40589e-02 & 7.80741e+00 \\
& $16^{3}$ & 2.66230e-03 & 3.73020e-01 & 2.66230e-03 & 5.37424e-01 \\
& $32^{3}$ & 5.55382e-05 & 3.13160e-03 & 5.55382e-05 & 2.17062e-02 \\
& $64^{3}$ & 3.06929e-08 & 8.07904e-07 & 3.06929e-08 & 1.85429e-05 \\
& $128^{3}$ & 3.47979e-13 & 5.24435e-10 & 3.47976e-13 & 9.83015e-10 \\
\hline
\multirow{5}{*}{\begin{tabular}{c}$L = 4.0$ \\ $P_{1} = 32$ \\ $P_{2} = 2$ \\ $P_{3} = 2$ \end{tabular}} & $8^{3}$ & 1.08873e-02 & 6.22611e+00 & 1.08873e-02 & 4.02635e+00 \\
& $16^{3}$ & 2.23367e-03 & 3.27780e-01 & 2.23367e-03 & 6.41624e-01 \\
& $32^{3}$ & 6.69381e-05 & 4.02585e-03 & 6.69381e-05 & 2.03307e-02 \\
& $64^{3}$ & 2.12902e-08 & 5.37043e-07 & 2.12902e-08 & 3.36452e-05 \\
& $128^{3}$ & 6.09715e-14 & 2.72625e-10 & 6.09655e-14 & 1.52826e-10 \\
\hline
\multirow{5}{*}{\begin{tabular}{c}$L = 4.0$ \\ $P_{1} = 64$ \\ $P_{2} = 4$ \\ $P_{3} = 4$ \end{tabular}} & $8^{3}$ & 1.34242e-02 & 8.78662e+00 & 1.34242e-02 & 4.61601e+00 \\
& $16^{3}$ & 1.45512e-03 & 1.52986e-01 & 1.45512e-03 & 2.74712e-01 \\
& $32^{3}$ & 2.52006e-05 & 2.25489e-03 & 2.52006e-05 & 1.17483e-02 \\
& $64^{3}$ & 2.79825e-08 & 5.35990e-07 & 2.79825e-08 & 1.59517e-05 \\
& $128^{3}$ & 2.60905e-14 & 7.44666e-11 & 2.60946e-14 & 1.20529e-10 \\
\hline
\end{tabular}
\caption{\textbf{Spectral accuracy.} Values of the numerical residual $\|\mathcal{Q}_{\alpha}^{R}(f_{h}^{\infty})\|_{\ell^{\infty}}$ for the 3D Fermi-Dirac non-degenerative case with $\hbar = 3.0$, $\rho^{0} = 1.0$ and $\sigma = 0.5$ ($z = 2.43228e+01$), on velocity domain $[-4.0,4.0]^{3}$.} \label{force_spectral_accuracy_fermions_3d_sigma05_hbar3_L4}
\end{table}

\begin{table}[H]
\begin{tabular}{|c|c|c|c|c|c|}
\hline
\multirow{2}{*}{$L$} & \multirow{2}{*}{Grid} & \multicolumn{2}{c|}{$\mathbf{u}^{0} = \mathbf{u}_{b}$} & \multicolumn{2}{c|}{$\mathbf{u}^{0} = \mathbf{0}$} \\
\cline{3-6}
& & with rescaling & without rescaling & with rescaling & without rescaling \\
\hline
\multirow{5}{*}{\begin{tabular}{c}$L = 6.0$ \\ $P_{1} = 16$ \\ $P_{2} = 1$ \\ $P_{3} = 1$ \end{tabular}} & $8^{3}$ & 3.34953e-02 & 1.62027e+02 & 3.34953e-02 & 7.67200e+01 \\
& $16^{3}$ & 6.78531e-02 & 6.71900e+00 & 6.78531e-02 & 2.85695e+00 \\
& $32^{3}$ & 3.10317e-03 & 1.28910e-01 & 3.10317e-03 & 4.76855e-02 \\
& $64^{3}$ & 5.28124e-06 & 1.42190e-04 & 5.28121e-06 & 2.56028e-05 \\
& $128^{3}$ & 4.17852e-09 & 1.39680e-08 & 4.17852e-09 & 2.71472e-10 \\
\hline
\multirow{5}{*}{\begin{tabular}{c}$L = 6.0$ \\ $P_{1} = 32$ \\ $P_{2} = 2$ \\ $P_{3} = 2$ \end{tabular}} & $8^{3}$ & 5.92146e-02 & 6.22873e+01 & 5.92146e-02 & 3.08535e+01 \\
& $16^{3}$ & 3.28761e-02 & 2.29093e+00 & 3.28761e-02 & 2.20453e+00 \\
& $32^{3}$ & 1.04515e-03 & 1.57682e-01 & 1.04515e-03 & 6.06696e-02 \\
& $64^{3}$ & 2.80421e-06 & 1.07974e-04 & 2.80418e-06 & 1.98699e-05 \\
& $128^{3}$ & 2.55345e-10 & 8.73379e-10 & 2.55345e-10 & 4.07157e-11 \\
\hline
\multirow{5}{*}{\begin{tabular}{c}$L = 6.0$ \\ $P_{1} = 64$ \\ $P_{2} = 4$ \\ $P_{3} = 4$ \end{tabular}} & $8^{3}$ & 1.42086e-02 & 8.71188e+01 & 1.42086e-02 & 2.75863e+01 \\
& $16^{3}$ & 3.78108e-02 & 1.47372e+00 & 3.78108e-02 & 1.31315e+00 \\
& $32^{3}$ & 4.76054e-04 & 5.37858e-02 & 4.76054e-04 & 2.44530e-02 \\
& $64^{3}$ & 2.21932e-06 & 1.28138e-04 & 2.21931e-06 & 2.23872e-05 \\
& $128^{3}$ & 6.05980e-11 & 4.84495e-10 & 6.05980e-11 & 1.85952e-11 \\
\hline
\end{tabular}
\caption{\textbf{Spectral accuracy.} Values of the numerical residual $\|\mathcal{Q}_{\alpha}^{R}(f_{h}^{\infty})\|_{\ell^{\infty}}$ for the 3D Fermi-Dirac non-degenerative case with $\hbar = 3.0$, $\rho^{0} = 1.0$ and $\sigma = 0.5$ ($z = 2.43228e+01$), on velocity domain $[-6.0,6.0]^{3}$.} \label{force_spectral_accuracy_fermions_3d_sigma05_hbar3_L6}
\end{table}

\begin{table}[H]
\begin{tabular}{|c|c|c|c|c|c|}
\hline
\multirow{2}{*}{$L$} & \multirow{2}{*}{Grid} & \multicolumn{2}{c|}{$\mathbf{u}^{0} = \mathbf{u}_{b}$} & \multicolumn{2}{c|}{$\mathbf{u}^{0} = \mathbf{0}$} \\
\cline{3-6}
& & with rescaling & without rescaling & with rescaling & without rescaling \\
\hline
\multirow{5}{*}{\begin{tabular}{c}$L = 4.0$ \\ $P_{1} = 16$ \\ $P_{2} = 1$ \\ $P_{3} = 1$ \end{tabular}} & $8^{3}$ & 4.29177e-02 & 3.68014e+00 & 4.29074e-02 & 2.11913e+00 \\
& $16^{3}$ & 9.37667e-03 & 5.01642e-02 & 9.37667e-03 & 1.81950e-01 \\
& $32^{3}$ & 2.87724e-04 & 9.03579e-05 & 2.87724e-04 & 7.05086e-04 \\
& $64^{3}$ & 2.40702e-07 & 1.49851e-07 & 2.40702e-07 & 1.75429e-08 \\
& $128^{3}$ & 4.39463e-11 & 1.25867e-07 & 4.39463e-11 & 1.39398e-08 \\
\hline
\multirow{5}{*}{\begin{tabular}{c}$L = 4.0$ \\ $P_{1} = 32$ \\ $P_{2} = 2$ \\ $P_{3} = 2$ \end{tabular}} & $8^{3}$ & 4.33596e-02 & 1.48881e+00 & 4.33629e-02 & 1.16796e+00 \\
& $16^{3}$ & 5.38356e-03 & 4.92430e-02 & 5.38356e-03 & 9.62303e-02 \\
& $32^{3}$ & 1.70863e-04 & 1.35492e-04 & 1.70863e-04 & 1.05055e-03 \\
& $64^{3}$ & 1.14590e-07 & 7.78291e-08 & 1.14590e-07 & 1.54154e-08 \\
& $128^{3}$ & 2.15550e-12 & 6.55503e-08 & 2.15550e-12 & 6.35970e-09 \\
\hline
\multirow{5}{*}{\begin{tabular}{c}$L = 4.0$ \\ $P_{1} = 64$ \\ $P_{2} = 4$ \\ $P_{3} = 4$ \end{tabular}} & $8^{3}$ & 1.38949e-02 & 2.04697e+00 & 1.38928e-02 & 1.09698e+00 \\
& $16^{3}$ & 5.61599e-03 & 2.27457e-02 & 5.61599e-03 & 3.72075e-02 \\
& $32^{3}$ & 7.17712e-05 & 4.88893e-05 & 7.17712e-05 & 2.81071e-04 \\
& $64^{3}$ & 1.68422e-07 & 3.21349e-08 & 1.68422e-07 & 9.94848e-09 \\
& $128^{3}$ & 5.75841e-13 & 2.73136e-08 & 5.75845e-13 & 1.64113e-09 \\
\hline
\end{tabular}
\caption{\textbf{Spectral accuracy.} Values of the numerical residual $\|\mathcal{Q}_{\alpha}^{R}(f_{h}^{\infty})\|_{\ell^{\infty}}$ for the 3D Fermi-Dirac non-degenerative case with $\hbar = 3.0$, $\rho^{0} = 1.0$ and $\sigma = 1.0$ ($z = 3.09922e+00$), on velocity domain $[-4.0,4.0]^{3}$.} \label{force_spectral_accuracy_fermions_3d_sigma1_hbar3_L4}
\end{table}

\begin{table}[H]
\begin{tabular}{|c|c|c|c|c|c|}
\hline
\multirow{2}{*}{$L$} & \multirow{2}{*}{Grid} & \multicolumn{2}{c|}{$\mathbf{u}^{0} = \mathbf{u}_{b}$} & \multicolumn{2}{c|}{$\mathbf{u}^{0} = \mathbf{0}$} \\
\cline{3-6}
& & with rescaling & without rescaling & with rescaling & without rescaling \\
\hline
\multirow{5}{*}{\begin{tabular}{c}$L = 6.0$ \\ $P_{1} = 16$ \\ $P_{2} = 1$ \\ $P_{3} = 1$ \end{tabular}} & $8^{3}$ & 8.76410e-02 & 2.73644e+01 & 8.76410e-02 & 4.36838e+01 \\
& $16^{3}$ & 1.95344e-03 & 8.35049e-01 & 1.95344e-03 & 3.68599e-01 \\
& $32^{3}$ & 1.25288e-05 & 2.66933e-03 & 1.25288e-05 & 1.39710e-03 \\
& $64^{3}$ & 3.67667e-10 & 9.67146e-08 & 3.67667e-10 & 1.32395e-08 \\
& $128^{3}$ & 4.28343e-16 & 4.00389e-09 & 4.12142e-16 & 1.11029e-09 \\
\hline
\multirow{5}{*}{\begin{tabular}{c}$L = 6.0$ \\ $P_{1} = 32$ \\ $P_{2} = 2$ \\ $P_{3} = 2$ \end{tabular}} & $8^{3}$ & 4.23283e-02 & 1.10474e+01 & 4.23283e-02 & 1.88891e+01 \\
& $16^{3}$ & 1.27557e-03 & 4.19144e-01 & 1.27557e-03 & 5.88417e-01 \\
& $32^{3}$ & 1.15031e-05 & 2.57997e-03 & 1.15031e-05 & 2.10428e-03 \\
& $64^{3}$ & 1.85390e-10 & 4.72983e-08 & 1.85390e-10 & 6.71069e-09 \\
& $128^{3}$ & 1.82802e-16 & 2.08226e-09 & 1.82787e-16 & 5.16222e-10 \\
\hline
\multirow{5}{*}{\begin{tabular}{c}$L = 6.0$ \\ $P_{1} = 64$ \\ $P_{2} = 4$ \\ $P_{3} = 4$ \end{tabular}} & $8^{3}$ & 3.39527e-02 & 1.48328e+01 & 3.39527e-02 & 1.91354e+01 \\
& $16^{3}$ & 6.71127e-04 & 1.93731e-01 & 6.71127e-04 & 1.73666e-01 \\
& $32^{3}$ & 3.01439e-06 & 7.56832e-04 & 3.01439e-06 & 4.80368e-04 \\
& $64^{3}$ & 2.72384e-10 & 6.52720e-08 & 2.72384e-10 & 1.01265e-08 \\
& $128^{3}$ & 1.64742e-16 & 6.37271e-10 & 1.50179e-16 & 1.21923e-10 \\
\hline
\end{tabular}
\caption{\textbf{Spectral accuracy.} Values of the numerical residual $\|\mathcal{Q}_{\alpha}^{R}(f_{h}^{\infty})\|_{\ell^{\infty}}$ for the 3D Fermi-Dirac non-degenerative case with $\hbar = 3.0$, $\rho^{0} = 1.0$ and $\sigma = 1.0$ ($z = 3.09922e+00$), on velocity domain $[-6.0,6.0]^{3}$.} \label{force_spectral_accuracy_fermions_3d_sigma1_hbar3_L6}
\end{table}

\begin{table}[H]
\begin{tabular}{|c|c|c|c|c|c|}
\hline
\multirow{2}{*}{$L$} & \multirow{2}{*}{Grid} & \multicolumn{2}{c|}{$\mathbf{u}^{0} = \mathbf{u}_{b}$} & \multicolumn{2}{c|}{$\mathbf{u}^{0} = \mathbf{0}$} \\
\cline{3-6}
& & with rescaling & without rescaling & with rescaling & without rescaling \\
\hline
\multirow{5}{*}{\begin{tabular}{c}$L = 8.0$ \\ $P_{1} = 16$ \\ $P_{2} = 1$ \\ $P_{3} = 1$ \end{tabular}} & $8^{3}$ & 8.42794e-02 & 5.33162e+01 & 8.42794e-02 & 7.59403e+01 \\
& $16^{3}$ & 4.02871e-03 & 6.23989e+00 & 4.02871e-03 & 3.34048e+00 \\
& $32^{3}$ & 2.91948e-05 & 2.75895e-02 & 2.91956e-05 & 2.64460e-02 \\
& $64^{3}$ & 8.69406e-10 & 2.74575e-06 & 8.69406e-10 & 6.24777e-07 \\
& $128^{3}$ & 2.45260e-16 & 2.62774e-12 & 2.47795e-16 & 2.04023e-13 \\
\hline
\multirow{5}{*}{\begin{tabular}{c}$L = 8.0$ \\ $P_{1} = 32$ \\ $P_{2} = 2$ \\ $P_{3} = 2$ \end{tabular}} & $8^{3}$ & 5.09521e-02 & 2.07875e+01 & 5.09521e-02 & 5.10571e+01 \\
& $16^{3}$ & 1.55499e-03 & 2.47986e+00 & 1.55499e-03 & 1.11755e+00 \\
& $32^{3}$ & 1.02214e-05 & 1.84900e-02 & 1.02217e-05 & 1.05871e-02 \\
& $64^{3}$ & 2.94064e-10 & 1.33728e-06 & 2.94064e-10 & 2.53743e-07 \\
& $128^{3}$ & 1.82184e-16 & 1.06949e-12 & 1.41904e-16 & 1.61822e-13 \\
\hline
\multirow{5}{*}{\begin{tabular}{c}$L = 8.0$ \\ $P_{1} = 64$ \\ $P_{2} = 4$ \\ $P_{3} = 4$ \end{tabular}} & $8^{3}$ & 3.14929e-02 & 2.57588e+01 & 3.14929e-02 & 2.79707e+01 \\
& $16^{3}$ & 1.00526e-03 & 1.80308e+00 & 1.00526e-03 & 5.40767e-01 \\
& $32^{3}$ & 4.93068e-06 & 6.82043e-03 & 4.93083e-06 & 3.76032e-03 \\
& $64^{3}$ & 4.08642e-10 & 1.03237e-06 & 4.08642e-10 & 3.72633e-07 \\
& $128^{3}$ & 2.05448e-16 & 2.41748e-13 & 1.45865e-16 & 1.45437e-13 \\
\hline
\end{tabular}
\caption{\textbf{Spectral accuracy.} Values of the numerical residual $\|\mathcal{Q}_{\alpha}^{R}(f_{h}^{\infty})\|_{\ell^{\infty}}$ for the 3D Fermi-Dirac non-degenerative case with $\hbar = 3.0$, $\rho^{0} = 1.0$ and $\sigma = 1.0$ ($z = 3.09922e+00$), on velocity domain $[-8.0,8.0]^{3}$.} \label{force_spectral_accuracy_fermions_3d_sigma1_hbar3_L8}
\end{table}

%% file: numerical_results/spectral_accuracy/bosons_3d_forceconvol.tex

\begin{table}[H]
\begin{tabular}{|c|c|c|c|c|c|}
\hline
\multirow{2}{*}{$L$} & \multirow{2}{*}{Grid} & \multicolumn{2}{c|}{$\mathbf{u}^{0} = \mathbf{u}_{b}$} & \multicolumn{2}{c|}{$\mathbf{u}^{0} = \mathbf{0}$} \\
\cline{3-6}
& & with rescaling & without rescaling & with rescaling & without rescaling \\
\hline
\multirow{5}{*}{\begin{tabular}{c}$L = 2.0$ \\ $P_{1} = 16$ \\ $P_{2} = 1$ \\ $P_{3} = 1$ \end{tabular}} & $8^{3}$ & 5.02032e+00 & 5.34150e-03 & 6.98495e-01 & 5.31656e+03 \\
& $16^{3}$ & 2.56191e-01 & 2.51087e-04 & 2.56191e-01 & 4.35762e+01 \\
& $32^{3}$ & 3.39980e-03 & 1.08583e-07 & 3.39978e-03 & 3.02192e+00 \\
& $64^{3}$ & 1.53846e-05 & 1.62040e-08 & 1.53846e-05 & 2.03272e-02 \\
& $128^{3}$ & 4.60753e-08 & 1.36722e-08 & 4.60753e-08 & 1.07915e-04 \\
\hline
\multirow{5}{*}{\begin{tabular}{c}$L = 2.0$ \\ $P_{1} = 32$ \\ $P_{2} = 2$ \\ $P_{3} = 2$ \end{tabular}} & $8^{3}$ & 2.33694e+00 & 5.70627e-03 & 2.33701e+00 & 2.54251e+03 \\
& $16^{3}$ & 2.92697e-02 & 2.49934e-04 & 2.92697e-02 & 3.14922e+01 \\
& $32^{3}$ & 2.33057e-03 & 7.37879e-08 & 2.69354e-03 & 2.83555e+00 \\
& $64^{3}$ & 5.88421e-06 & 8.46704e-09 & 5.88415e-06 & 9.14854e-03 \\
& $128^{3}$ & 3.32455e-09 & 7.17889e-09 & 3.32455e-09 & 7.35017e-06 \\
\hline
\multirow{5}{*}{\begin{tabular}{c}$L = 2.0$ \\ $P_{1} = 64$ \\ $P_{2} = 4$ \\ $P_{3} = 4$ \end{tabular}} & $8^{3}$ & 2.03113e+00 & 2.68049e-03 & 2.03392e+00 & 2.40904e+03 \\
& $16^{3}$ & 2.23935e-02 & 4.44361e-05 & 1.65939e-01 & 1.90971e+02 \\
& $32^{3}$ & 7.33572e-04 & 1.12710e-08 & 7.96284e-04 & 8.98101e-01 \\
& $64^{3}$ & 2.56283e-06 & 4.45498e-09 & 4.74863e-06 & 4.88584e-03 \\
& $128^{3}$ & 7.99782e-10 & 3.82052e-09 & 7.99782e-10 & 2.65310e-06 \\
\hline
\end{tabular}
\caption{\textbf{Spectral accuracy.} Values of the numerical residual $\|\mathcal{Q}_{\alpha}^{R}(f_{h}^{\infty})\|_{\ell^{\infty}}$ for the 3D Bose-Einstein non-degenerative case with $\hbar = 3.0$, $\rho^{0} = 0.2$ and $\sigma = 0.5$ ($z = 6.84986e-01$), on velocity domain $[-2.0,2.0]^{3}$.} \label{force_spectral_accuracy_bosons_3d_sigma05_hbar3_L2}
\end{table}

\begin{table}[H]
\begin{tabular}{|c|c|c|c|c|c|}
\hline
\multirow{2}{*}{$L$} & \multirow{2}{*}{Grid} & \multicolumn{2}{c|}{$\mathbf{u}^{0} = \mathbf{u}_{b}$} & \multicolumn{2}{c|}{$\mathbf{u}^{0} = \mathbf{0}$} \\
\cline{3-6}
& & with rescaling & without rescaling & with rescaling & without rescaling \\
\hline
\multirow{5}{*}{\begin{tabular}{c}$L = 4.0$ \\ $P_{1} = 16$ \\ $P_{2} = 1$ \\ $P_{3} = 1$ \end{tabular}} & $8^{3}$ & 2.65051e+05 & 4.74041e+02 & 4.31660e+04 & 3.77686e+03 \\
& $16^{3}$ & 1.27974e-01 & 3.51782e+00 & 2.53768e-02 & 3.80730e+01 \\
& $32^{3}$ & 1.99357e-03 & 4.03016e-02 & 6.13511e-04 & 5.46923e-01 \\
& $64^{3}$ & 2.06741e-06 & 8.42985e-05 & 2.06740e-06 & 2.00011e-04 \\
& $128^{3}$ & 6.92145e-10 & 5.10132e-09 & 6.92145e-10 & 1.73350e-08 \\
\hline
\multirow{5}{*}{\begin{tabular}{c}$L = 4.0$ \\ $P_{1} = 32$ \\ $P_{2} = 2$ \\ $P_{3} = 2$ \end{tabular}} & $8^{3}$ & 1.04440e+05 & 2.09172e+02 & 1.04440e+05 & 1.75178e+03 \\
& $16^{3}$ & 1.71700e-02 & 1.63133e+00 & 4.57935e-02 & 1.43295e+01 \\
& $32^{3}$ & 9.85189e-04 & 1.34870e-02 & 8.84531e-04 & 2.69138e-01 \\
& $64^{3}$ & 7.14326e-07 & 3.79797e-05 & 7.14325e-07 & 8.50220e-05 \\
& $128^{3}$ & 5.37782e-11 & 1.40791e-09 & 5.37782e-11 & 1.38716e-09 \\
\hline
\multirow{5}{*}{\begin{tabular}{c}$L = 4.0$ \\ $P_{1} = 64$ \\ $P_{2} = 4$ \\ $P_{3} = 4$ \end{tabular}} & $8^{3}$ & 9.03339e+04 & 1.83293e+02 & 1.10452e+04 & 1.52719e+03 \\
& $16^{3}$ & 7.55691e-02 & 1.68406e+00 & 7.55676e-02 & 2.32070e+01 \\
& $32^{3}$ & 1.74536e-04 & 8.46803e-03 & 1.74536e-04 & 5.31318e-02 \\
& $64^{3}$ & 2.84533e-07 & 1.14986e-05 & 3.82205e-07 & 6.39848e-05 \\
& $128^{3}$ & 1.12913e-11 & 4.61500e-10 & 1.12913e-11 & 2.65131e-10 \\
\hline
\end{tabular}
\caption{\textbf{Spectral accuracy.} Values of the numerical residual $\|\mathcal{Q}_{\alpha}^{R}(f_{h}^{\infty})\|_{\ell^{\infty}}$ for the 3D Bose-Einstein non-degenerative case with $\hbar = 3.0$, $\rho^{0} = 0.2$ and $\sigma = 0.5$ ($z = 6.84986e-01$), on velocity domain $[-4.0,4.0]^{3}$.} \label{force_spectral_accuracy_bosons_3d_sigma05_hbar3_L4}
\end{table}

\begin{table}[H]
\begin{tabular}{|c|c|c|c|c|c|}
\hline
\multirow{2}{*}{$L$} & \multirow{2}{*}{Grid} & \multicolumn{2}{c|}{$\mathbf{u}^{0} = \mathbf{u}_{b}$} & \multicolumn{2}{c|}{$\mathbf{u}^{0} = \mathbf{0}$} \\
\cline{3-6}
& & with rescaling & without rescaling & with rescaling & without rescaling \\
\hline
\multirow{5}{*}{\begin{tabular}{c}$L = 6.0$ \\ $P_{1} = 16$ \\ $P_{2} = 1$ \\ $P_{3} = 1$ \end{tabular}} & $8^{3}$ & - & 3.81437e+01 & - & - \\
& $16^{3}$ & 5.21566e+00 & 5.48522e+01 & 5.21566e+00 & 3.28192e+01 \\
& $32^{3}$ & 8.28610e-03 & 5.52790e+00 & 8.28610e-03 & 2.63491e+00 \\
& $64^{3}$ & 1.86051e-04 & 1.58502e-02 & 1.86051e-04 & 3.56916e-03 \\
& $128^{3}$ & 1.74185e-06 & 5.20206e-05 & 1.74185e-06 & 1.83437e-06 \\
\hline
\multirow{5}{*}{\begin{tabular}{c}$L = 6.0$ \\ $P_{1} = 32$ \\ $P_{2} = 2$ \\ $P_{3} = 2$ \end{tabular}} & $8^{3}$ & - & 1.55912e+01 & - & - \\
& $16^{3}$ & 1.12010e+00 & 1.95458e+01 & 2.24020e+00 & 5.83473e+01 \\
& $32^{3}$ & 1.55479e-02 & 2.57977e+00 & 1.55479e-02 & 1.18031e+00 \\
& $64^{3}$ & 4.16563e-05 & 8.49034e-03 & 4.16563e-05 & 1.17340e-03 \\
& $128^{3}$ & 1.29150e-07 & 4.03681e-06 & 1.29150e-07 & 1.43029e-07 \\
\hline
\multirow{5}{*}{\begin{tabular}{c}$L = 6.0$ \\ $P_{1} = 64$ \\ $P_{2} = 4$ \\ $P_{3} = 4$ \end{tabular}} & $8^{3}$ & - & 1.52300e+01 & - & - \\
& $16^{3}$ & 2.99435e+00 & 2.29894e+01 & 2.99431e+00 & 9.81728e+01 \\
& $32^{3}$ & 1.41060e-03 & 5.30238e-01 & 1.41060e-03 & 2.23448e-01 \\
& $64^{3}$ & 1.22214e-05 & 1.22596e-03 & 1.83979e-05 & 4.59699e-04 \\
& $128^{3}$ & 2.34762e-08 & 8.16151e-07 & 2.34762e-08 & 2.94735e-08 \\
\hline
\end{tabular}
\caption{\textbf{Spectral accuracy.} Values of the numerical residual $\|\mathcal{Q}_{\alpha}^{R}(f_{h}^{\infty})\|_{\ell^{\infty}}$ for the 3D Bose-Einstein non-degenerative case with $\hbar = 3.0$, $\rho^{0} = 0.2$ and $\sigma = 0.5$ ($z = 6.84986e-01$), on velocity domain $[-6.0,6.0]^{3}$.} \label{force_spectral_accuracy_bosons_3d_sigma05_hbar3_L6}
\end{table}

\begin{table}[H]
\begin{tabular}{|c|c|c|c|c|c|}
\hline
\multirow{2}{*}{$L$} & \multirow{2}{*}{Grid} & \multicolumn{2}{c|}{$\mathbf{u}^{0} = \mathbf{u}_{b}$} & \multicolumn{2}{c|}{$\mathbf{u}^{0} = \mathbf{0}$} \\
\cline{3-6}
& & with rescaling & without rescaling & with rescaling & without rescaling \\
\hline
\multirow{5}{*}{\begin{tabular}{c}$L = 4.0$ \\ $P_{1} = 16$ \\ $P_{2} = 1$ \\ $P_{3} = 1$ \end{tabular}} & $8^{3}$ & 1.10774e-01 & 2.19473e-01 & 8.23158e-03 & 2.34363e+01 \\
& $16^{3}$ & 2.02745e-03 & 2.68471e-02 & 2.02745e-03 & 1.06729e-01 \\
& $32^{3}$ & 1.57875e-05 & 2.41017e-05 & 1.57875e-05 & 3.26607e-04 \\
& $64^{3}$ & 2.89584e-10 & 1.61641e-07 & 2.89584e-10 & 1.67962e-07 \\
& $128^{3}$ & 2.56567e-15 & 1.40422e-07 & 2.57118e-15 & 1.50180e-07 \\
\hline
\multirow{5}{*}{\begin{tabular}{c}$L = 4.0$ \\ $P_{1} = 32$ \\ $P_{2} = 2$ \\ $P_{3} = 2$ \end{tabular}} & $8^{3}$ & 4.74185e-02 & 8.09952e-02 & 4.74185e-02 & 7.51631e-01 \\
& $16^{3}$ & 6.87093e-04 & 2.49187e-02 & 1.10125e-03 & 1.20523e-01 \\
& $32^{3}$ & 3.43283e-06 & 1.50492e-05 & 3.43603e-06 & 2.09691e-04 \\
& $64^{3}$ & 1.22977e-10 & 8.43275e-08 & 1.22977e-10 & 6.75029e-08 \\
& $128^{3}$ & 2.98729e-16 & 7.35685e-08 & 2.94360e-16 & 6.10254e-08 \\
\hline
\multirow{5}{*}{\begin{tabular}{c}$L = 4.0$ \\ $P_{1} = 64$ \\ $P_{2} = 4$ \\ $P_{3} = 4$ \end{tabular}} & $8^{3}$ & 4.30718e-02 & 1.12110e-01 & 3.25562e-03 & 1.38265e+00 \\
& $16^{3}$ & 4.62198e-04 & 6.81962e-03 & 8.61923e-04 & 5.35516e-02 \\
& $32^{3}$ & 1.16012e-06 & 3.44802e-06 & 1.16012e-06 & 2.71349e-05 \\
& $64^{3}$ & 4.70947e-11 & 4.18512e-08 & 4.70947e-11 & 2.89107e-08 \\
& $128^{3}$ & 8.85922e-17 & 3.68689e-08 & 8.07449e-17 & 2.57256e-08 \\
\hline
\end{tabular}
\caption{\textbf{Spectral accuracy.} Values of the numerical residual $\|\mathcal{Q}_{\alpha}^{R}(f_{h}^{\infty})\|_{\ell^{\infty}}$ for the 3D Bose-Einstein non-degenerative case with $\hbar = 3.0$, $\rho^{0} = 0.2$ and $\sigma = 1.0$ ($z = 3.03545e-01$), on velocity domain $[-4.0,4.0]^{3}$.} \label{force_spectral_accuracy_bosons_3d_sigma1_hbar3_L4}
\end{table}

\begin{table}[H]
\begin{tabular}{|c|c|c|c|c|c|}
\hline
\multirow{2}{*}{$L$} & \multirow{2}{*}{Grid} & \multicolumn{2}{c|}{$\mathbf{u}^{0} = \mathbf{u}_{b}$} & \multicolumn{2}{c|}{$\mathbf{u}^{0} = \mathbf{0}$} \\
\cline{3-6}
& & with rescaling & without rescaling & with rescaling & without rescaling \\
\hline
\multirow{5}{*}{\begin{tabular}{c}$L = 6.0$ \\ $P_{1} = 16$ \\ $P_{2} = 1$ \\ $P_{3} = 1$ \end{tabular}} & $8^{3}$ & 8.96435e-02 & 6.28741e-01 & 7.64020e-03 & 5.87099e+01 \\
& $16^{3}$ & 1.11341e-03 & 5.31983e-01 & 3.87396e-04 & 3.62255e-01 \\
& $32^{3}$ & 8.06780e-07 & 2.42691e-03 & 2.80763e-06 & 1.02792e-03 \\
& $64^{3}$ & 8.93172e-12 & 3.08558e-08 & 8.93546e-12 & 1.62504e-09 \\
& $128^{3}$ & 1.25982e-14 & 2.75546e-09 & 1.25831e-14 & 1.72139e-10 \\
\hline
\multirow{5}{*}{\begin{tabular}{c}$L = 6.0$ \\ $P_{1} = 32$ \\ $P_{2} = 2$ \\ $P_{3} = 2$ \end{tabular}} & $8^{3}$ & 3.03778e-03 & 2.87588e-01 & 3.75419e-02 & 1.98563e+00 \\
& $16^{3}$ & 3.35108e-04 & 3.74667e-01 & 5.22401e-04 & 2.95541e-01 \\
& $32^{3}$ & 1.33570e-06 & 1.10308e-03 & 1.33570e-06 & 5.24927e-04 \\
& $64^{3}$ & 4.00415e-12 & 1.60628e-08 & 4.00414e-12 & 7.42469e-10 \\
& $128^{3}$ & 2.40661e-15 & 1.43468e-09 & 2.40661e-15 & 7.10569e-11 \\
\hline
\multirow{5}{*}{\begin{tabular}{c}$L = 6.0$ \\ $P_{1} = 64$ \\ $P_{2} = 4$ \\ $P_{3} = 4$ \end{tabular}} & $8^{3}$ & 3.48618e-02 & 2.95606e-01 & 2.44670e-03 & 2.34450e+01 \\
& $16^{3}$ & 2.57575e-04 & 1.58155e-01 & 2.78446e-04 & 1.25415e-01 \\
& $32^{3}$ & 1.74156e-07 & 2.20744e-04 & 1.74156e-07 & 5.97787e-05 \\
& $64^{3}$ & 1.91948e-12 & 3.24893e-09 & 1.92025e-12 & 4.16573e-10 \\
& $128^{3}$ & 5.60239e-16 & 5.10544e-10 & 5.60238e-16 & 1.93280e-11 \\
\hline
\end{tabular}
\caption{\textbf{Spectral accuracy.} Values of the numerical residual $\|\mathcal{Q}_{\alpha}^{R}(f_{h}^{\infty})\|_{\ell^{\infty}}$ for the 3D Bose-Einstein non-degenerative case with $\hbar = 3.0$, $\rho^{0} = 0.2$ and $\sigma = 1.0$ ($z = 3.03545e-01$), on velocity domain $[-6.0,6.0]^{3}$.} \label{force_spectral_accuracy_bosons_3d_sigma1_hbar3_L6}
\end{table}

\begin{table}[H]
\begin{tabular}{|c|c|c|c|c|c|}
\hline
\multirow{2}{*}{$L$} & \multirow{2}{*}{Grid} & \multicolumn{2}{c|}{$\mathbf{u}^{0} = \mathbf{u}_{b}$} & \multicolumn{2}{c|}{$\mathbf{u}^{0} = \mathbf{0}$} \\
\cline{3-6}
& & with rescaling & without rescaling & with rescaling & without rescaling \\
\hline
\multirow{5}{*}{\begin{tabular}{c}$L = 8.0$ \\ $P_{1} = 16$ \\ $P_{2} = 1$ \\ $P_{3} = 1$ \end{tabular}} & $8^{3}$ & 1.41216e+00 & 1.32299e+00 & 1.18472e-01 & 7.41697e+02 \\
& $16^{3}$ & 3.69096e-03 & 3.03189e+00 & 3.77497e-03 & 2.58822e+00 \\
& $32^{3}$ & 1.47714e-05 & 1.18317e-02 & 1.47714e-05 & 1.27768e-02 \\
& $64^{3}$ & 1.75222e-10 & 7.22187e-07 & 1.75222e-10 & 1.41802e-07 \\
& $128^{3}$ & 5.29488e-17 & 1.56527e-12 & 3.89531e-17 & 3.63181e-14 \\
\hline
\multirow{5}{*}{\begin{tabular}{c}$L = 8.0$ \\ $P_{1} = 32$ \\ $P_{2} = 2$ \\ $P_{3} = 2$ \end{tabular}} & $8^{3}$ & 5.33517e-01 & 5.26806e-01 & 5.33517e-01 & 3.05308e+02 \\
& $16^{3}$ & 1.57292e-03 & 1.65169e+00 & 8.08868e-04 & 1.42195e+00 \\
& $32^{3}$ & 6.03770e-06 & 5.11821e-03 & 2.62556e-06 & 5.25028e-03 \\
& $64^{3}$ & 6.39541e-11 & 3.34466e-07 & 6.39620e-11 & 5.24192e-08 \\
& $128^{3}$ & 2.92467e-17 & 2.03293e-13 & 2.83337e-17 & 2.83139e-14 \\
\hline
\multirow{5}{*}{\begin{tabular}{c}$L = 8.0$ \\ $P_{1} = 64$ \\ $P_{2} = 4$ \\ $P_{3} = 4$ \end{tabular}} & $8^{3}$ & 4.47124e-01 & 5.86664e-01 & 4.47125e-01 & 1.94427e+01 \\
& $16^{3}$ & 9.34600e-04 & 9.21421e-01 & 9.34595e-04 & 2.67858e-01 \\
& $32^{3}$ & 8.55374e-07 & 1.35508e-03 & 8.88424e-07 & 7.44461e-04 \\
& $64^{3}$ & 2.52185e-11 & 6.24958e-08 & 3.66029e-11 & 2.07825e-08 \\
& $128^{3}$ & 2.70179e-17 & 4.63420e-14 & 2.62489e-17 & 2.13079e-14 \\
\hline
\end{tabular}
\caption{\textbf{Spectral accuracy.} Values of the numerical residual $\|\mathcal{Q}_{\alpha}^{R}(f_{h}^{\infty})\|_{\ell^{\infty}}$ for the 3D Bose-Einstein non-degenerative case with $\hbar = 3.0$, $\rho^{0} = 0.2$ and $\sigma = 1.0$ ($z = 3.03545e-01$), on velocity domain $[-8.0,8.0]^{3}$.} \label{force_spectral_accuracy_bosons_3d_sigma1_hbar3_L8}
\end{table}

%% file: numerical_results/relaxation/bosons_3d/classical_maxwellian/hbarmax0.99_L6.0_norescale_residual_RK2_convol64-6-6_N128/bosons_3d_forceconvol.tex
\begin{figure}[H]
    \begin{center}
    \begin{tabular}{cc}
        \begin{minipage}{0.48\textwidth}
            \includegraphics[width=\textwidth]{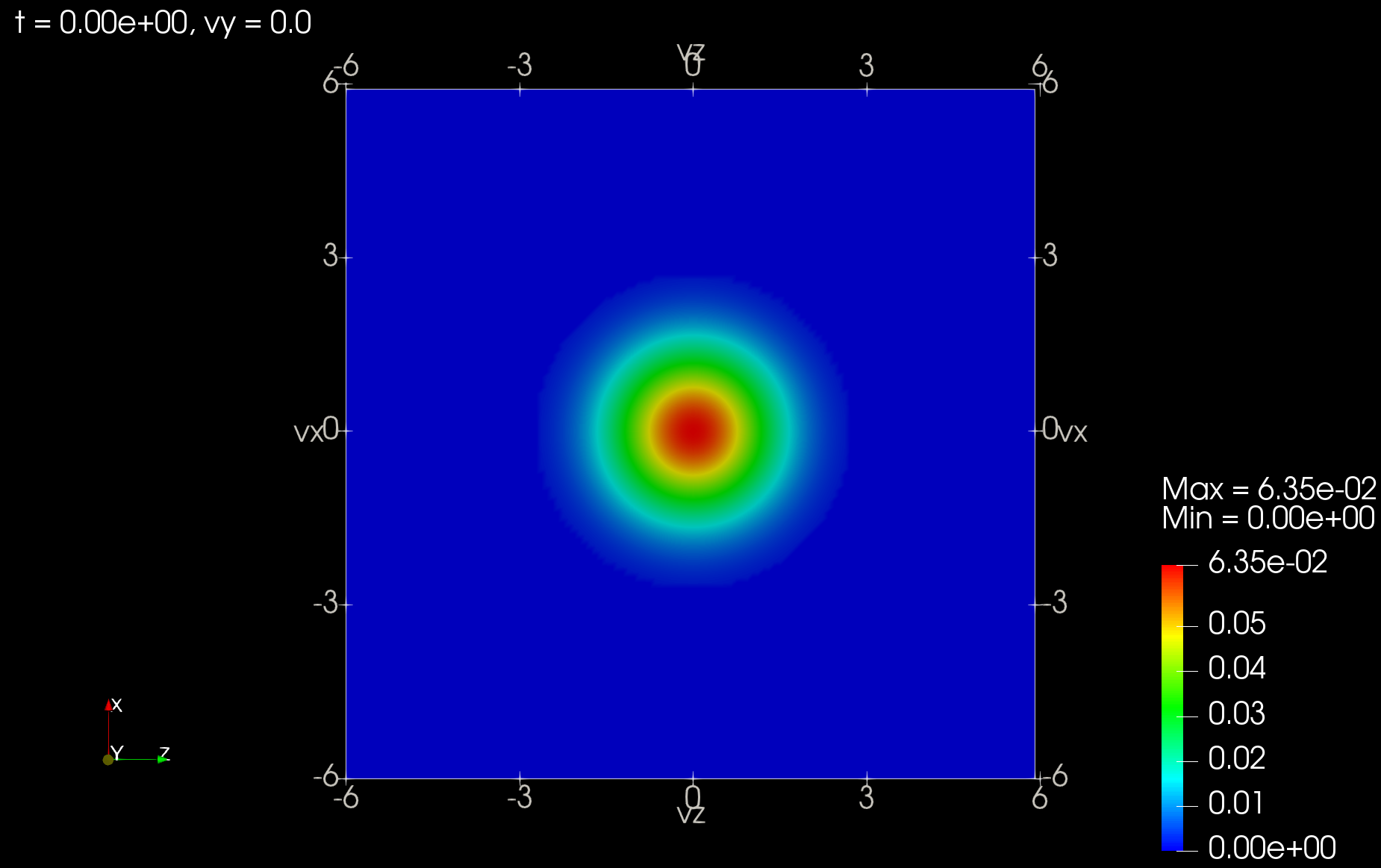}
        \end{minipage}
        &
        \begin{minipage}{0.48\textwidth}
            \includegraphics[width=\textwidth]{./numerical_results/relaxation/bosons_3d/classical_maxwellian/hbarmax0.99_L6.0_norescale_residual_RK2_convol64-6-6_N128/diags_slice_vy0vz0_0000.png}
        \end{minipage}
    \end{tabular}
\end{center}
    \caption{3D Bose-Einstein case with $\hbar=0.99\hbar^{*}$ at time $t = 0$ with the fast algorithm: Profile of the distribution $(v_{x},v_{z}) \mapsto f_{h}(t=0,v_{x},v_{y}=0,v_{z})$ (left) and $v_{x} \mapsto f_{h}(t=0,v_{x},v_{y}=0,v_{z}=0)$ (right).} \label{bosons_3d_forceconvol_t0}
\end{figure} 

\begin{figure}[H]
    \begin{center}
    \begin{tabular}{cc}
        \begin{minipage}{0.48\textwidth}
            \includegraphics[width=\textwidth]{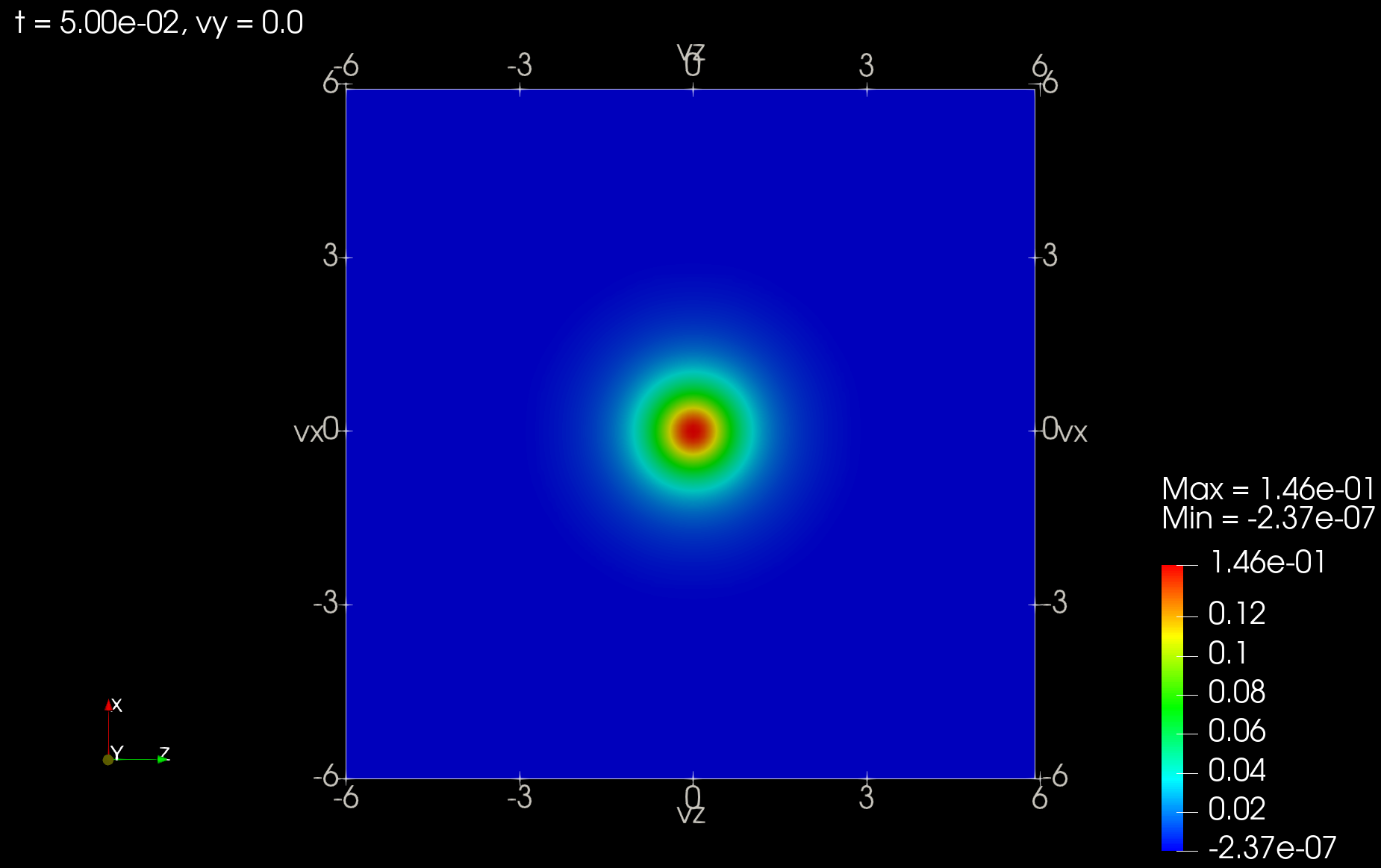}
        \end{minipage}
        &
        \begin{minipage}{0.48\textwidth}
            \includegraphics[width=\textwidth]{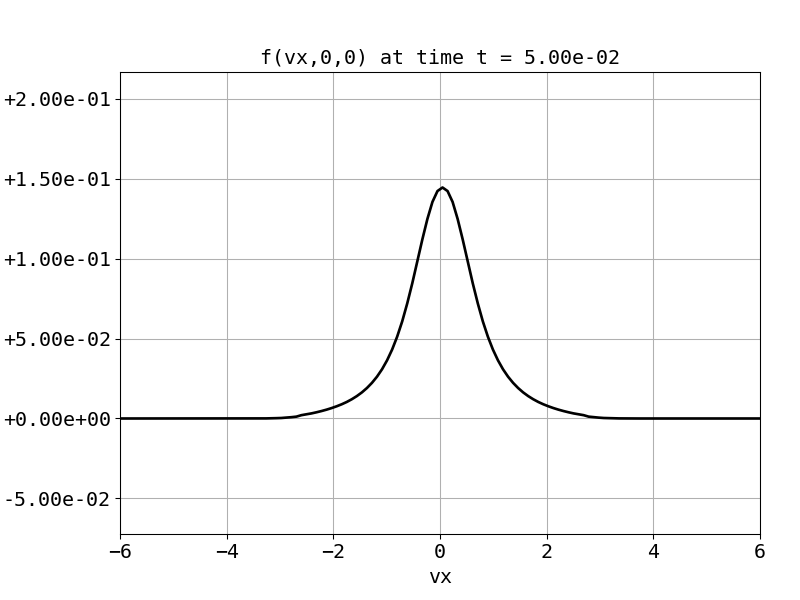}
        \end{minipage}
    \end{tabular}
\end{center}
\caption{3D Bose-Einstein case with $\hbar=0.99\hbar^{*}$ at time $t = 0.05$ with the fast algorithm: Profile of the distribution $(v_{x},v_{z}) \mapsto f_{h}(t=0.05,v_{x},v_{y}=0,v_{z})$ (left) and $v_{x} \mapsto f_{h}(t=0.05,v_{x},v_{y}=0,v_{z}=0)$ (right).} \label{bosons_3d_forceconvol_t005}
\end{figure}

\begin{figure}[H]
    \begin{center}
    \begin{tabular}{cc}
        \begin{minipage}{0.48\textwidth}
            \includegraphics[width=\textwidth]{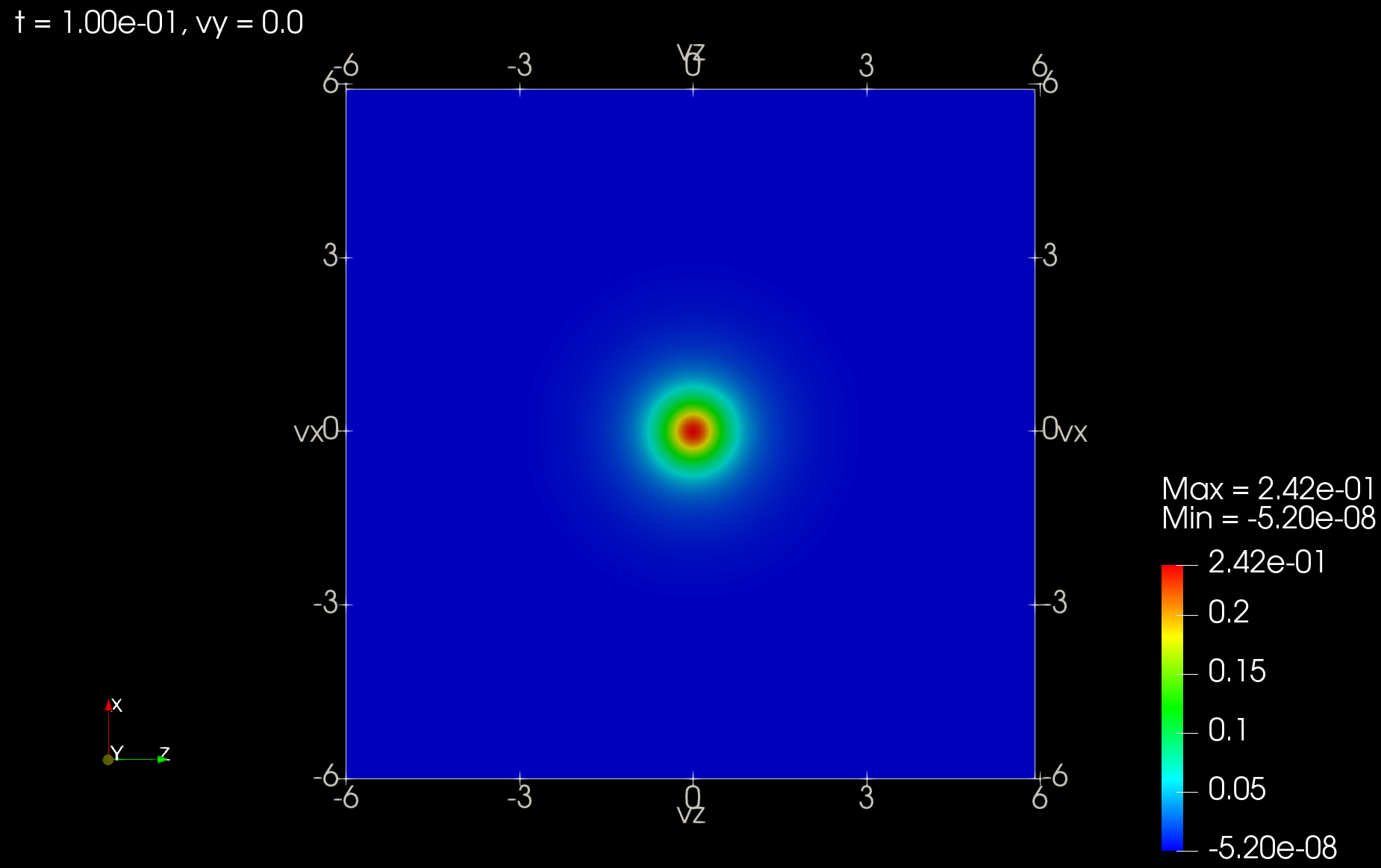}
        \end{minipage}
        &
        \begin{minipage}{0.48\textwidth}
            \includegraphics[width=\textwidth]{./numerical_results/relaxation/bosons_3d/classical_maxwellian/hbarmax0.99_L6.0_norescale_residual_RK2_convol64-6-6_N128/diags_slice_vy0vz0_0100.png}
        \end{minipage}
    \end{tabular}
\end{center}
\caption{3D Bose-Einstein case with $\hbar=0.99\hbar^{*}$ at time $t = 0.1$ with the fast algorithm: Profile of the distribution $(v_{x},v_{z}) \mapsto f_{h}(t=0.1,v_{x},v_{y}=0,v_{z})$ (left) and $v_{x} \mapsto f_{h}(t=0.1,v_{x},v_{y}=0,v_{z}=0)$ (right).} \label{bosons_3d_forceconvol_t01}
\end{figure} 

\begin{figure}[H]
    \begin{center}
    \begin{tabular}{cc}
        \begin{minipage}{0.48\textwidth}
            \includegraphics[width=\textwidth]{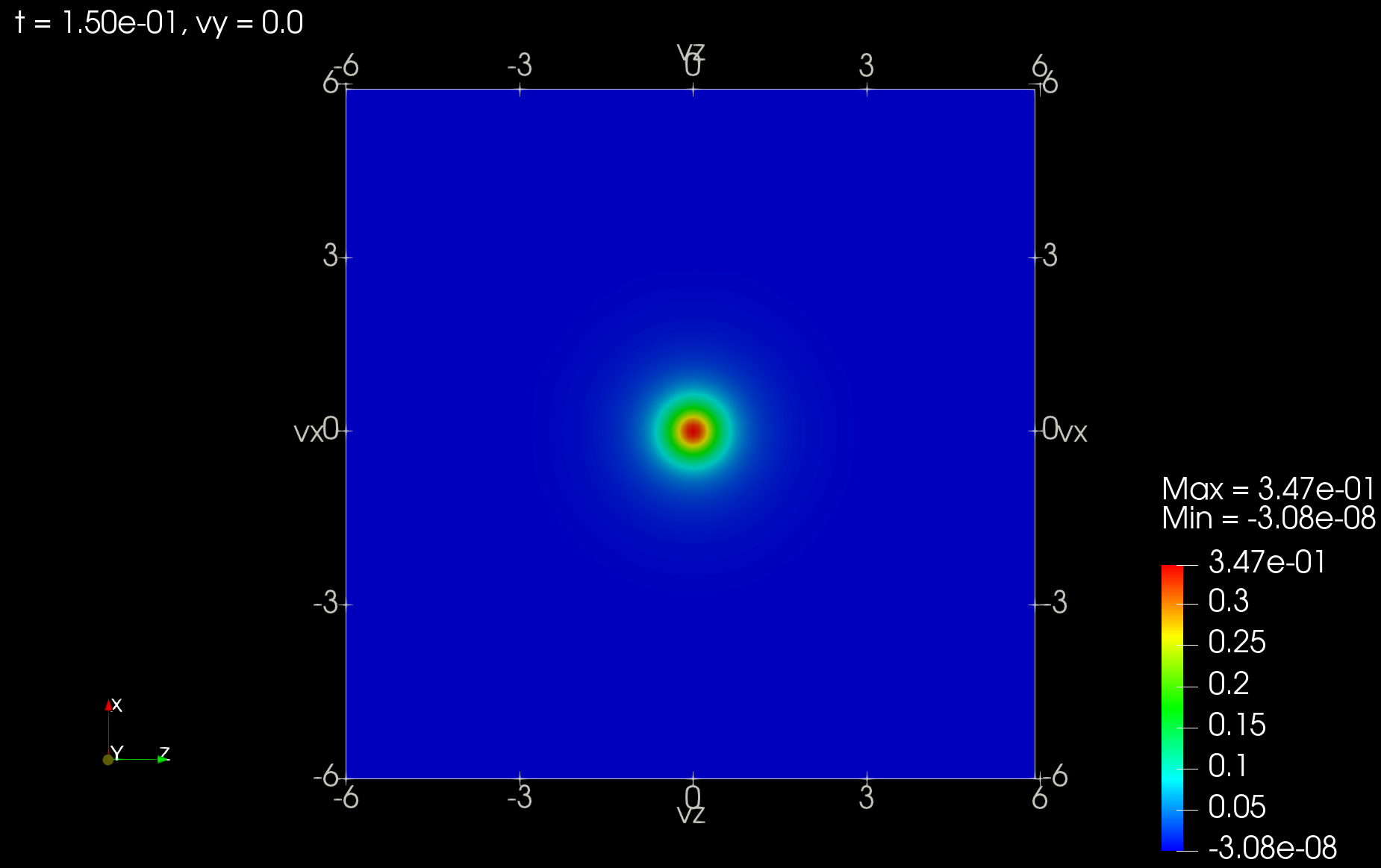}
        \end{minipage}
        &
        \begin{minipage}{0.48\textwidth}
            \includegraphics[width=\textwidth]{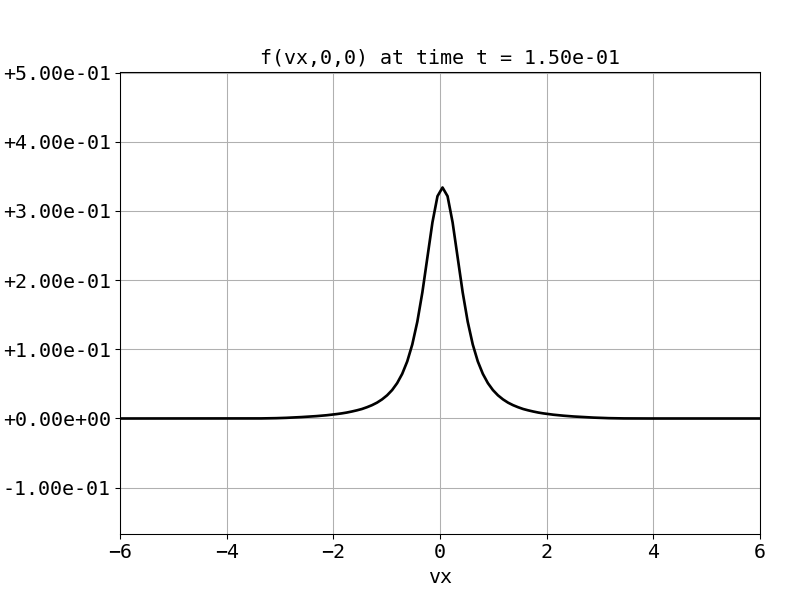}
        \end{minipage}
    \end{tabular}
\end{center}
\caption{3D Bose-Einstein case with $\hbar=0.99\hbar^{*}$ at time $t = 0.15$ with the fast algorithm: Profile of the distribution $(v_{x},v_{z}) \mapsto f_{h}(t=0.15,v_{x},v_{y}=0,v_{z})$ (left) and $v_{x} \mapsto f_{h}(t=0.15,v_{x},v_{y}=0,v_{z}=0)$ (right).} \label{bosons_3d_forceconvol_t015}
\end{figure}

\begin{figure}[H]
    \begin{center}
    \begin{tabular}{cc}
        \begin{minipage}{0.48\textwidth}
            \includegraphics[width=\textwidth]{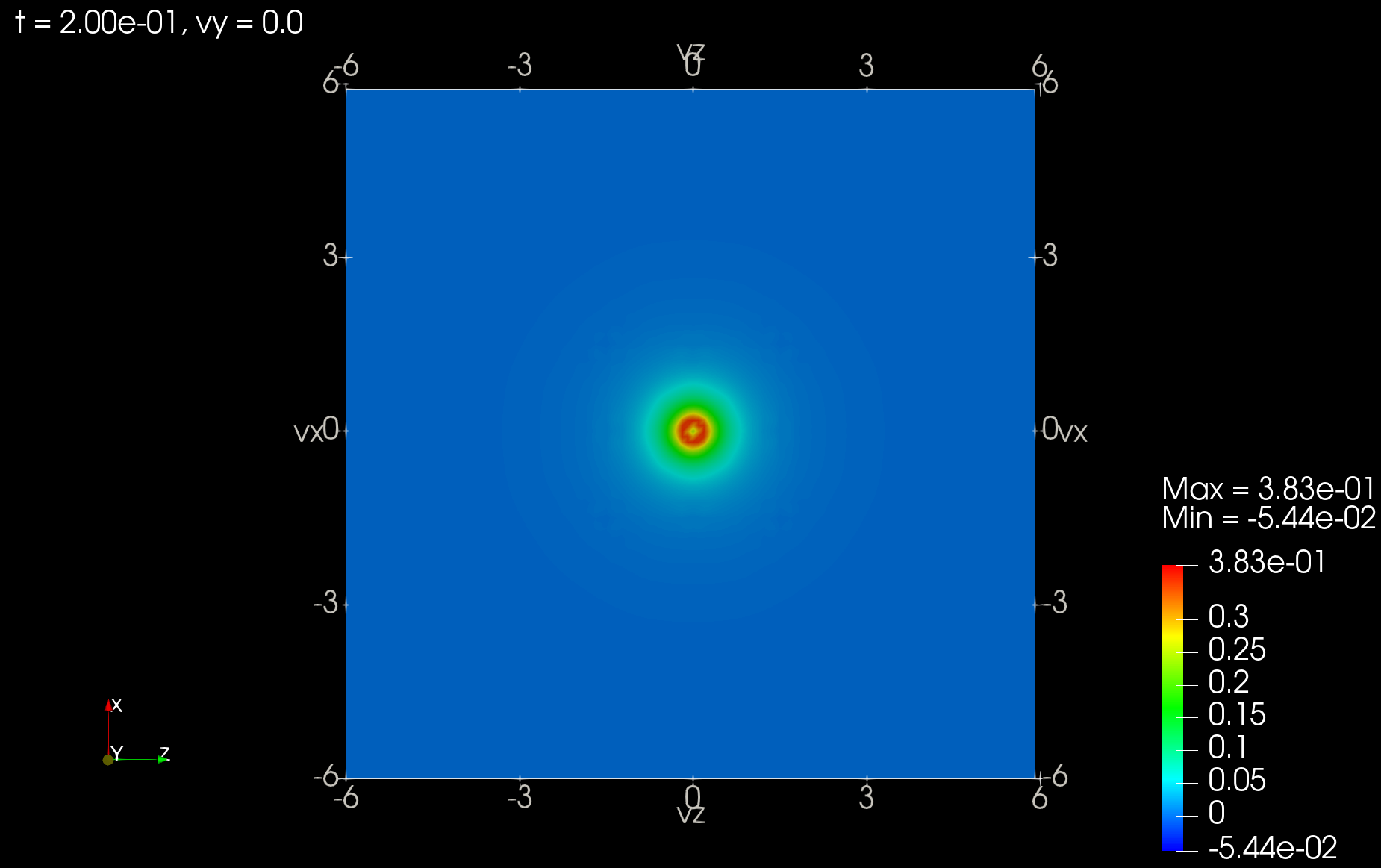}
        \end{minipage}
        &
        \begin{minipage}{0.48\textwidth}
            \includegraphics[width=\textwidth]{./numerical_results/relaxation/bosons_3d/classical_maxwellian/hbarmax0.99_L6.0_norescale_residual_RK2_convol64-6-6_N128/diags_slice_vy0vz0_0200.png}
        \end{minipage}
    \end{tabular}
\end{center}
\caption{3D Bose-Einstein case with $\hbar=0.99\hbar^{*}$ at time $t = 0.2$ with the fast algorithm: Profile of the distribution $(v_{x},v_{z}) \mapsto f_{h}(t=0.2,v_{x},v_{y}=0,v_{z})$ (left) and $v_{x} \mapsto f_{h}(t=0.2,v_{x},v_{y}=0,v_{z}=0)$ (right).} \label{bosons_3d_forceconvol_t02}
\end{figure}

\begin{figure}[H]
    \begin{center}
    \begin{tabular}{cc}
        \begin{minipage}{0.48\textwidth}
            \includegraphics[width=\textwidth]{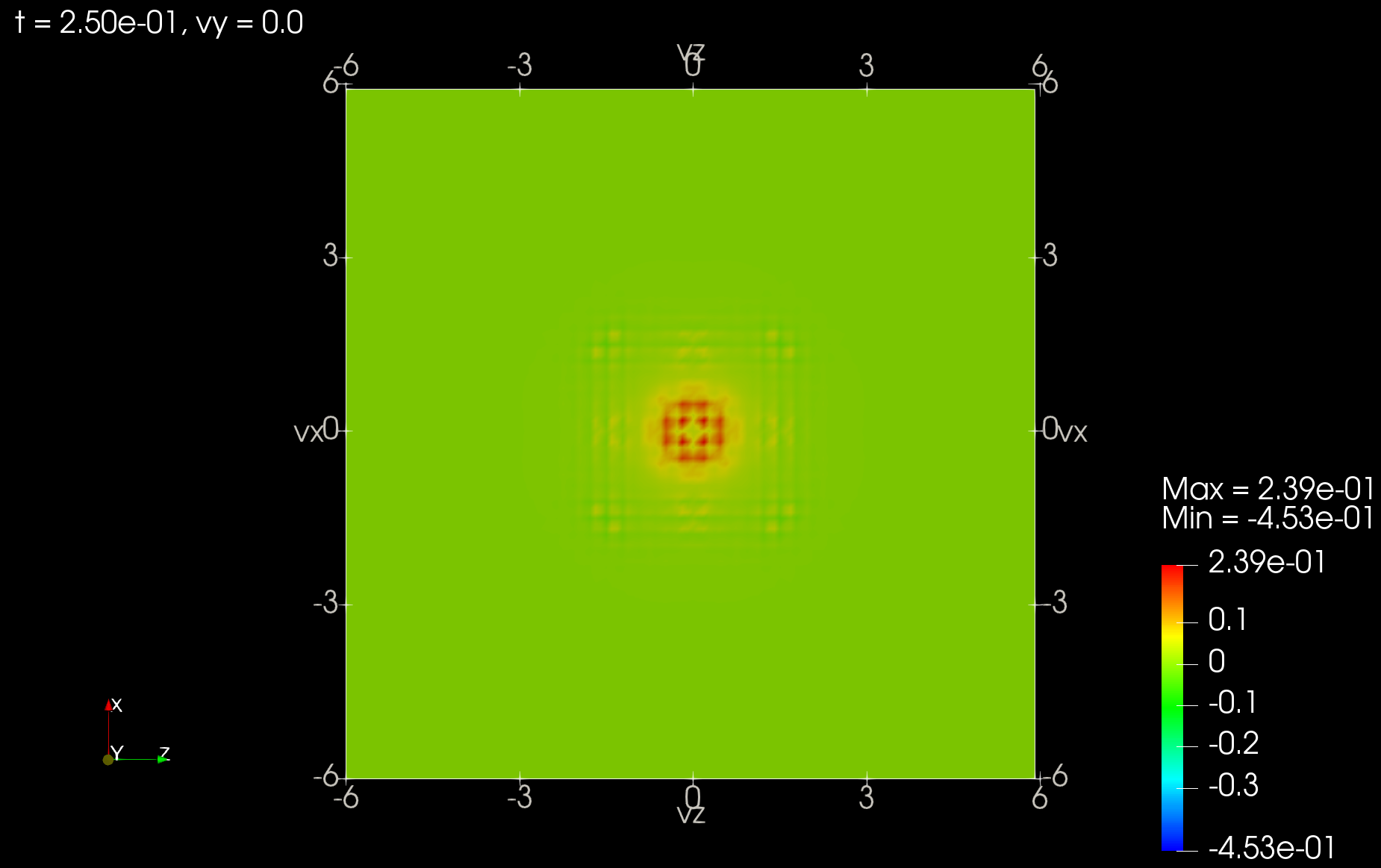}
        \end{minipage}
        &
        \begin{minipage}{0.48\textwidth}
            \includegraphics[width=\textwidth]{./numerical_results/relaxation/bosons_3d/classical_maxwellian/hbarmax0.99_L6.0_norescale_residual_RK2_convol64-6-6_N128/diags_slice_vy0vz0_0250.png}
        \end{minipage}
    \end{tabular}
\end{center}
\caption{3D Bose-Einstein case with $\hbar=0.99\hbar^{*}$ at time $t = 0.25$ with the fast algorithm: Profile of the distribution $(v_{x},v_{z}) \mapsto f_{h}(t=0.25,v_{x},v_{y}=0,v_{z})$ (left) and $v_{x} \mapsto f_{h}(t=0.25,v_{x},v_{y}=0,v_{z}=0)$ (right).} \label{bosons_3d_forceconvol_t025}
\end{figure}

\begin{figure}[H]
    \begin{center}
    \begin{tabular}{cc}
        \begin{minipage}{0.49\textwidth}
            \includegraphics[width=\textwidth]{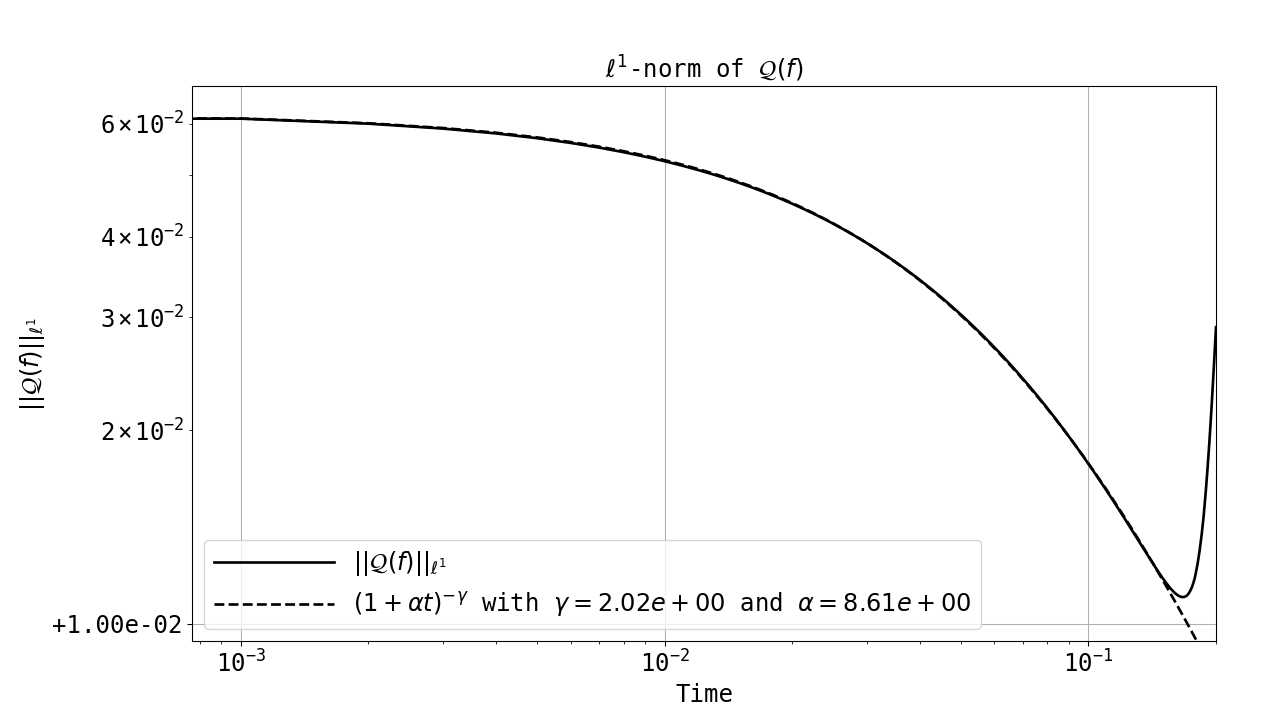}
        \end{minipage}
        &
        \begin{minipage}{0.49\textwidth}
            \includegraphics[width=\textwidth]{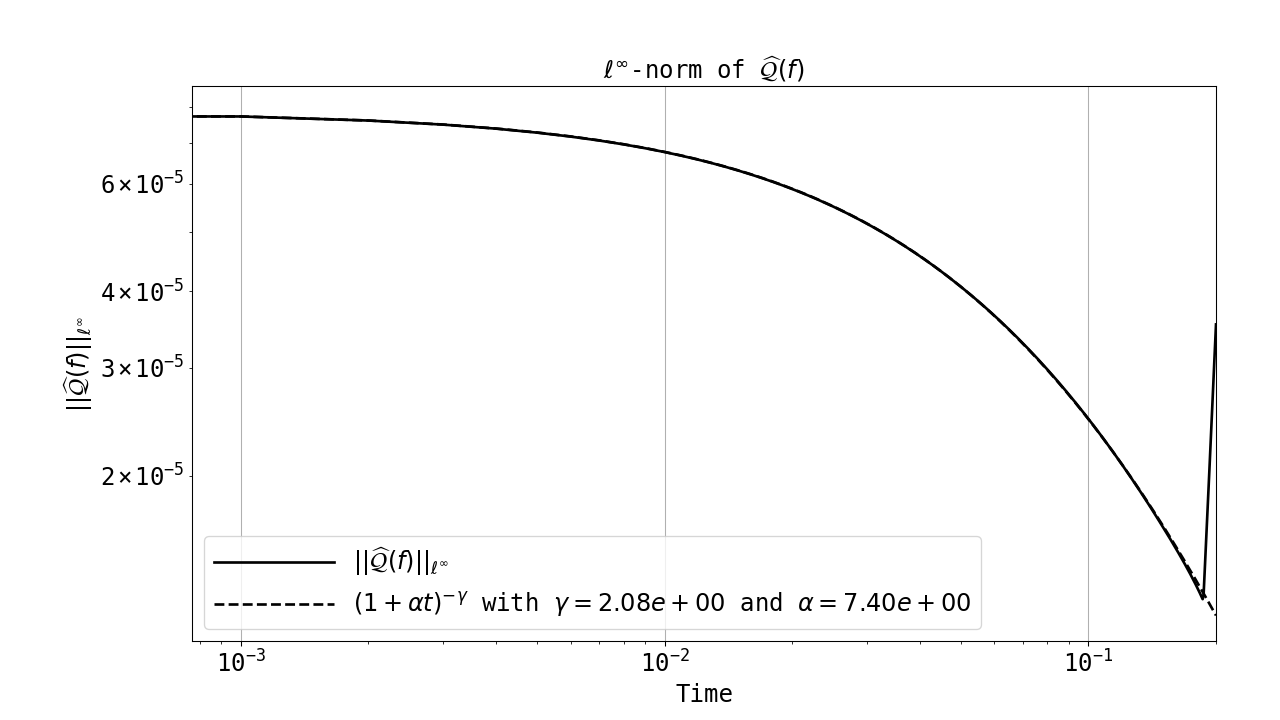}
        \end{minipage}
    \end{tabular}
\end{center}
\caption{3D Bose-Einstein case with $\hbar=0.99\hbar^{*}$ with the fast algorithm: Evolution of the residual norms $\|\mathcal{Q}_{\alpha}^{R}(f_{h})\|_{\ell^{1}}$ (left) and $\|\widehat{\mathcal{Q}_{\alpha}^{R}}(f_{h})\|_{\ell^{\infty}}$ (right). A fitting with the polynomial decay $t\mapsto (1+\alpha t)^{-\gamma}$ is proposed on the time interval $[0,0.15]$.} \label{bosons_3d_forceconvol_relaxationrate}
\end{figure} 

%% file: numerical_results/relaxation/fermions_3d/classical_maxwellian/hbarmax0.99_L8.0_norescale_residual_RK2_convol64-6-6_N128/fermions_3d_forceconvol.tex
\begin{figure}[!h]
    \begin{center}
    \begin{tabular}{cc}
        \begin{minipage}{0.48\textwidth}
            \includegraphics[width=\textwidth]{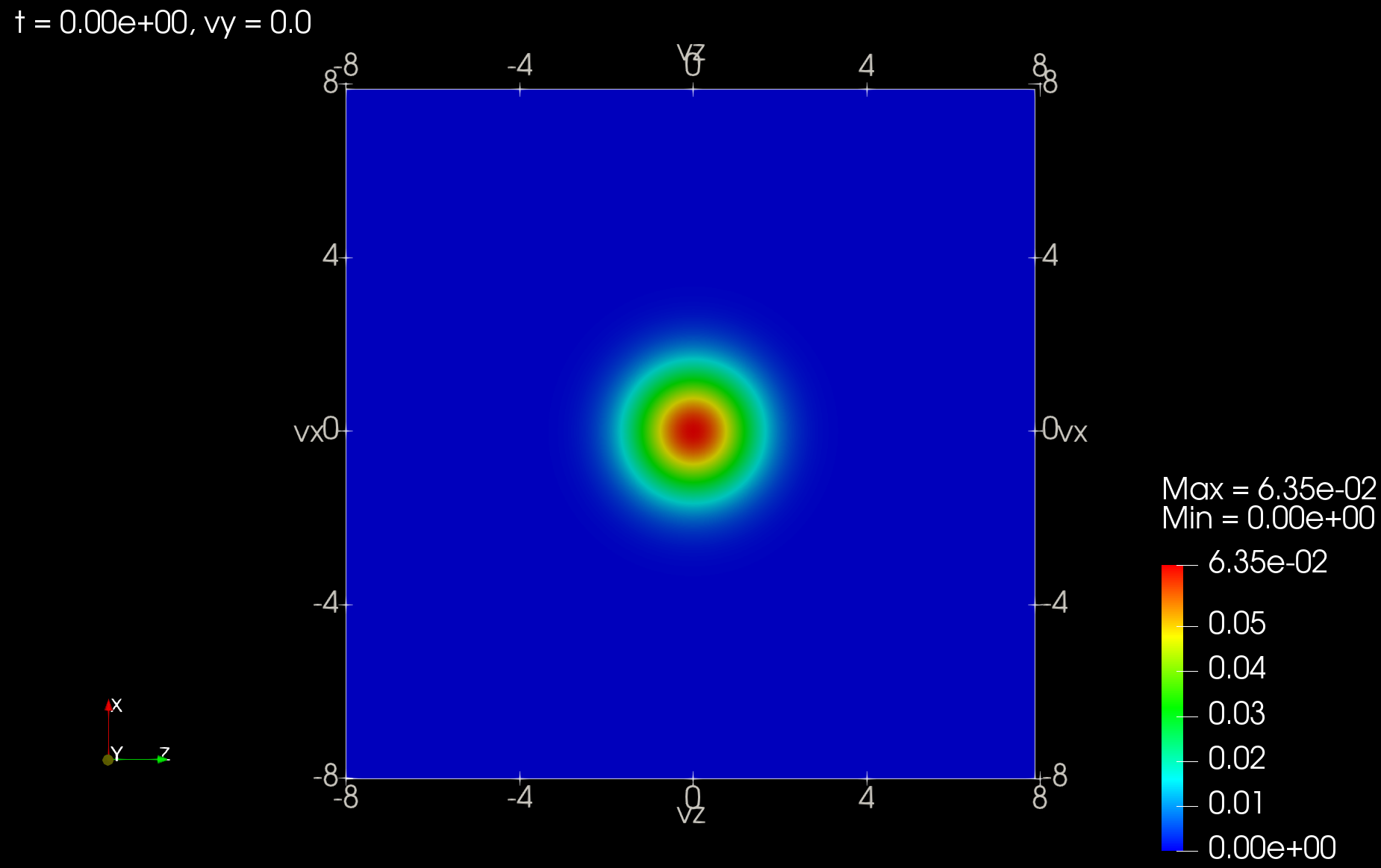}
        \end{minipage}
        &
        \begin{minipage}{0.48\textwidth}
            \includegraphics[width=\textwidth]{./numerical_results/relaxation/fermions_3d/classical_maxwellian/hbarmax0.99_L8.0_norescale_residual_RK2_convol64-6-6_N128/diags_slice_vy0vz0_0000.png}
        \end{minipage}
    \end{tabular}
    \begin{tabular}{c}
    		\begin{minipage}{0.48\textwidth}
            \includegraphics[width=\textwidth]{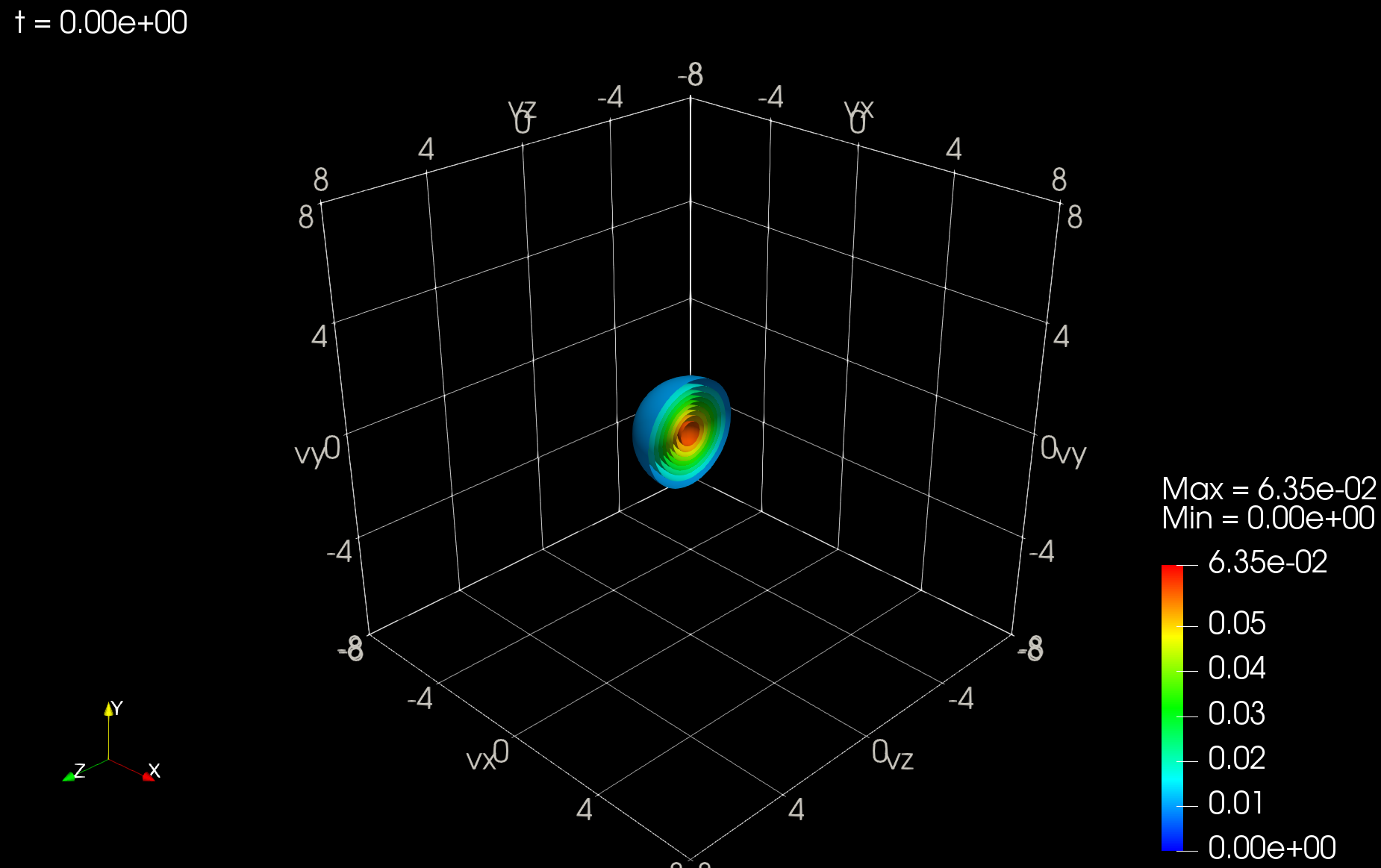}
        \end{minipage}
		\end{tabular}
    
\end{center}
    \caption{3D Fermi-Dirac case with $\hbar=0.99\hbar^{*}$ at time $t = 0$ with the fast algorithm: Profile of the distribution $(v_{x},v_{z}) \mapsto f_{h}(t=0,v_{x},v_{y}=0,v_{z})$ (left) and $v_{x} \mapsto f_{h}(t=0,v_{x},v_{y}=0,v_{z}=0)$ (right), isosurfaces (bottom).} \label{fermions_3d_forceconvol_t0}
\end{figure} 

\begin{figure}[!h]
    \begin{center}
    \begin{tabular}{cc}
        \begin{minipage}{0.48\textwidth}
            \includegraphics[width=\textwidth]{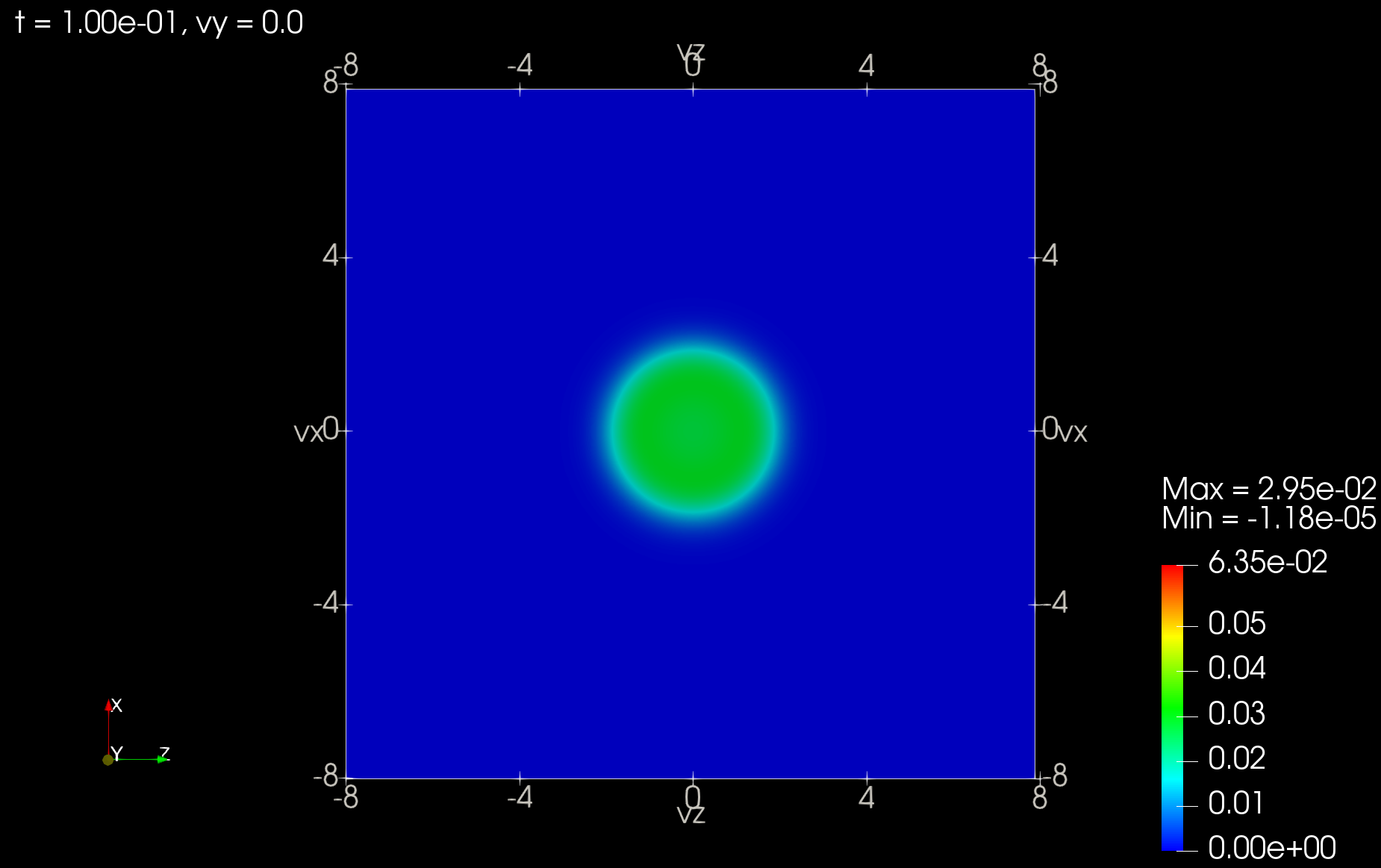}
        \end{minipage}
        &
        \begin{minipage}{0.48\textwidth}
            \includegraphics[width=\textwidth]{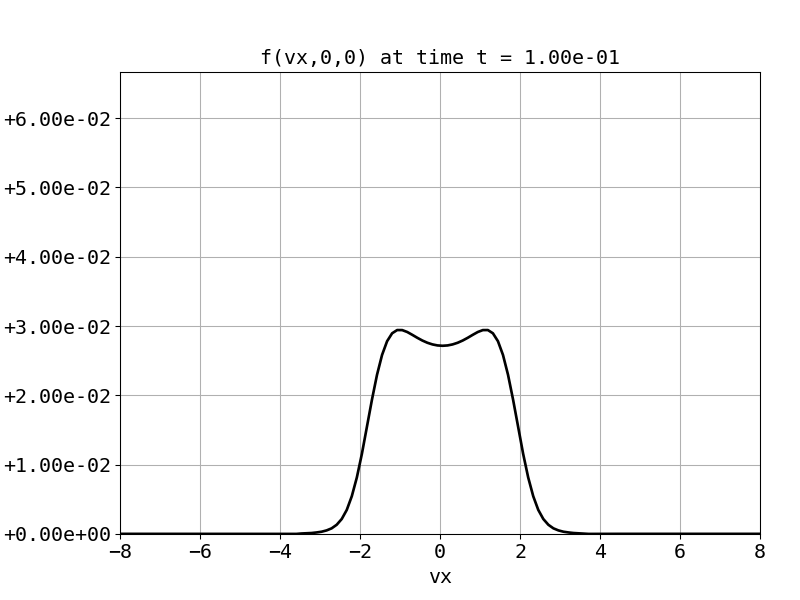}
        \end{minipage}
    \end{tabular}
    \begin{tabular}{c}
    		\begin{minipage}{0.48\textwidth}
            \includegraphics[width=\textwidth]{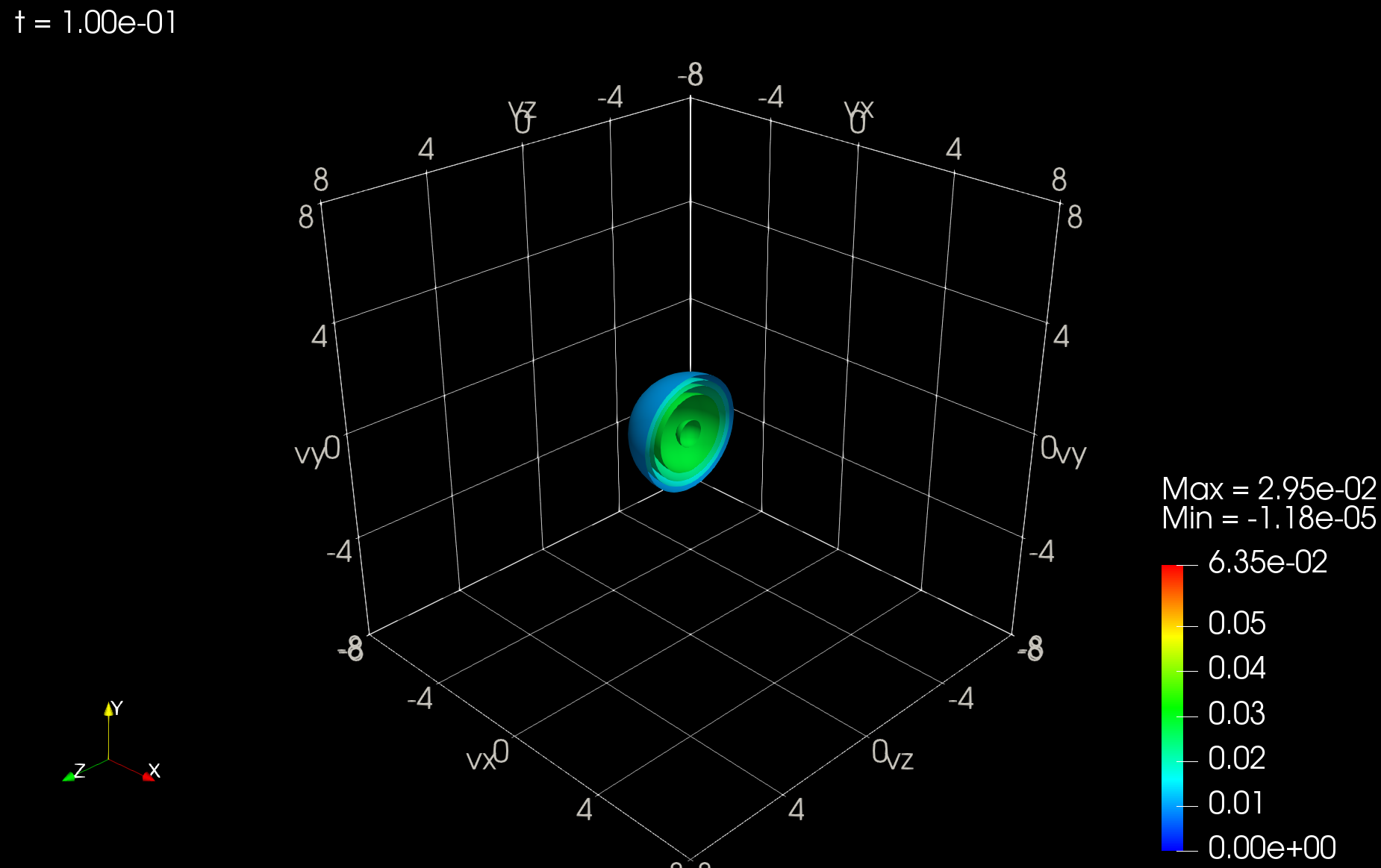}
        \end{minipage}
		\end{tabular}
\end{center}
\caption{3D Fermi-Dirac case with $\hbar=0.99\hbar^{*}$ at time $t = 0.1$ with the fast algorithm: Profile of the distribution $(v_{x},v_{z}) \mapsto f_{h}(t=0.1,v_{x},v_{y}=0,v_{z})$ (left) and $v_{x} \mapsto f_{h}(t=0.1,v_{x},v_{y}=0,v_{z}=0)$ (right), isosurfaces (bottom).} \label{fermions_3d_forceconvol_t01}
\end{figure}

\begin{figure}[!h]
    \begin{center}
    \begin{tabular}{cc}
        \begin{minipage}{0.48\textwidth}
            \includegraphics[width=\textwidth]{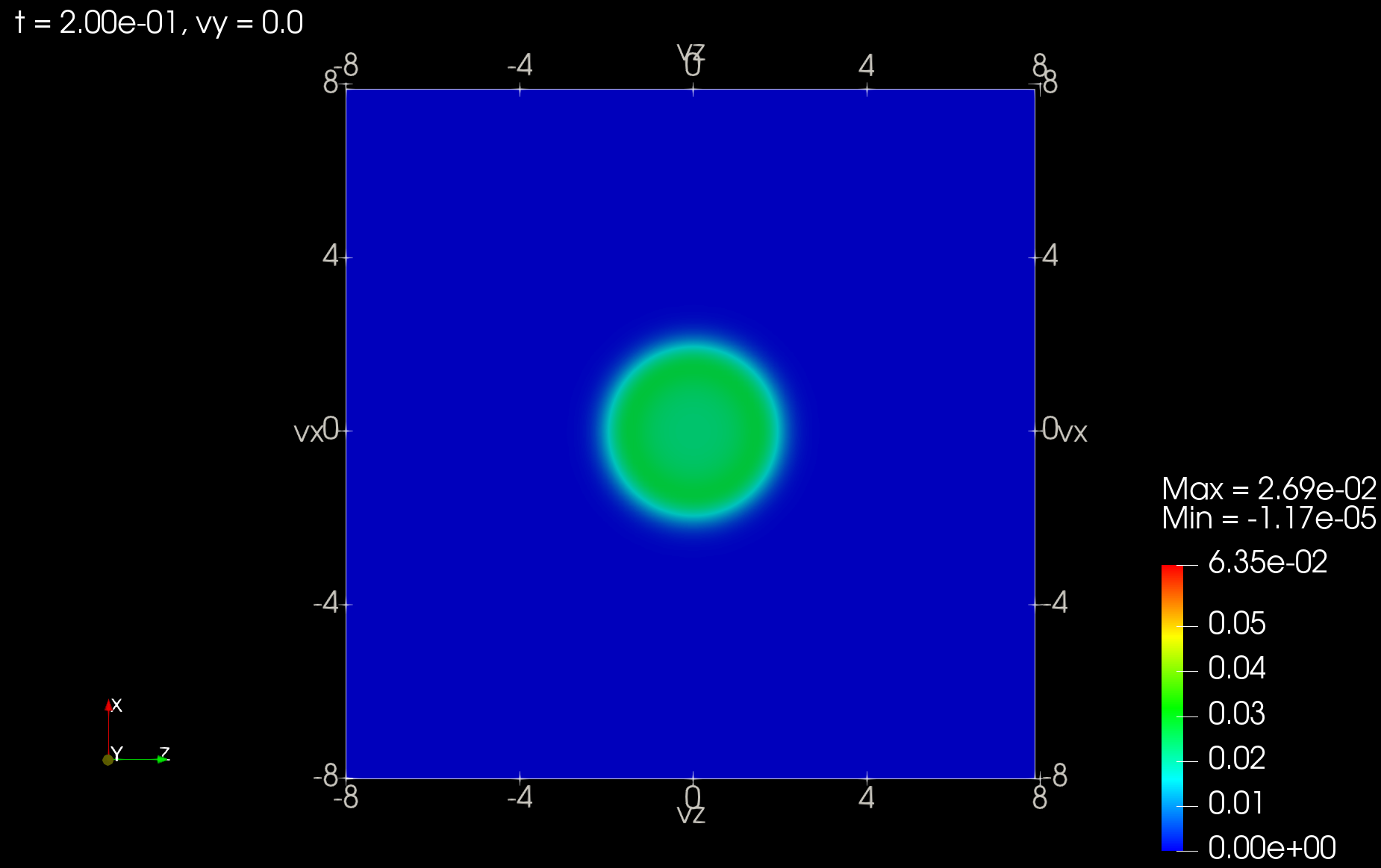}
        \end{minipage}
        &
        \begin{minipage}{0.48\textwidth}
            \includegraphics[width=\textwidth]{./numerical_results/relaxation/fermions_3d/classical_maxwellian/hbarmax0.99_L8.0_norescale_residual_RK2_convol64-6-6_N128/diags_slice_vy0vz0_0200.png}
        \end{minipage}
    \end{tabular}
    \begin{tabular}{c}
    		\begin{minipage}{0.48\textwidth}
            \includegraphics[width=\textwidth]{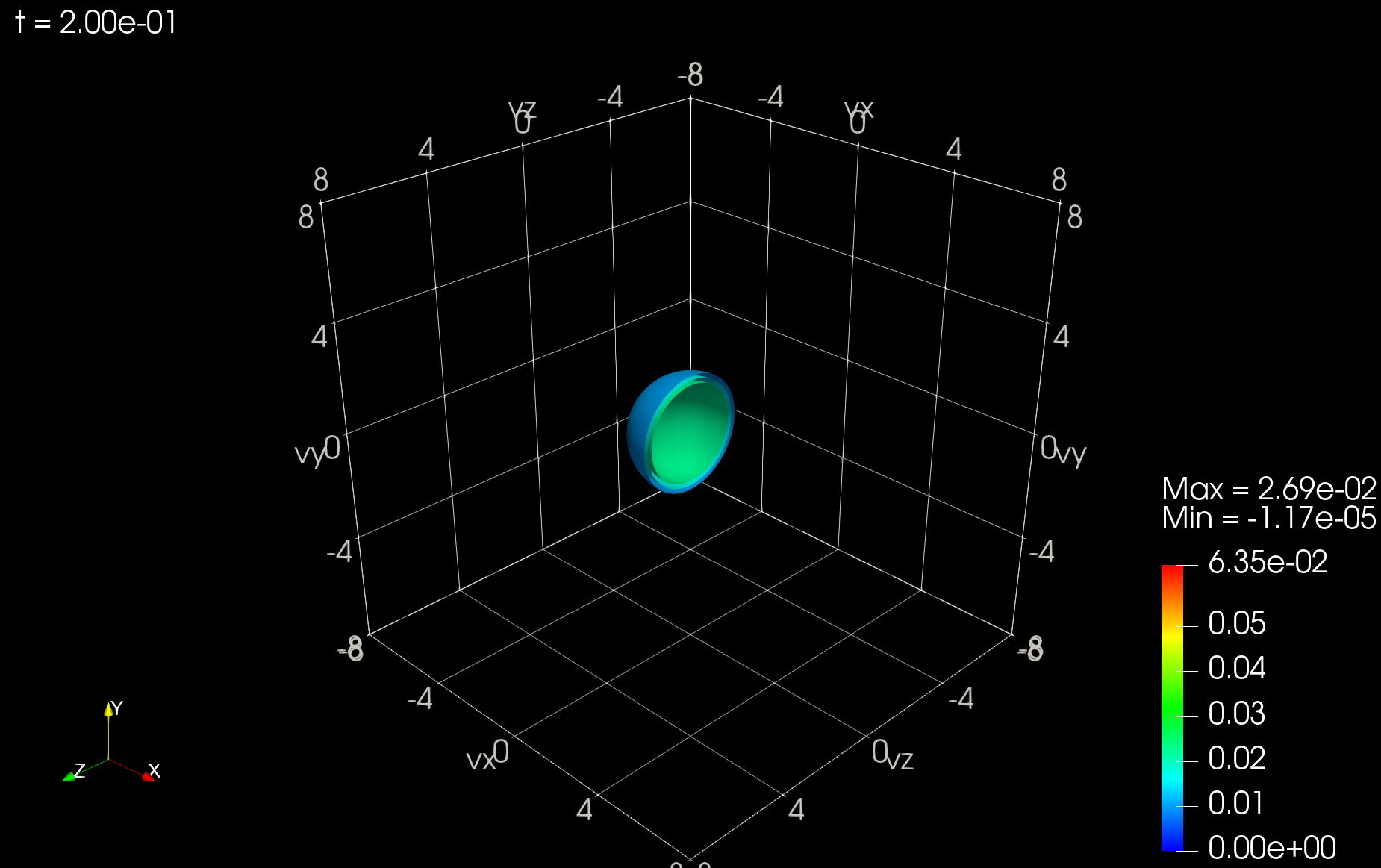}
        \end{minipage}
		\end{tabular}
\end{center}
\caption{3D Fermi-Dirac case with $\hbar=0.99\hbar^{*}$ at time $t = 0.2$ with the fast algorithm: Profile of the distribution $(v_{x},v_{z}) \mapsto f_{h}(t=0.2,v_{x},v_{y}=0,v_{z})$ (left) and $v_{x} \mapsto f_{h}(t=0.2,v_{x},v_{y}=0,v_{z}=0)$ (right), isosurfaces (bottom).} \label{fermions_3d_forceconvol_t02}
\end{figure} 

\begin{figure}[!h]
    \begin{center}
    \begin{tabular}{cc}
        \begin{minipage}{0.48\textwidth}
            \includegraphics[width=\textwidth]{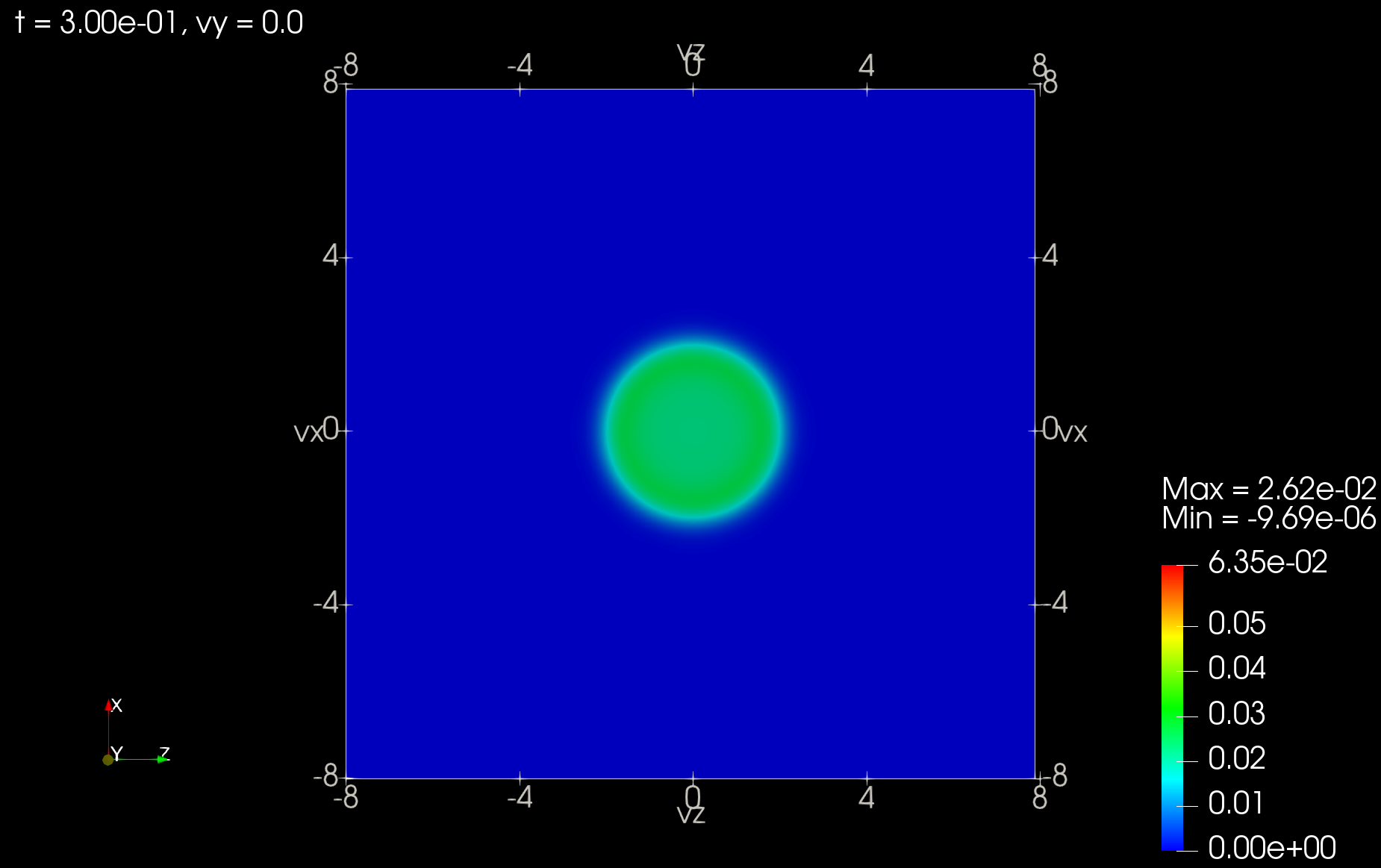}
        \end{minipage}
        &
        \begin{minipage}{0.48\textwidth}
            \includegraphics[width=\textwidth]{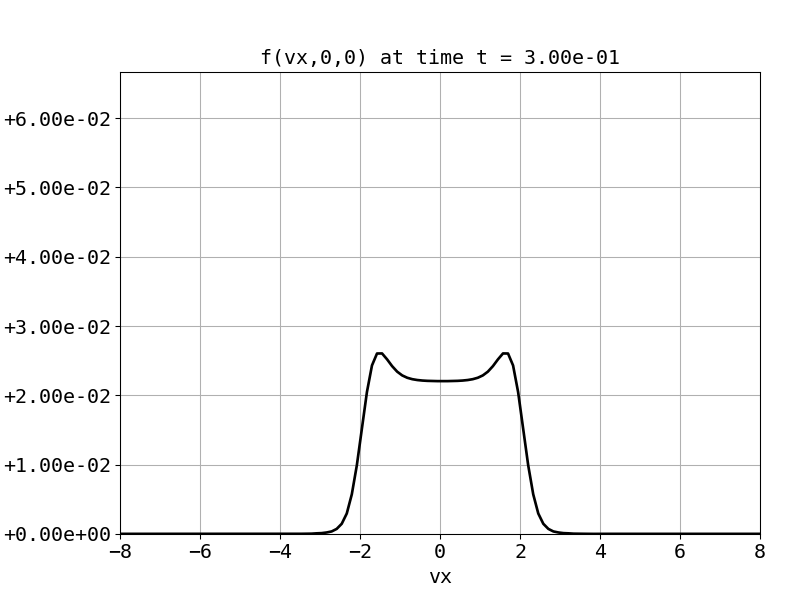}
        \end{minipage}
    \end{tabular}
    \begin{tabular}{c}
    		\begin{minipage}{0.48\textwidth}
            \includegraphics[width=\textwidth]{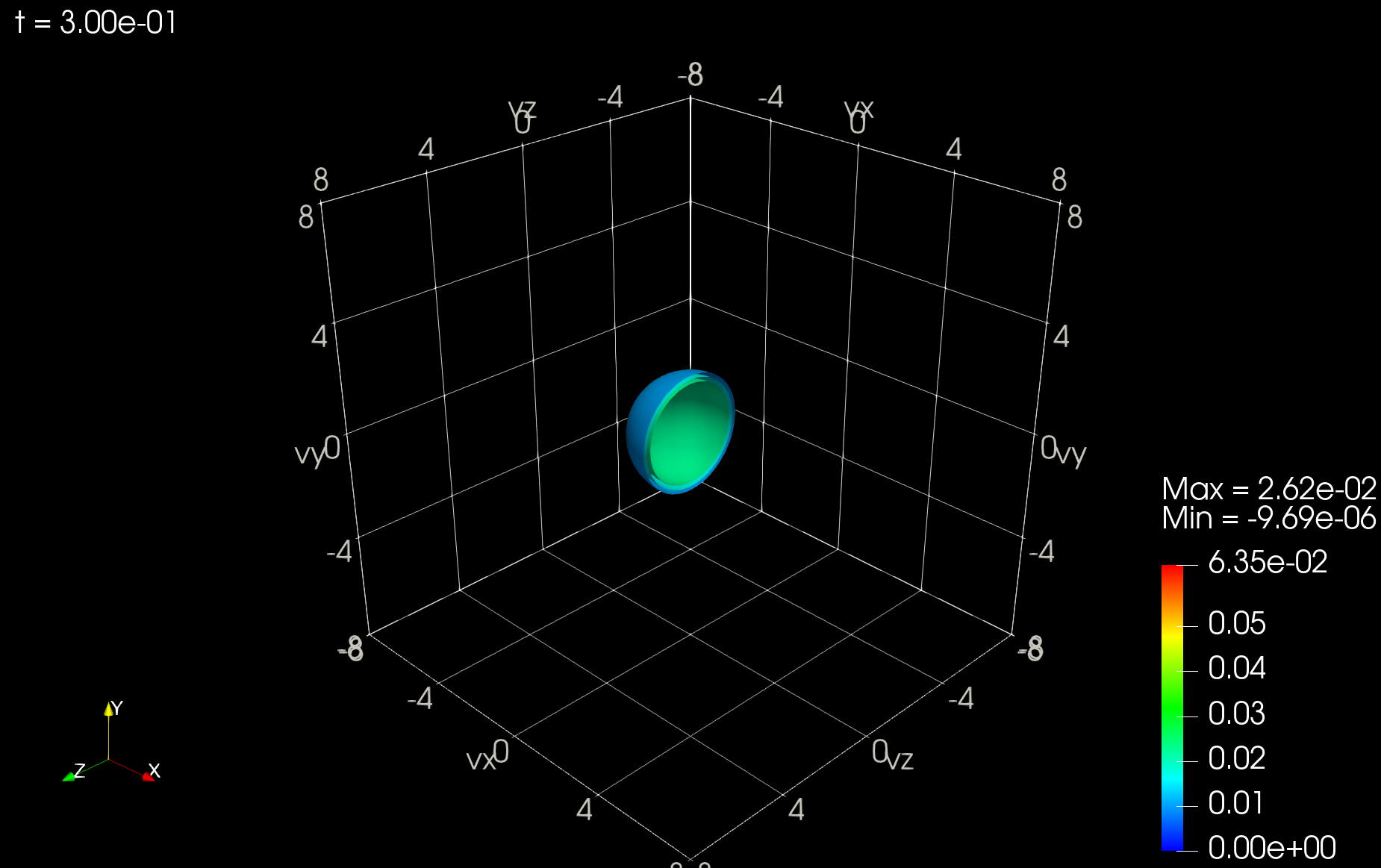}
        \end{minipage}
		\end{tabular}
\end{center}
\caption{3D Fermi-Dirac case with $\hbar=0.99\hbar^{*}$ at time $t = 0.3$ with the fast algorithm: Profile of the distribution $(v_{x},v_{z}) \mapsto f_{h}(t=0.3,v_{x},v_{y}=0,v_{z})$ (left) and $v_{x} \mapsto f_{h}(t=0.3,v_{x},v_{y}=0,v_{z}=0)$ (right), isosurfaces (bottom).} \label{fermions_3d_forceconvol_t03}
\end{figure}

\begin{figure}[!h]
    \begin{center}
    \begin{tabular}{cc}
        \begin{minipage}{0.48\textwidth}
            \includegraphics[width=\textwidth]{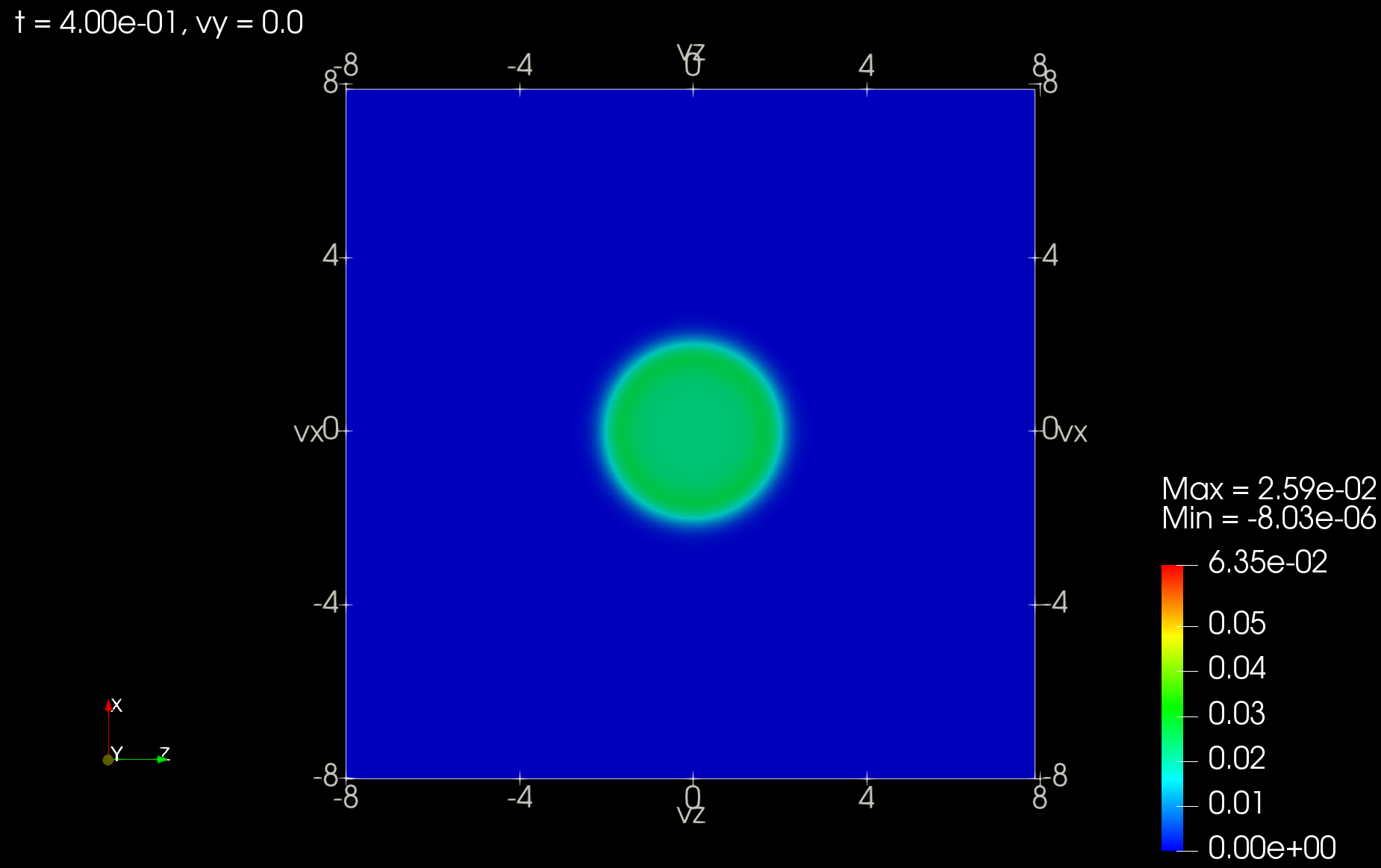}
        \end{minipage}
        &
        \begin{minipage}{0.48\textwidth}
            \includegraphics[width=\textwidth]{./numerical_results/relaxation/fermions_3d/classical_maxwellian/hbarmax0.99_L8.0_norescale_residual_RK2_convol64-6-6_N128/diags_slice_vy0vz0_0400.png}
        \end{minipage}
    \end{tabular}
    \begin{tabular}{c}
    		\begin{minipage}{0.48\textwidth}
            \includegraphics[width=\textwidth]{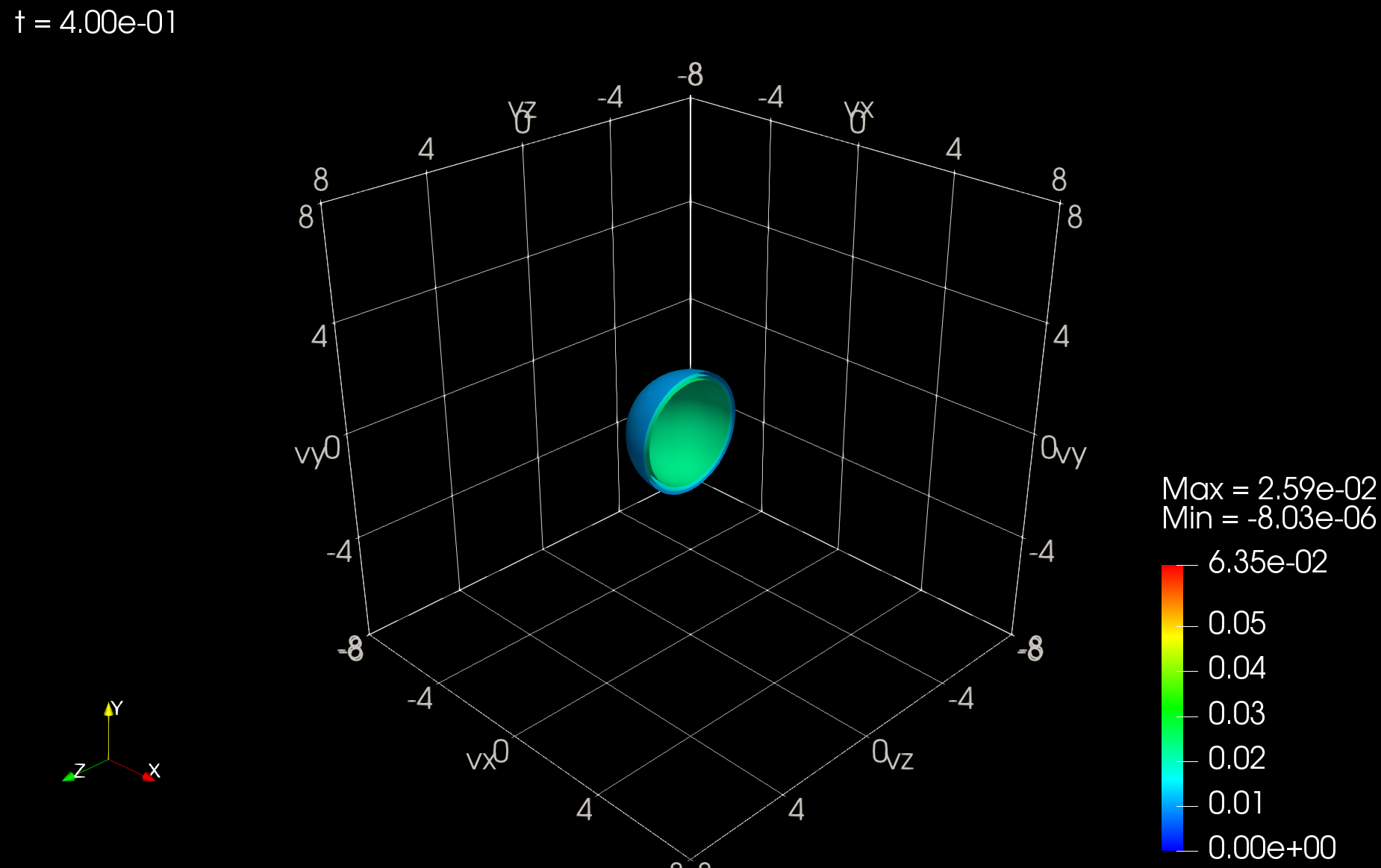}
        \end{minipage}
		\end{tabular}
\end{center}
\caption{3D Fermi-Dirac case with $\hbar=0.99\hbar^{*}$ at time $t = 0.4$ with the fast algorithm: Profile of the distribution $(v_{x},v_{z}) \mapsto f_{h}(t=0.4,v_{x},v_{y}=0,v_{z})$ (left) and $v_{x} \mapsto f_{h}(t=0.4,v_{x},v_{y}=0,v_{z}=0)$ (right), isosurfaces (bottom).} \label{fermions_3d_forceconvol_t04}
\end{figure}

\begin{figure}[!h]
    \begin{center}
    \begin{tabular}{cc}
        \begin{minipage}{0.48\textwidth}
            \includegraphics[width=\textwidth]{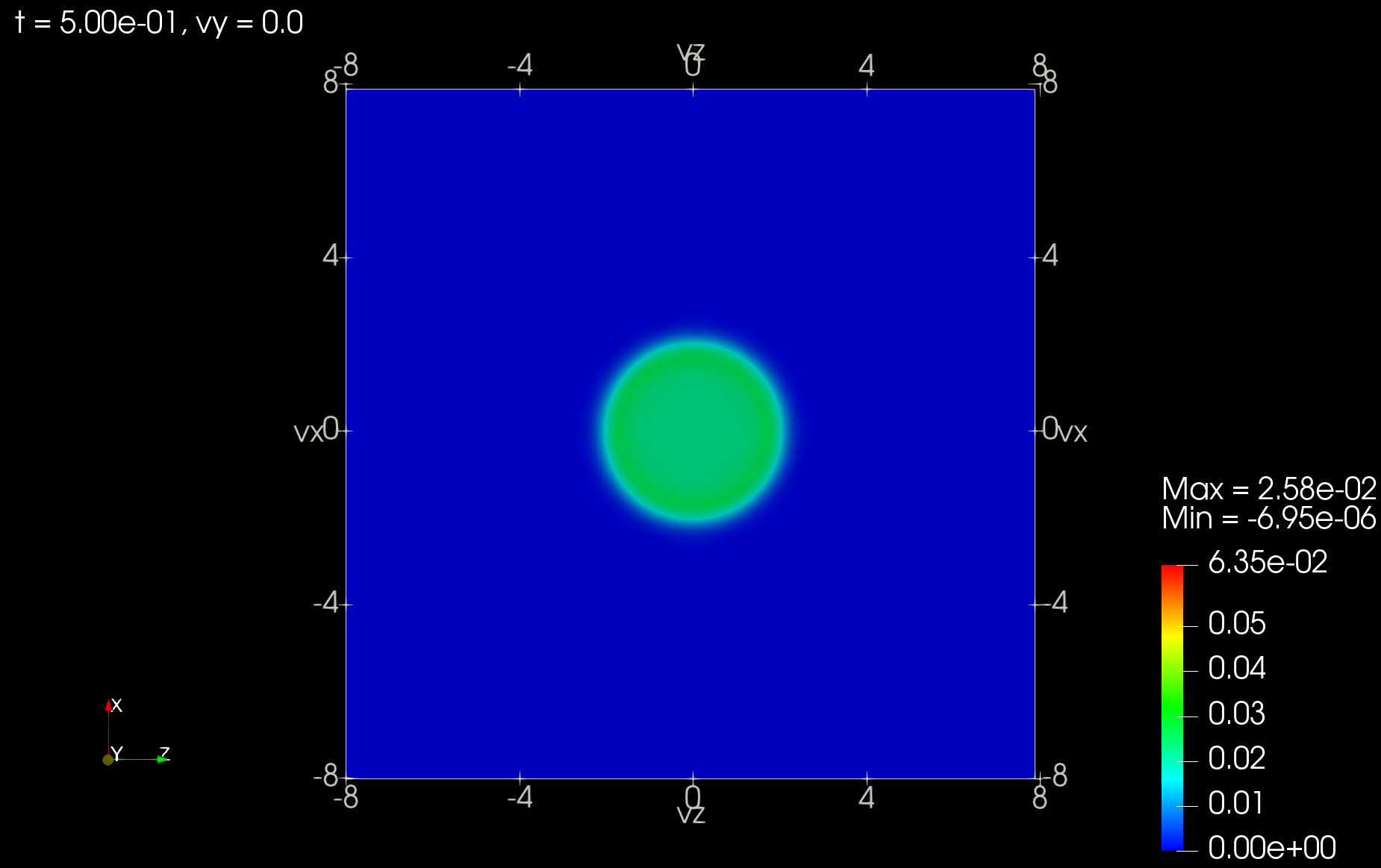}
        \end{minipage}
        &
        \begin{minipage}{0.48\textwidth}
            \includegraphics[width=\textwidth]{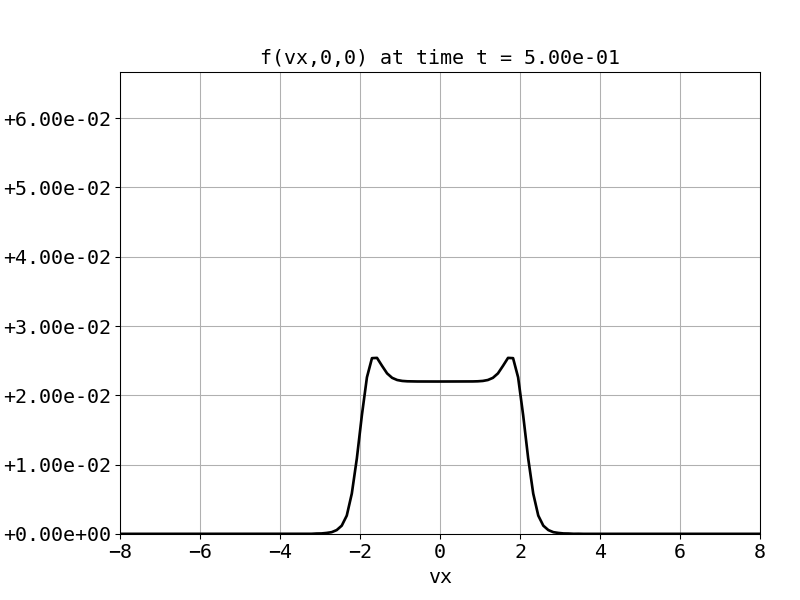}
        \end{minipage}
    \end{tabular}
    \begin{tabular}{c}
    		\begin{minipage}{0.48\textwidth}
            \includegraphics[width=\textwidth]{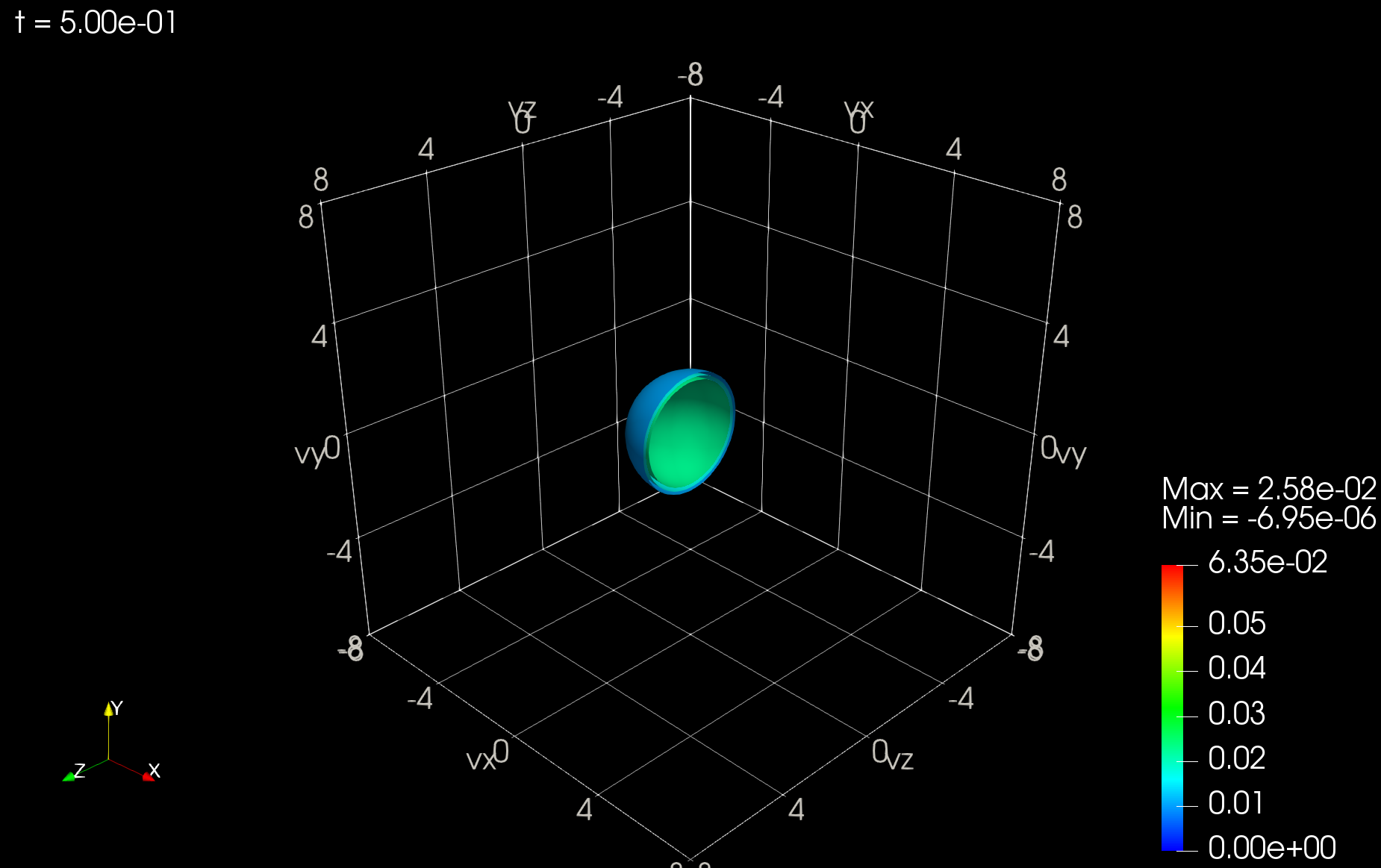}
        \end{minipage}
		\end{tabular}
\end{center}
\caption{3D Fermi-Dirac case with $\hbar=0.99\hbar^{*}$ at time $t = 0.5$ with the fast algorithm: Profile of the distribution $(v_{x},v_{z}) \mapsto f_{h}(t=0.5,v_{x},v_{y}=0,v_{z})$ (left) and $v_{x} \mapsto f_{h}(t=0.5,v_{x},v_{y}=0,v_{z}=0)$ (right), isosurfaces (bottom).} \label{fermions_3d_forceconvol_t05}
\end{figure}

\begin{figure}[!h]
    \begin{center}
    \begin{tabular}{cc}
        \begin{minipage}{0.49\textwidth}
            \includegraphics[width=\textwidth]{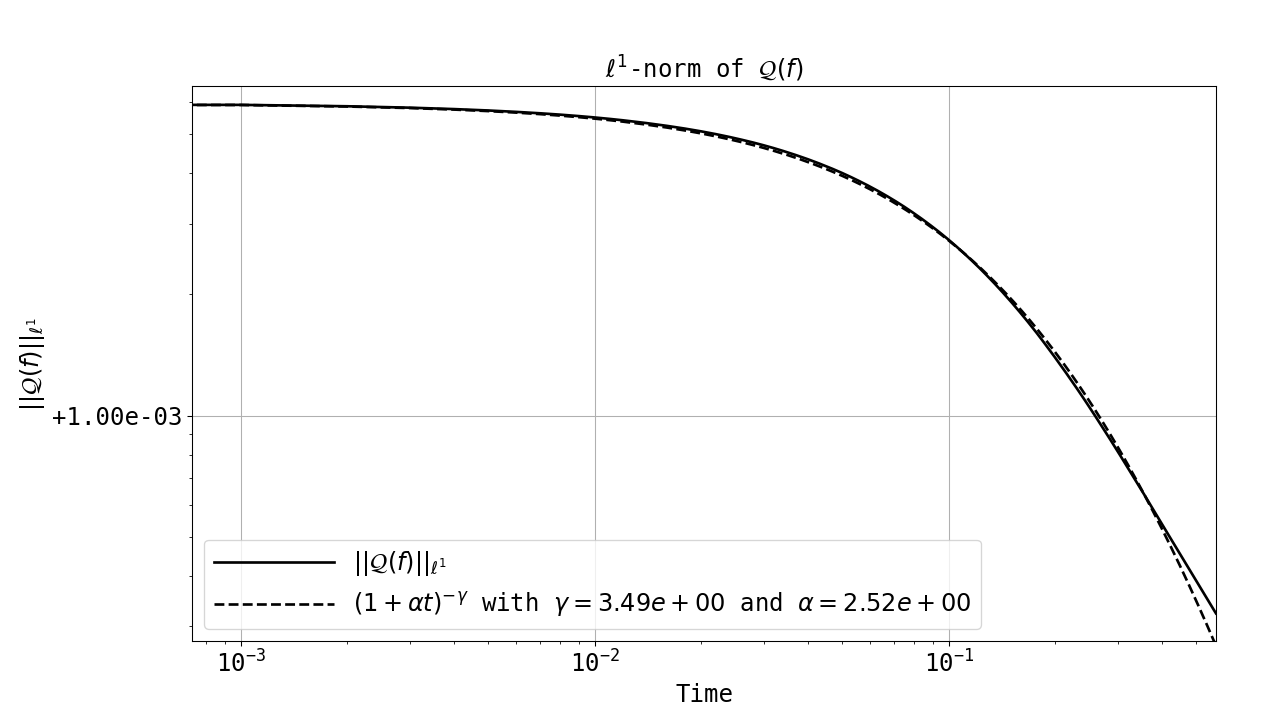}
        \end{minipage}
        &
        \begin{minipage}{0.49\textwidth}
            \includegraphics[width=\textwidth]{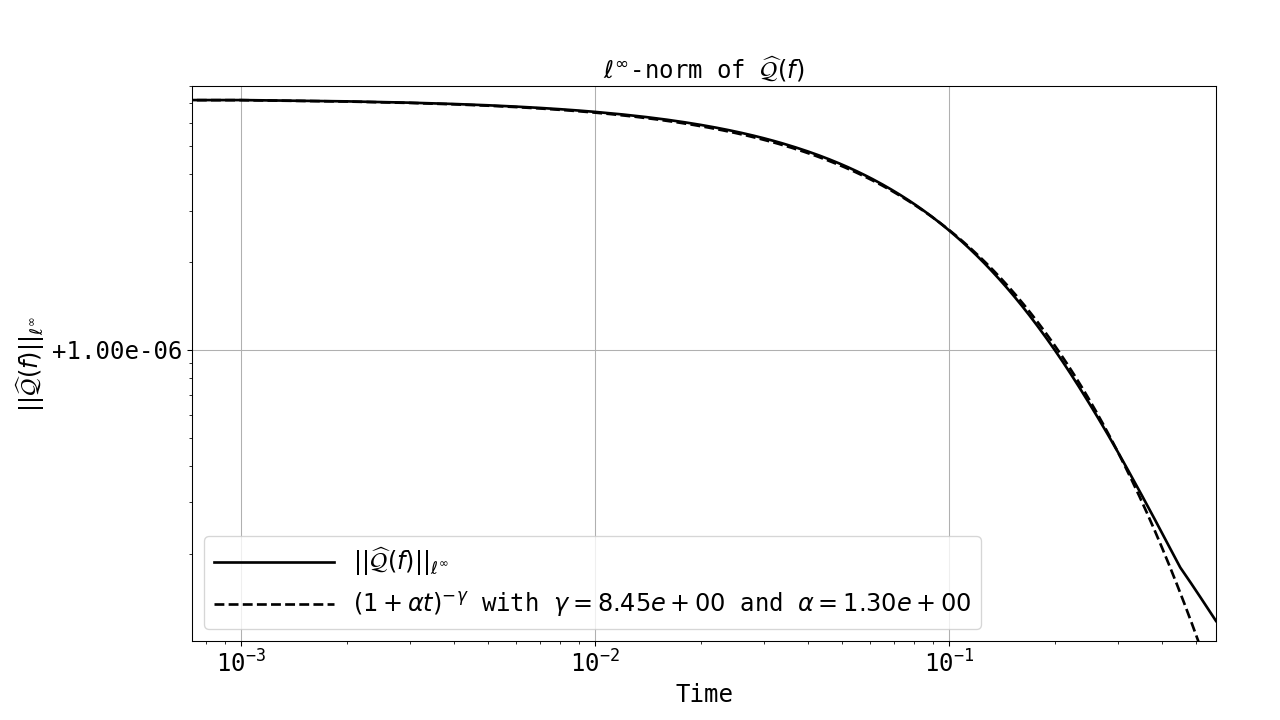}
        \end{minipage}
    \end{tabular}
\end{center}
\caption{3D Fermi-Dirac case with $\hbar=0.99\hbar^{*}$ with the fast algorithm: Evolution of the residual norms $\|\mathcal{Q}_{\alpha}^{R}(f_{h})\|_{\ell^{1}}$ (left) and $\|\widehat{\mathcal{Q}_{\alpha}^{R}}(f_{h})\|_{\ell^{\infty}}$ (right). A fitting with the polynomial decay $t\mapsto (1+\alpha t)^{-\gamma}$ is proposed on the time interval $[0,0.57]$.} \label{fermions_3d_forceconvol_residualrate}
\end{figure} 

\begin{figure}[!h]
    \begin{center}
    \begin{tabular}{cc}
        \begin{minipage}{0.49\textwidth}
            \includegraphics[width=\textwidth]{./numerical_results/relaxation/fermions_3d/classical_maxwellian/hbarmax0.99_L8.0_norescale_residual_RK2_convol64-6-6_N128/diags_L2normrelaxation.png}
        \end{minipage}
        &
        \begin{minipage}{0.49\textwidth}
            \includegraphics[width=\textwidth]{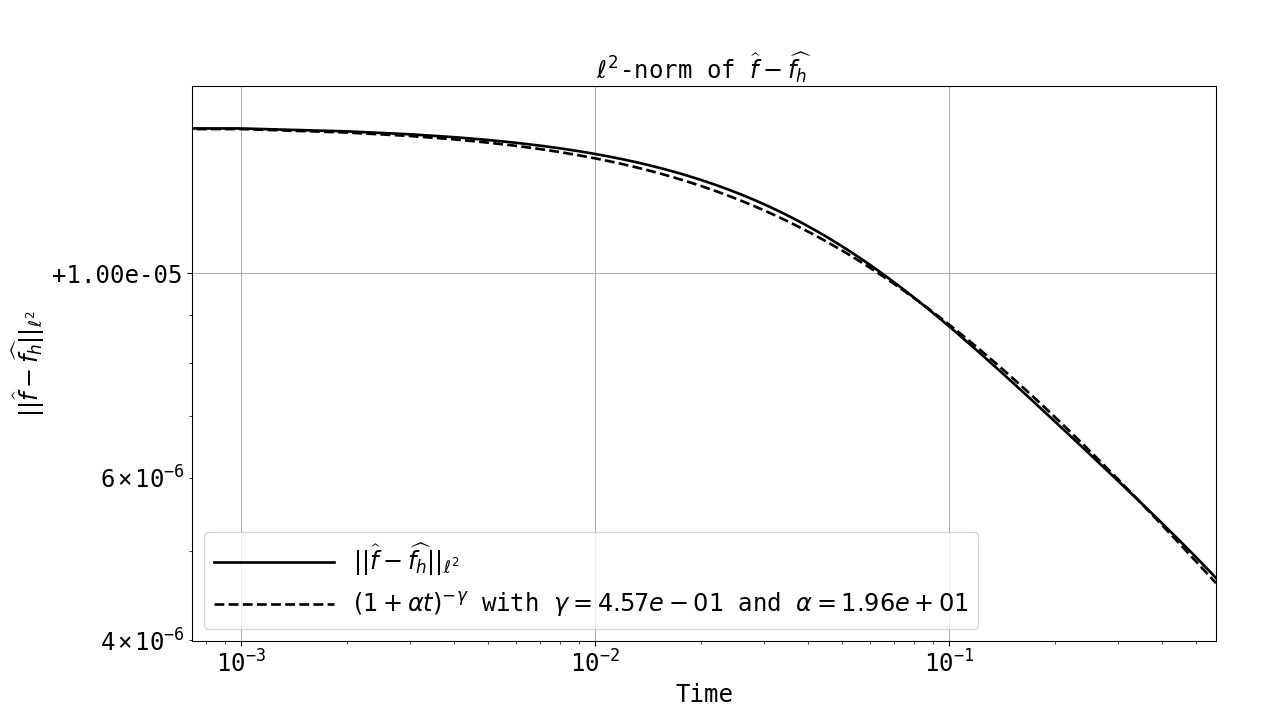}
        \end{minipage}
    \end{tabular}
\end{center}
\caption{3D Fermi-Dirac case with $\hbar=0.99\hbar^{*}$ with the fast algorithm: Evolution of the relaxation error $\|f_{h}-f_{h}^{\infty}\|_{\ell^{2}}$ (left) and $\|\widehat{f_{h}}-\widehat{f_{h}^{\infty}}\|_{\ell^{2}}$ (right). A fitting with the polynomial decay $t\mapsto (1+\alpha t)^{-\gamma}$ is proposed on the time interval $[0,0.57]$.} \label{fermions_3d_forceconvol_relaxationrate}
\end{figure} 